\documentclass[12pt,reqno]{amsart}
\usepackage[a4paper,margin=1in]{geometry}
\usepackage{amssymb}
\usepackage[expansion=false]{microtype}
\usepackage{hyperref}
\usepackage{xcolor}

\hypersetup{
    colorlinks,
    linkcolor={red!50!black},
    citecolor={blue!100!black},
    urlcolor={blue!100!black}
}

\numberwithin{equation}{section}

\theoremstyle{plain}
\newtheorem{lemma}{Lemma}[section]
\newtheorem{theorem}[lemma]{Theorem}
\newtheorem{corollary}[lemma]{Corollary}
\newtheorem{proposition}[lemma]{Proposition}

\theoremstyle{definition}
\newtheorem{definition}[lemma]{Definition}

\renewcommand{\Re}{\operatorname{Re}}
\renewcommand{\Im}{\operatorname{Im}}
\newcommand{\mods}[1]{\,(\mathrm{mod}\,{#1})}
\newcommand{\R}{\mathbb{R}}
\newcommand{\Z}{\mathbb{Z}}
\newcommand{\supp}{\operatorname{supp}}
\newcommand{\sym}{\operatorname{sym}}
\newcommand{\SL}{\operatorname{SL}}
\newcommand{\PSL}{\operatorname{PSL}}
\newcommand{\dd}{\mathrm{d}}

\newcommand{\bea}{\begin{equation}}
\newcommand{\eea}{\end{equation}}
\newcommand{\bna}{\begin{equation*}}
\newcommand{\ena}{\end{equation*}}

\title[Shifted convolution sums and quantum ergodicity]{Shifted convolution sums and quantitative quantum~ergodicity in short spectral intervals}

\author{Hui Wang}
\address{The University of Hong Kong Shenzhen Institute of Research and Innovation,
Shenzhen, Guangdong 518057, China}
\email{wh0315@mail.sdu.edu.cn}

\author{Xin Wang}
\address{Yau Mathematical Sciences Center, Tsinghua University, Beijing 100048, China}
\email{wang\_xin@tsinghua.edu.cn}

\author{Tengyou Zhu}
\address{Data Science Institute, Shandong University, Jinan, Shandong 250100, China}
\email{tengyou.zhu@sdu.edu.cn}



\date{}
\begin{document}
\begin{abstract}
For Hecke--Maass cusp forms of level one, we estimate the variance
of smoothed shifted convolution sums of length $N\ll T$ uniformly
in the shift $|m|<\sqrt N$. We also establish quantitative quantum
ergodicity on the modular surface. Both results hold in spectral
intervals as short as $T^{1/5}$. 
\end{abstract}
\maketitle

\section{Introduction}
Let $\Gamma=\SL_2(\Z)$ and let $\mathbb X=\Gamma\backslash\mathbb H$
be the modular surface with hyperbolic measure $\dd V=\dd x\,\dd y/y^2$.
Let $\{u_j\}$ be an orthonormal basis of Hecke--Maass cusp forms on
$\mathbb X$ with Laplace eigenvalues $1/4+t_j^2$. We take $t_j\ge0$ and write $z=x+\mathrm i y$ with $y>0$. For
$F\in C_c^\infty(\mathbb X)$, put
\begin{align*}
 D_j(F):= & ~\int_{\mathbb X} F(z)|u_j(z)|^2\,\dd V
       -\frac3\pi\int_{\mathbb X}F(z)\,\dd V,
\end{align*}
where the factor $3/\pi$ reflects $\operatorname{vol}(\mathbb X)=\pi/3$.
The quantum unique ergodicity conjecture of Rudnick and Sarnak \cite{RS}
predicts the equidistribution of  eigenfunctions on compact
negatively curved manifolds. 

For Hecke--Maass cusp forms on the
modular surface, the work of Lindenstrauss \cite{Lin} and
Soundararajan \cite{Sou} shows that $D_j(F)=o_F(1)$ as $t_j\to\infty$.
For fixed $F$, Huang \cite[Theorem~1.1]{Hua} proved the pointwise bound
$D_j(F)\ll_F(\log t_j)^{-1/50}$. Thorner \cite[Theorem~1.1]{Thorner}
and Zenz \cite[Theorem~1.1]{Zenz} independently obtained logarithmic rates of convergence.

Much stronger bounds are available on average over the spectrum. Building on
earlier work of Zelditch \cite{Zel}, Luo and Sarnak \cite[Theorem~1.2]{LS95}
showed that
\[
 \sum_{t_j\le T}|D_j(F)|^2\ll_{F,\varepsilon}T^{1+\varepsilon},
\]
which by Weyl's law implies a root mean square bound of
$O_{F,\varepsilon}(T^{-1/2+\varepsilon})$ for $D_j(F)$ over $T<t_j\le 2T$.

In this paper
we study the mean square of $D_j(F)$ over short spectral intervals
$|t_j-T|<\Delta$, where $\Delta=T^\theta$ with $0<\theta<1$ fixed. We ask how
small $\theta$ can be taken while retaining the root mean square decay rate
$O_{F,\varepsilon}(T^{-1/2+\varepsilon})$. Since Weyl's law gives $\#\{j:|t_j-T|<\Delta\}\sim T\Delta/3$, the
desired mean square estimate takes the form
\[
 \sum_{|t_j-T|<\Delta}|D_j(F)|^2\ll_{F,\theta,\varepsilon}\Delta T^\varepsilon.
\]

To explain the connection with shifted convolution sums, let
$\Gamma_\infty$ be the stabilizer of $\infty$ in $\Gamma$. For
$m\in\Z$ and $h\in C_c^\infty(0,\infty)$, define
\begin{align*}
 P_{m,h}(z):= & ~\sum_{\gamma\in\Gamma_\infty\backslash\Gamma}
 h(\Im(\gamma z))\exp\bigl(2\pi\mathrm i m\Re(\gamma z)\bigr).
\end{align*}
This is an incomplete Eisenstein series for $m=0$ and an incomplete
Poincar\'e series for $m\ne0$. 
By the Poincar\'e expansion of Luo and Sarnak \cite[\S\,4]{LS95},
it suffices to treat $D_j(P_{m,h})$ for each $m$. The case $m=0$ leads
to the Rankin--Selberg method. Put
$\widetilde\rho_j(n)=\rho_j(n)/\sqrt{\cosh(\pi t_j)}$.
For $m\ne0$, unfolding and integrating in $x$ give a shifted sum
(see \cite[Lemma~5.2]{JJ})
\[
 D_j(P_{m,h})=\sum_{n\in\Z\setminus\{0,-m\}}
 \widetilde\rho_j(n+m)\overline{\widetilde\rho_j(n)}\,W_{j,m,h}(n),
\]
where
\[
 W_{j,m,h}(n)=\cosh(\pi t_j)\int_0^\infty h(y)
 K_{\mathrm i t_j}(2\pi|n|y)K_{\mathrm i t_j}(2\pi|n+m|y)\,\frac{\dd y}y.
\] To separate the dependence on $t_j$,
we use Jung's formula \cite[Theorem~5.1]{JJ} and Mellin inversion
on the longer dyadic ranges.

In the holomorphic case, Luo and Sarnak \cite{LS,LS04} used shifted
convolution sums to study mass equidistribution in short intervals
of weights and to determine the quantum variance. For Hecke--Maass
cusp forms, Jung \cite[Corollary~1.9]{JJ} established
a variance bound for $P_{m,h}$ at $\Delta=T^{1/3}$, uniformly for
$|m|<T^\kappa$ with $\kappa>0$ sufficiently small.

For the zero frequency $m=0$, the Rankin--Selberg method reduces the problem to
estimating the second moment of $L(1/2+\mathrm i v,\sym^2 u_j)$. Khan and Young
\cite[Theorem~1.3]{KY} obtained the sharp bound
$O_\varepsilon(\Delta T^{1+\varepsilon})$ for this moment whenever
$\Delta\ge T^{1/5+\varepsilon}$ and $|v|\ll T^\varepsilon$. They also pointed out its
consequence for the contribution of the Eisenstein spectrum to the quantum variance. 
Frolenkov \cite{Fro} gave another proof at the central point $v=0$.

For a fixed even Hecke--Maass cusp form $\varphi_0$, Watson's formula \cite{Wat}
relates the variance of $\langle|u_j|^2,\varphi_0\rangle$ to a weighted first
moment of $L(1/2,\sym^2 u_j\otimes\varphi_0)$, as observed by Khan and Young
\cite[\S\,1.2]{KY}. For compactly supported $F$,
we work directly with the incomplete Poincar\'e series.
The main difficulty is to
control the mean square of the sums with nonzero shifts uniformly in $m$.
\subsection{Main results}
We use the normalized coefficients $\widetilde\rho_j(n)$ defined above,
with the Fourier expansion of $u_j$ as in \S\,\ref{Preliminaries}.

\begin{theorem}
\label{thm}
Let $1/5\le\theta<1$ and $\varepsilon>0$ be fixed. Assume that $\psi \in C_c^\infty\left(0,\infty\right)$ is supported on $(1/L_\psi,L_\psi) \subset\left(0,\infty\right)$ for some fixed $L_\psi>1$. Let $N$ be a parameter satisfying $1 \ll N \ll T$. Then there exists $A\in\mathbb N$ depend
ing only on $\theta$ and $\varepsilon$ such that
\begin{equation}\label{eq1.2}
\begin{aligned}
 &\sum_{|t_j-T|<T^\theta}\left| \sum_{\substack{n\ge1\\n+m\ge1}} \widetilde\rho_j(n+m)\overline{\widetilde\rho_j(n)} \psi\left(\frac{\pi n}N\right)-\mathbf1_{m=0}\frac{12N}{\pi^3} \int_0^\infty \psi\left(y\right)\mathrm d y\right|^2 \\
 &\qquad\ll_{\varepsilon,\theta,L_\psi} N T^{1+\theta+\varepsilon}\|\psi\|_{W^{A,\infty}}^2
\end{aligned}
\end{equation}
holds uniformly for all integers $m$ with $|m|<N^{1/2}$.
\end{theorem}

Jung \cite[Theorem~1.7]{JJ} proved \eqref{eq1.2} for $1/3<\theta<1$
with an additional factor $1+|m|^{3/2}$ on the right.
Theorem~\ref{thm} shortens the spectral interval to $T^{1/5}$ and
removes this factor throughout the range $|m|<N^{1/2}$.

For comparison, when $N=T$ and $m>0$ is fixed, Huang
\cite[Proposition~4.1]{Hua} and Zenz \cite[Proposition~1.2]{Zenz} obtained
logarithmic savings for individual forms in sums of
$|\widetilde\rho_j(n+m)\widetilde\rho_j(n)|$ under the assumption that
$L(1,\sym^2 u_j)$ is sufficiently small. By contrast, \eqref{eq1.2} exploits
cancellation over $n$ on average over $j$ and requires no hypothesis on
$L(1,\sym^2 u_j)$.

As a consequence, we shorten the spectral interval in Jung's estimate for
incomplete Poincar\'e series from $T^{1/3}$ to $T^{1/5}$.

\begin{corollary}\label{cor:poincare}
Fix $\varepsilon>0$ and $L>1$. There exist $\kappa>0$ and
$A\in\mathbb N$, both depending only on $\varepsilon$, such that
\begin{equation}\label{eq:poincare-variance}
 \sum_{|t_j-T|<T^{1/5}}|D_j(P_{m,h})|^2
 \ll_{\varepsilon,L} T^{1/5+\varepsilon}\|h\|_{W^{A,\infty}}^2
\end{equation}
uniformly for $|m|\le T^\kappa$ and $h\in C_c^\infty((1/L,L))$.
\end{corollary}

Expanding $F$ in incomplete Poincar\'e series and summing over the
Fourier modes, we deduce the following result.

\begin{corollary}\label{cor:compact-observables}
Let $\mathcal K\subset\mathbb X$ be compact and $\varepsilon>0$.
There is an integer $s=s(\varepsilon)$ such that, for every
$F\in C_c^\infty(\mathbb X)$ supported in $\mathcal K$,
\begin{align*}
\sum_{|t_j-T|<T^{1/5}}|D_j(F)|^2
 \ll_{\varepsilon,\mathcal K} & ~T^{1/5+\varepsilon}\|F\|_{C^s}^2.
\end{align*}
The norm is taken in a fixed finite collection of charts covering
$\mathcal K$, using invariant lifts at elliptic points.
\end{corollary}
Restricting the sum in the estimate of Luo and Sarnak by positivity
loses a factor $T/\Delta$. Corollary~\ref{cor:compact-observables}
gives the desired bound for $\Delta=T^{1/5}$ with explicit dependence on $F$.

\subsection{Outline of the proof}
Suppose first that $1\le m<\sqrt N$. By the Hecke relations, the
shifted sum reduces to sums of Hecke eigenvalues
$\lambda_j(r(r+d))$ with $d\mid m$ and $r\asymp X=Nd/m$.
We apply the Kuznetsov trace formula at level $16$ and then Poisson
summation in the two variables arising from the square. For moduli $c\asymp C$, the
analysis in \S\,\ref{The analysis of I_N} leads to the parameters
\begin{align*}
 K=\frac{C^2T^2}{X^3},\qquad P=\frac{CT^2}{X^2},\qquad
 C\ll\frac{X^2T^{\varepsilon_0}}{T\Delta}.
\end{align*}
Here $\varepsilon_0>0$ is a sufficiently small auxiliary constant.
We first treat $\theta>1/5$.
When $K$ is large, both dual frequencies have size $K$.

For $C\ge d^2$, reciprocity and another application of Poisson
summation lead to two sums which may involve the same
square root modulo different powers of a prime. We construct a
periodic majorant in the dual variable for each of the two projected
measures. This allows us to apply the additive large sieve to each
sum with its own modulus of progression, as in
\S\S\,\ref{q2tail:sec-block} and~\ref{q2tail:sec-local}.

Suppose now that $C<d^2$. If $CK\le X$, the direct
estimate in Lemma~\ref{q2repair:direct-block} suffices. If $CK>X$,
we apply joint stationary phase followed by a second derivative
estimate to exploit the oscillation in both frequencies.

After removing the factor $T\Delta$ from the spectral weight,
the contribution of a block with large $K$ is
$\ll T^\varepsilon(X+K\sqrt P)$ for fixed $\psi$.
By the above bound for $C$,
\begin{align*}
 K\sqrt P = & ~\frac{C^{5/2}T^3}{X^4}
 \ll X\frac{T^{1/2}}{\Delta^{5/2}}T^{O(\varepsilon_0)}.
\end{align*}
For $\theta>1/5$ we can choose $\varepsilon_0>0$ sufficiently
small that $K\sqrt P\ll X$.
The endpoint $\theta=1/5$ follows by positivity.

For the nonzero frequencies in Corollary~\ref{cor:poincare},
a direct application of \eqref{eq1.2} on $|n|\asymp N$ would
cost a large power of $1+|m|T/N$ through the derivatives of
the Bessel kernel. For $N<T^{7/10}$ we use a trivial estimate
or the spectral large sieve. For $N\ge T^{7/10}$ we separate
the oscillation by Mellin inversion and apply
Proposition~\ref{q5red:mellin-uniform}, which is uniform in
the Mellin variable. The smaller range of shifts in this
application allows us to dispense with
Proposition~\ref{prop:small-moduli}.
\subsection{Notation}
We write $e(x)=\exp(2\pi\mathrm i x)$ and $e_c(x)=e(x/c)$.
If $(a,c)=1$, we write $\overline a$ for the inverse
of $a$ modulo $c$ when the modulus is clear from the context.  We write $t_+=\max(t,0)$ for real $t$,
and $(a,b)$ for the nonnegative greatest common divisor of integers $a,b$.
A star on a sum over residue classes restricts the summation to
reduced residue classes. In particular, the Kloosterman sum is
\begin{align*}
 S(m,n;c):= & ~\sideset{}{^*}\sum_{a\mods c}
 e_c(ma+n\overline a).
\end{align*}
For a nonzero integer $n$ and a prime $p$, we write $p^v\Vert n$
if $v=v_p(|n|)$. We set $v_p(0)=+\infty$.
For $n\ge1$, $\varphi(n)$ denotes Euler's totient. We denote by $\omega(n)$ and $\operatorname{rad}(n)$
the number and the product of the distinct prime divisors of $n$,
respectively. For positive odd $n$, $\bigl(\frac an\bigr)$ denotes the Jacobi
symbol. The functions $\mu$ and $\tau$ denote the M\"obius and
divisor functions, respectively. We write $\mathbf1_{\mathcal A}$
for the indicator of a condition $\mathcal A$.

For $f\in C_c^\infty(0,\infty)$ and an integer $A\ge0$, we use the Mellin transform
\begin{align*}
 (\mathcal M f)(s):=\int_0^\infty f(y)y^{s-1}\,\dd y
\end{align*}
and the norm
\begin{align*}
 \|f\|_{W^{A,\infty}}:=\sum_{a=0}^A\|f^{(a)}\|_\infty.
\end{align*}
The symbols $A\ll B$ and $A=O(B)$ mean $|A|\le C|B|$ for some constant
$C>0$. For $A,B>0$,
$A\asymp B$ means $A\ll B\ll A$. The constant $\varepsilon>0$ is
arbitrarily small and may vary at each occurrence.

\section{Preliminaries}\label{Preliminaries}
\subsection{Fourier expansions and the Kuznetsov trace formula}
Let $\{u_j\}_{j=1}^\infty$ be an orthonormal basis of
Maass cusp forms of level $q$, where $u_j$ has Laplace eigenvalue
$\frac14+t_j^2$. Choose the basis to consist of even and odd forms,
with $u_j(-\overline z)=u_j(z)$ and $u_j(-\overline z)=-u_j(z)$,
respectively.
Each $u_j(z)$ has the Fourier expansion
\bna
u_j(z)=\sqrt y\sum_{n\in\mathbb Z\setminus\{0\}} \rho_j(n)K_{\mathrm i t_j}(2\pi |n|y)e(nx), \quad z=x+\mathrm i y\in \mathbb H,
\ena
where $K_\alpha(x)$ is the modified Bessel function of the second kind of order $\alpha$.
When $q=1$, we choose the basis to diagonalize all the Hecke
operators. If $\lambda_j(n)$ is the real $n$-th Hecke eigenvalue of $u_j$,
then
\bna
\rho_j(\pm n)=\rho_j(\pm1)\lambda_j(n), \quad n\geq 1.
\ena
At level $1$, we have $\rho_j(1)\neq0$ and
\begin{equation}\label{rho cosh}
t_j^{-\varepsilon} \ll \frac{|\rho_j\left(1\right)|^2 }{\cosh(\pi t_j)} \ll t_j^\varepsilon
\end{equation}
by the bounds for the first Fourier coefficient in \cite[\S\,2.6, Eq.\,(30)]{HM} and \cite[Corollary~0.3]{HL}.
At each inequivalent cusp $\mathfrak a$ of $\Gamma_0(q)$, 
let $E_{\mathfrak a}(z, \frac12+\mathrm i t)$
be the associated Eisenstein series with Fourier expansion
\begin{equation*}
E_{\mathfrak a}(z, \frac12+\mathrm i t)=\mathbf1_{\mathfrak a=\infty}y^{\frac12+\mathrm i t}
+\varphi_{\mathfrak a}\bigg(\frac12+\mathrm i t\bigg)y^{\frac12-\mathrm i t}
+y^{\frac12}\sum_{n\in\mathbb Z\setminus\{0\}}\tau_{\mathfrak a}(n,t)K_{\mathrm i t}(2\pi |n|y)e(nx),
\end{equation*}
where $\varphi_{\mathfrak a}(s)$ is meromorphic on $\mathbb C$.

We use the following form of the Kuznetsov trace formula
(see \cite[Theorem~16.3]{IK} and \cite[Lemma~2.1]{KY}).
\begin{lemma}\label{lemma: KTF}
Suppose that for some $\delta_h>0$ the function $h(t)$ is even,
holomorphic in the strip $|\Im(t)|\leq \frac12+\delta_h$, and
satisfies $h(t)\ll (1+|t|)^{-2-\delta_h}$. For positive integers $m,n$, we have
\begin{equation*}
\begin{split}
\sum_j\rho_j(m)&\overline{\rho_j(n)}\frac{h(t_j)}{\cosh(\pi t_j)}
+\frac1{4\pi}\sum_{\mathfrak a}\int_{-\infty}^\infty\tau_{\mathfrak a}(m,t)\overline{\tau_{\mathfrak a}(n,t)}\frac{h(t)\mathrm d t}{\cosh(\pi t)}\\
&=\mathbf1_{m=n}\frac1{\pi^2}\int_{-\infty}^\infty h(r)r\tanh(\pi r)\mathrm d r
+\frac1\pi\sum_{c\ge1,\,q\mid c} c^{-1}S(m,n;c)H_\infty\left(\frac{4\pi\sqrt{mn}}c\right),
\end{split}
\end{equation*}
where $J_\alpha$ is the Bessel function of the first kind and
\bea\label{H_infty}
H_\infty(x)=\mathrm i \int_{-\infty}^\infty
\frac{J_{2\mathrm i r}(x)-J_{-2\mathrm i r}(x)}{\cosh(\pi r)}h(r)r\mathrm d r.
\eea
\end{lemma}

\subsection{Gauss sums}

For $a\in\Z$ and $c\ge1$ put
$\mathfrak G(a;c)=\sum_{x\mods c}e_c(ax^2)$.
For $(2a,c)=1$ we have
$\mathfrak G(a;c)=\epsilon_c\sqrt c\left(\frac ac\right)$,
where $\epsilon_c=1$ or $\mathrm i$ according as $c\equiv1$ or $3\pmod4$.
If $2^v\Vert c$, we define $\delta=\delta(c)\in\{0,1\}$ by
\bea\label{delta}
\delta \equiv v \pmod2.
\eea
We use the following evaluation from \cite[Lemma 5.1]{KY}.
\begin{lemma}\label{Character}
Suppose $c=2^v c_o$ with $v\geq 2$, $c_o$ odd and $(a, c)=1$. Then
\bna
\mathfrak G(a;c)=\epsilon_{c_o}c^{1/2}\left(\frac{a2^\delta}{c_o}\right)
\left\{
\begin{aligned}
&1+e_4(ac_o), \,\, &&\,\delta=0;\\
&\sqrt2 e_8(ac_o), \,\,&& \,\delta=1.
\end{aligned}
\right.
\ena
\end{lemma}

\subsection{Stationary phase}

We use \cite[Definition~4.1 and Lemmas~4.2--4.3]{KY} (see also \cite{BKY,KPY}).
Let $\mathfrak I$ be an index set and let $\mathfrak X_\lambda\ge1$
be a real number for each $\lambda\in\mathfrak I$.
\begin{definition}
\label{inert}
A family $\{w_\lambda\}_{\lambda\in\mathfrak I}$ of smooth
functions supported on a product of dyadic intervals in $\R_{>0}^d$ is called $\mathfrak X$-inert if for each $j=(j_1,\ldots,j_d)\in \Z_{\geq 0}^d$ we have
\begin{equation}
\label{inertproperty}
 C_{\mathfrak I}(j):=\sup_{\lambda\in\mathfrak I}
 \sup_{x\in\R_{>0}^d}\mathfrak X_\lambda^{-|j|}
 \left|x_1^{j_1}\cdots x_d^{j_d}
 \partial_1^{j_1}\cdots\partial_d^{j_d}w_\lambda(x)\right|<\infty,
\end{equation}
where $x=(x_1,\ldots,x_d)$ and $|j|=j_1+\cdots+j_d$.
\end{definition}
By a slight abuse of terminology, we call a single function $1$-inert
(or simply inert) if it belongs to a family of $1$-inert functions.
In the next two lemmas we fix $\lambda$, write
$\mathfrak X=\mathfrak X_\lambda$, and take the phase to be real-valued.
All estimates are uniform in $\lambda$.
\begin{lemma}
\label{lemma:exponentialintegral}
 Suppose that $w=w_\lambda$ belongs to an $\mathfrak X$-inert family of functions
supported on $[Z, 2Z]$, so that $w^{(j)}(t) \ll_j (Z/\mathfrak X)^{-j}$ for all $j\ge0$.
Suppose also that $\phi$ is smooth and satisfies
$\phi^{(j)}(t) \ll_j Y/Z^j$ for all $j\ge2$ and all $t\in\supp(w)$,
where $Y/\mathfrak X \geq R$ for some $R \geq 1$.  Let
\begin{equation*}
 I = \int_\R w(t) e^{\mathrm i \phi(t)} \mathrm d t.
\end{equation*}
 If $|\phi'(t)| \gg \frac YZ$ for all $t$ in the support of $w$, then $I \ll_A Z R^{-A}$ for $A$ arbitrarily large.
\end{lemma}

\begin{lemma}
\label{lemma:exponentialintegralStatPhase}
 Suppose $w_\lambda$ is $\mathfrak X$-inert in $t_1, \dots, t_d$, supported on $t_1 \asymp Z$ and $t_i \asymp Z_i$ for $i=2,\dots, d$.  Suppose that on the support of $w_\lambda$, $\phi = \phi_\lambda$ satisfies
\begin{equation*}
 \frac{\partial^{a_1 + a_2 + \dots + a_d}}{\partial t_1^{a_1} \dots \partial t_d^{a_d}} \phi(t_1, t_2, \dots, t_d) \ll_{C_{\mathfrak I}} \frac{Y}{Z^{a_1}} \frac{1}{Z_2^{a_2} \dots Z_d^{a_d}},
\end{equation*}
for all $a_1, \ldots, a_d \in \Z_{\geq 0}$ with $a_1\ge 1$.
Suppose $\phi''(t_1, t_2, \dots, t_d) \gg \frac{Y}{Z^2}$, (here and below, $\phi'$ and $\phi''$ denote the derivative with respect to $t_1$) for all $t_1, t_2, \dots, t_d$ in the support of $w_\lambda$, and
for each $(t_2,\ldots,t_d)$ in the projection of the support, with the phase hypotheses valid on a fixed enlarged interval of $t_1$ containing the support and the critical point,
there exists $t_0 \asymp Z$ such that $\phi'(t_0, t_2, \dots, t_d) = 0$.
Suppose that $Y/\mathfrak X^2 \geq R$ for some $R\geq 1$.  Then
\begin{equation}
\label{eq:IasymptoticMainThm}
 I = \int_{\R} e^{\mathrm i \phi(t_1, \dots, t_d)} w_\lambda(t_1, \dots, t_d)\,\dd t_1
 = \frac{Z}{\sqrt{Y}} e^{\mathrm i \phi(t_0, t_2, \dots, t_d)} W_\lambda(t_2, \dots, t_d)
 + O_A(ZR^{-A}),
\end{equation}
for some $\mathfrak X$-inert family of functions $W_\lambda$, and where $A>0$ may be taken to be arbitrarily large.
The implied constant in \eqref{eq:IasymptoticMainThm} depends only on $A$ and on $C_{\mathfrak I}$ defined in \eqref{inertproperty}.
\end{lemma}

\section{Setup}\label{sec:setup}
Put $\Delta=T^\theta$. We may assume $\theta>1/5$, since
the endpoint follows by positivity from \eqref{eq1.2} with
$\theta=1/5+\varepsilon$.
We first consider $1\le m<\sqrt N$, for which
$d^2<dN/m\le N\ll T$ for every $d\mid m$.
Take the even admissible majorant
\[
 h_{T,\Delta}(r)=\exp(1)\left(
 e^{-(r-T)^2/(2\Delta^2)}+e^{-(r+T)^2/(2\Delta^2)}\right)^2 .
\]
This function satisfies $h_{T,\Delta}(r)\ge 1$ for $|r-T|\le\Delta$
and is nonnegative both on the real axis and on the imaginary spectral interval,
where the two summands inside the square are complex conjugates.
For real $r$ it has Gaussian decay away from the intervals
$|r\mp T|\le\Delta$, and its $j$-th derivative is $O_j(\Delta^{-j})$.
Put $\alpha_j=|\rho_j(1)|^2/\cosh(\pi t_j)$. By the Hecke relation,
\[
 \sum_n\lambda_j(n+m)\lambda_j(n)\psi(\pi n/N)
 =\sum_{d\mid m}\sum_{r\ge1}\lambda_j(r(r+d))\psi\left(\frac{\pi mr}{dN}\right).
\]
Cauchy's inequality over $d\mid m$ and $\tau(m)\ll_\varepsilon T^\varepsilon$ give
\begin{equation}\label{bound shifted sums}
\begin{aligned}
 &\sum_{|t_j-T|\le\Delta}\alpha_j
 \left|\sum_{n\ge1}\lambda_j(n+m)\lambda_j(n)
 \psi\left(\frac{\pi n}N\right)\right|^2\\
 &\quad\ll_\varepsilon T^\varepsilon\sum_{d\mid m}\sum_j
 \frac{h_{T,\Delta}(t_j)}{\cosh(\pi t_j)}
 \left|\sum_{r\ge1}\rho_j(r(r+d))\psi\left(\frac{\pi mr}{dN}\right)\right|^2.
\end{aligned}
\end{equation}
We apply Lemma~\ref{lemma: KTF} at level $16$ as in \cite[Eqs.\,(6.2)--(6.5)]{KY}.
The index is $24$, so $u_j\mapsto u_j/\sqrt{24}$ is an isometry.
By positivity, we may include the remaining discrete spectrum and the
continuous spectrum at the cost of a factor of $24$.
The geometric side is \(\mathcal D+\mathcal{ND}\), where
\[
 \mathcal D=\frac1{\pi^2}\sum_{d\mid m}\sum_{r_1,r_2\ge1}
 \mathbf1_{r_1(r_1+d)=r_2(r_2+d)}
 \psi\left(\frac{\pi mr_1}{dN}\right)\overline{\psi\left(\frac{\pi mr_2}{dN}\right)}
 \int_{\mathbb R}h_{T,\Delta}(t)t\tanh(\pi t)\,\dd t
\]
and
\[
 \begin{aligned}
 \mathcal{ND}&=\frac1\pi\sum_{d\mid m}\sum_{r_1,r_2\ge1}
 \psi\left(\frac{\pi mr_1}{dN}\right)\overline{\psi\left(\frac{\pi mr_2}{dN}\right)}\\
 &\quad\times\sum_{16\mid c}\frac{S(r_1(r_1+d),r_2(r_2+d);c)}c
 H_\infty\left(\frac{4\pi\sqrt{r_1r_2(r_1+d)(r_2+d)}}c\right).
 \end{aligned}
\]
Since $r\mapsto r(r+d)$ is strictly increasing,
$\mathcal D\ll N\Delta T^{1+\varepsilon}\|\psi\|_\infty^2$.

Choose a fixed $\Omega\in C_c^\infty((1/2,2))$ with $0\leq\Omega\leq1$
and $\sum_C\Omega(c/C)=1$ for $c\geq1$, where $C\in\{2^{r/2}:r\in\mathbb Z_{\ge0}\}$.
Insert this partition into $\mathcal{ND}$.
By evenness and a contour shift to $\Im(r)=-3/8$ in \eqref{H_infty},
$H_\infty(x)\ll T^{O(1)}x^{3/4}$ for $0<x\le1$ (see~\cite[Lemmas~2.10 and~3.4]{JJ}).
Since $x=4\pi\sqrt{r_1r_2(r_1+d)(r_2+d)}/c\ll T^2/c$, Weil's bound
allows us to restrict to $C\le T^{B_0}$ with error
$O_D(T^{-D}\|\psi\|_\infty^2)$ for $B_0$ sufficiently large in terms of $D$.

Using \cite[Eq.\,(3.13)]{JM} with reflected smooth cutoffs and
$t=T+\Delta u$ on the positive interval, as in \cite[Eqs.\,(6.7)--(6.12)]{KY},
we obtain
$H_\infty(x)=\frac2\pi(H_+(x)+H_-(x))$, where
\begin{equation}\label{eq:Kpm-definition}
H_\pm(x)=\Delta T e^{\pm \mathrm i x}
\int_{\mathbb R}
e^{\pm \mathrm i x(\cosh v-1)-2\mathrm i Tv}g_{\Delta,T}(\Delta v)\,\dd v
=:\Delta T e^{\pm \mathrm i x}K_\pm(x).
\end{equation}
Here $g_{\Delta,T}$ satisfies uniform Schwarz bounds and
$g_{\Delta,T}(-y)=\overline{g_{\Delta,T}(y)}$.
Fix $\varepsilon_0>0$ sufficiently small in terms of $\theta$ and $\varepsilon$.
With only polynomially many terms before Poisson summation, we may
insert a smooth even cutoff in $\Delta v/T^{\varepsilon_0}$, equal to
$1$ on $[-1,1]$ and supported on $[-2,2]$, with negligible error.

Let $\mathcal{ND}^+$ denote the contribution of $H_+$ to the
remaining blocks.
Set
\begin{equation}\label{eq:exact-Rd}
 \begin{aligned}
 R_d(x,y)&=2\sqrt{xy(x+d)(y+d)}-2xy-d(x+y)\\
 &=-\frac{d^2(x-y)^2}
 {2\sqrt{xy(x+d)(y+d)}+2xy+d(x+y)}.
 \end{aligned}
\end{equation}
For fixed $m$ and $d\mid m$ we suppress these parameters in $f_c$
and $I_N$. For $x,y>0$ define
\[
 f_c(x,y)=\psi\left(\frac{\pi mx}{dN}\right)\overline{\psi\left(\frac{\pi my}{dN}\right)}
 K_+\left(\frac{4\pi\sqrt{xy(x+d)(y+d)}}c\right)e_c(R_d(x,y)).
\]
We extend $f_c$ by zero outside the positive quadrant.
Thus, we have
\begin{equation}\label{eq:ND-plus-reduction}
 |\mathcal{ND}^+|\ll\Delta T\cdot
|\sum_{d\mid m}\mathcal S_d(N)|,
\end{equation}
where
\[
 \mathcal S_d(N)=\sum_C\sum_{16\mid c}\frac{\Omega(c/C)}c
 \sum_{r_1,r_2\ge1}
 S(r_1(r_1+d),r_2(r_2+d);c)
 e_c(2r_1r_2+d(r_1+r_2))f_c(r_1,r_2).
\]
Poisson summation in $r_1,r_2$ modulo $c$, as in
\cite[Eqs.\,(4.12)--(4.16)]{LS} and \cite[\S\,3.2.2]{JJ}, gives
\begin{equation}\label{eq:dyadic-c-block}
 \mathcal S_d(N)
 =\sum_C\sum_{16\mid c}\frac{\Omega(c/C)}{c^3}
 \sum_{k,\ell\in\Z}T_d(k,\ell;c)I_N(k,\ell,c),
\end{equation}
where
\bna
T_d(k, \ell; c)=\sum_{a, b \mods c}\,\sideset{}{^*}\sum_{t\mods c}
e\left(\frac{ta(a+d)+\overline t b(b+d)}c\right)
e\left(\frac{2ab+a(k+d)+b(\ell+d)}c\right),
\ena
and
\begin{equation}\label{eq:Ikellcdef}
 I_N(k,\ell,c)=\int_\R\int_\R f_c(x,y)e_c(-kx-\ell y)\,\dd x\,\dd y.
\end{equation}

\section{Character sum evaluations}
For $T_d(k,\ell;c)$ see \cite[Lemma~3.8 and Remark~3.9]{JJ}.
For $k=\ell=0$ compare \cite[\S\,2.1]{Zha} and \cite[Eq.\,(34)]{SZ} with equal shifts.
We require the precise dependence on $d$ and the power of $2$ dividing $c$.

Fix $d\ge1$ and write $c=2^jc_o$ with $c_o$ odd and $j=v_2(c)\ge4$.
By \eqref{delta}, $\delta\equiv j\pmod2$. Put
\begin{equation}\label{go}
     g=(k,c),\qquad
g=2^\alpha g_o,
\qquad
g_o=(g,c_o),
\qquad
h_o=\frac{c_o}{g_o}.   
\end{equation}
Define
\[
\mathfrak g_\delta(t, c_o)=
\left\{
\begin{aligned}
&1+e_4(tc_o), \,\, &&\,\delta=0,\\
&\sqrt2 e_8(tc_o), \,\,&& \,\delta=1.
\end{aligned}
\right.
\]
and, for $\eta\in\{0,1\}$, set
\[
\sigma_\eta=
\begin{cases}
(-1)^\eta, & \text{if }d\text{ is odd and }4\mid k,\\
1, & \text{otherwise}.
\end{cases}
\]

\begin{theorem}\label{character sums}
The sum $T_d(k,\ell;c)$ vanishes unless $(k,c)=(\ell,c)$.
In addition, we must have $4\mid k$ if $d$ is even and
$2\mid k$ if $d$ is odd.
Under these conditions, put $k'=k/g$ and $\ell'=\ell/g$.
Since $(\ell',h_o)=1$, we write $\overline{\ell'}$ for the inverse of $\ell'$ modulo $h_o$.
Then
\begin{equation}\label{Tdklc}
\begin{aligned}
 T_d(k,\ell;c)&=c^{3/2}\epsilon_{c_o}
   e_{4c}(-k\ell) e_{2c}(-d(k+\ell)) e_{2c}(-d^2) \\
 &\qquad\qquad\quad\times \mathcal B^{(2)}_{j,d}(k,\ell; c_o)
 \mathfrak S_{h_o}(k'\overline{\ell'}, -\overline{2^{j+2}}d^2; c_o),
\end{aligned}
\end{equation}
where for odd $c\ge1$, $h\mid c$ and integers $a,b$ we put
\begin{equation}
\mathfrak S_h(a, b; c)
=
\sideset{}{^*}\sum_{\substack{x\mods c\\x\equiv a \mods h}}
\left(\frac xc\right)
e_c\left(b(x+\overline x)\right)
\label{eq:odd-character-sum}
\end{equation}
and 
\begin{equation}
\mathcal B^{(2)}_{j,d}(k,\ell; c_o)=
\left(\frac{2^\delta}{c_o}\right)  
\sum_{\eta=0, 1} \sigma_\eta 
\underset{v\mods{2^{2+\delta}}}{\sideset{}{^*}\sum} \mathfrak g_\delta(v,c_o)
\sum_{u\in\mathcal U_{\eta,j}(v)}
e_{2^{j+2}}\left(-\overline{c_o}d^2(u+\overline u)\right)
\label{eq:dyadic-character-sum}
\end{equation}
denotes the $2$-adic part, which is $O(2^\alpha)$. Here $\overline{2^{j+2}}$ in the odd factor is taken modulo $c_o$,
and $\overline{c_o}$ and $\overline u$ in the dyadic factor are taken modulo $2^{j+2}$.
The latter phase is independent of the lift of $u$ from modulus $2^j$.
For fixed $k,\ell,c$, the summation set is 
\[
\mathcal U_{\eta,j}(v)=
\left\{
u\mods{2^j}:
\begin{array}{l}
u\equiv v\mods{2^{2+\delta}},\\[0.2em]
k'-u\ell'\equiv \eta 2^{j-\alpha}\mods{2^{j+1-\alpha}}
\end{array}
\right\},
\]
and
\[
\#\mathcal U_{\eta,j}(v)
=2^{\min(j-2-\delta, \alpha-1)},
\qquad\text{when the congruences are compatible}.
\]
\end{theorem}

\begin{proof}
Following \cite[Lemma~5.3]{KY}, we replace $a$ by $a-\overline t b$
and sum over $b$. With the shift $d$ this gives
\bna
T_d(k, \ell; c)=c
\sideset{}{^*}\sum_{\substack{t \mods c\\k\equiv t\ell \mods c}}\,\sum_{a\mods c}
e_c\left(ta^2 +((t+1)d+k)a\right).
\ena
Thus $(k,c)=(\ell,c)$ is necessary. The translation $a\mapsto a+c/2$
forces $2\mid k$, hence $2\mid\ell$. With $w_t=((t+1)d+k)/2$,
the inner sum is $e_c(-\overline t w_t^2)\mathfrak G(t;c)$.
If $d$ is even and $2\Vert k$, then $w_t$ is odd.
The translation $t\mapsto t+c/2$ preserves the congruence $k\equiv t\ell\pmod c$, the Jacobi symbol, and the factor $\mathfrak g_\delta(t, c_o)$ by Lemma~\ref{Character}, but reverses the sign of the phase $e_c(-\overline t\,w_t^2)$,
since $w_{t+c/2}^2\equiv w_t^2$ and $\overline{t+c/2}\equiv\overline t+c/2\pmod c$.
It follows that $T_d(k,\ell;c)=0$, proving that $4\mid k$
is necessary when $d$ is even.

Write $k-t\ell=m'c$ and let $\eta\in\{0,1\}$ be the parity of $m'$.
Since $\ell$ is even, $\eta$ is independent of the lift of $t$.
Taking $\overline t$ modulo $4c$, we have
\[
\begin{aligned}
 \overline t((t+1)d+k)^2
 \equiv d^2(t+\overline t)+2d(d+k+\ell)+k\ell+(2d+k)\overline t\,m'c\pmod{4c}.
\end{aligned}
\]
The last term contributes the factor $(-1)^{(d+k/2)m'}=\sigma_\eta$
by the parity restrictions above. Thus Lemma~\ref{Character} gives
\begin{equation}\label{t sum}
\begin{aligned}
 \frac{T_d(k,\ell;c)}{c^{3/2}\epsilon_{c_o}}&=
 e_{2c}(-d^2)e_{2c}(-d(k+\ell))e_{4c}(-k\ell) \\
 &\quad\times \sum_{\eta=0, 1}\sigma_\eta
 \sideset{}{^*}\sum_{\substack{t\mods c\\k-t\ell \equiv \eta c \mods{2c}}}
 \left(\frac{t2^\delta}{c_o}\right)
 e_{4c}\left(-d^2(t+\overline t)\right)
 \mathfrak g_\delta(t, c_o).
\end{aligned}
\end{equation}
Since $h_o$ is odd and $(\ell',h_o)=1$, the congruence on $t$
in the inner sum is equivalent to
\begin{equation}\label{t congruences}
\left\{
\begin{aligned}
&t\equiv k'\overline{\ell'} \pmod {h_o},  \\
&k'-t\ell'\equiv\eta 2^{j-\alpha} \pmod {2^{j+1-\alpha}}.
\end{aligned}
\right.
\end{equation}

We fix $t\equiv v\pmod{2^{2+\delta}}$, so that the factor
$\mathfrak g_\delta(v,c_o)$ is constant. By reciprocity
\bea\label{reciprocity}
\frac{\overline s}r+\frac{\overline r}s\equiv \frac1{rs} \pmod1,
\eea
where $r,s$ are coprime positive integers, $s\overline s\equiv 1 \pmod r$ and $r\overline r\equiv 1 \pmod s$, we have
\[
\begin{aligned}
e_{2^{j+2}c_o}\left(-d^2(t+\overline t)\right)
=
e_{2^{j+2}}\left(-\overline{c_o}d^2(t+\overline t)\right) 
e_{c_o}\left(-\overline{2^{j+2}}d^2(t+\overline t)\right),
\end{aligned}
\]
with inverses modulo the respective denominators.
By the Chinese remainder theorem, we write $t\bmod c$ as the $x\equiv t\pmod{c_o}$ and
$u\equiv t\pmod{2^j}$. It follows from~\eqref{t congruences} that
\begin{align*}
 x\equiv k'\overline{\ell'}\pmod{h_o},
 \qquad u\in\mathcal U_{\eta,j}(v).
\end{align*}
Since $\ell'$ is odd for $\alpha<j$
and $v$ already fixes the parity of $u$ for $\alpha=j$, we get
\[
\#\mathcal U_{\eta,j}(v)
=2^{j-\max(2+\delta,\ j+1-\alpha)}
=2^{\min(j-2-\delta,\ \alpha-1)}.
\]

Since $tu\equiv u^2\equiv1\pmod8$, we have
\[
 (t+\overline t)-(u+\overline u)
 \equiv (t-u)(1-\overline t\,\overline u)\equiv0\pmod{2^{j+2}}.
\]
The Chinese remainder theorem now separates the sum in \eqref{t sum}
into the factors \eqref{eq:odd-character-sum} and \eqref{eq:dyadic-character-sum},
giving \eqref{Tdklc}. The bound $O(2^\alpha)$ for the latter factor follows
from the count above.
\end{proof}

For $k\ell\ne0$, write
\begin{equation}
k=2^\nu k_o,\qquad \ell=2^\gamma \ell_o,
\label{eq:row-valuations}
\end{equation}
with \((c_ok_o\ell_o,2)=1\).  The condition
\[
        (k,c)=(\ell,c)
\]
is equivalent to
\begin{equation}
\alpha=\min(j,\nu)=\min(j,\gamma),
\qquad
g_o=(k_o,c_o)=(\ell_o,c_o).
\label{eq:common-row-gcd}
\end{equation}
Put
\begin{equation}\label{eq:odd-row-quotients}
 k_o=g_ok_o',\qquad \ell_o=g_o\ell_o',\qquad (k_o'\ell_o',h_o)=1.
\end{equation}
Then $k'=2^{\nu-\alpha}k_o'$ and $\ell'=2^{\gamma-\alpha}\ell_o'$.
The parity condition is
\[
        \nu,\gamma\ge2
        \quad (d\text{ even}),
        \qquad
        \nu,\gamma\ge1
        \quad (d\text{ odd}).
\]
Put $\Omega^\flat(t)=t^{-3/2}\Omega(t)$. With the conditions in \eqref{eq:common-row-gcd}
and $c=2^jc_o$, applying Theorem~\ref{character sums} in each block of
\eqref{eq:dyadic-c-block} gives
\begin{equation}\label{eq:full-character-expansion}
\begin{aligned}
 &\mathcal S_d(N)=\sum_C\sum_{16\mid c}\frac{\Omega(c/C)}{c^3}
   \sum_{\substack{k,\ell\\k\ell=0}}T_d(k,\ell;c)I_N(k,\ell,c)\\
 &\quad+\sum_C\frac1{C^{3/2}}
   \sum_{\substack{j\ge4,\ \nu,\gamma\\
   \min(j,\nu)=\min(j,\gamma)\\
   \nu,\gamma\ge2\text{ if }d\text{ even}\\
   \nu,\gamma\ge1\text{ if }d\text{ odd}}}
   \sum_{c_o\ \mathrm{odd}}
   \sum_{\substack{k_o,\ell_o\ \mathrm{odd}\\
   (k_o,c_o)=(\ell_o,c_o)}}
   \epsilon_{c_o}
   e_{4c}(-k\ell)e_{2c}(-d(k+\ell))\\
 &\qquad\times e_{2c}(-d^2)
   \mathcal B^{(2)}_{j,d}(k,\ell;c_o)
   \mathfrak S_{h_o}\bigl(k'\overline{\ell'},-\overline{2^{j+2}}d^2;c_o\bigr)
   \Omega^\flat(c/C)I_N(k,\ell,c).
\end{aligned}
\end{equation}

\section{The analysis of $I_N(k,\ell,c)$}\label{The analysis of I_N}
For each $d\mid m$, put
\begin{equation}\label{eq:X-scale}
 X=\frac{dN}m.
\end{equation}
Using the definition of $K_+$ in
\eqref{eq:Kpm-definition}, we write the integral in \eqref{eq:Ikellcdef} as
\begin{equation}\label{eq:Ikellc}
\begin{aligned}
 &I_N(k,\ell,c)=\int_{\mathbb R}\int_0^\infty\int_0^\infty
   \psi(\pi x/X)\overline{\psi(\pi y/X)}g_{\Delta,T}(\Delta v)e^{-2\mathrm i Tv}\\
 &\quad\times e_c\left(-kx-\ell y+R_d(x,y)
       +2\sqrt{xy(x+d)(y+d)}(\cosh v-1)\right)\,\dd x\,\dd y\,\dd v.
\end{aligned}
\end{equation}
\subsection{The complete phase and blocks with bounded frequencies}
\label{q2repair:complete-phase}
We work directly with \eqref{eq:Ikellc}, keeping the exact remainder
$R_d(x,y)$ from \eqref{eq:exact-Rd} in the phase. In the direct estimates,
including those for $C<d^2$, we use only the bound
$0\leq\Omega(c/C)\leq1$ in \eqref{eq:dyadic-c-block}.
We choose $A$ sufficiently large
before normalizing $\|\psi\|_{W^{A,\infty}}\le1$ and restore the norm in
\eqref{q2tail:all-blocks} by homogeneity.

For the large frequencies, compare \cite[Lemmas~3.7, 3.12 and~3.15--3.17]{JJ}
and \cite[Lemma~9.4]{KY}. The estimates below also cover $c\le d$
and the double zero frequency.

\begin{lemma}\label{q2repair:exact-phase-bounds}
Let $d^2<X\ll T$, $c\asymp C$, and put
\[
 K=C^2T^2/X^3,\qquad P=CT^2/X^2.
\]
For all $C$ and all $k,\ell$, we have the uniform bound
$I_N(k,\ell,c)\ll X\sqrt C$.
Moreover, for any sufficiently small fixed $\varepsilon_0>0$,
$I_N(k,\ell,c)$ is negligible uniformly in $k$ and $\ell$ unless
\begin{equation}\label{C large}
 C\ll\frac{X^2T^{\varepsilon_0}}{T\Delta}.
\end{equation}
The following assertions hold for some fixed constant $K_0$ depending
only on the support of $\psi$.

(1) If $K<K_0$ and $(k,\ell)\ne(0,0)$, then $I_N(k,\ell,c)$ is
negligible unless $|k|,|\ell|\ll 1$.

(2) If $K\geq K_0$, then $I_N(k,\ell,c)$ is negligible unless
$k,\ell>0$ and $k\asymp\ell\asymp K$. In this range,
\begin{align*}
 I_N(k,\ell,c)
 \ll & ~T^{O(\varepsilon_0)}\frac{X\sqrt C}P
 = T^{O(\varepsilon_0)}\frac{X^3}{T^2\sqrt C}.
\end{align*}

(3) Let $\delta_*>0$ be fixed and take $\varepsilon_0$ sufficiently
small in terms of $\delta_*$. If $K<K_0$ and $P\geq T^{\delta_*}$, then
$I_N(0,0,c)=O_D(T^{-D})$ for every $D>0$, uniformly in $C$.
\end{lemma}
\begin{proof}
Set
\[
 a_0=d/2,\quad t=x+a_0,\quad u=y+a_0,\quad
 \mathcal Q=\sqrt{(t^2-a_0^2)(u^2-a_0^2)},\quad b_c=cT/(2\pi).
\]
By \eqref{eq:exact-Rd}, we have $R_d(x,y)=2\mathcal Q-2tu+2a_0^2$.
In these variables \eqref{eq:Ikellc} is
\[
\begin{aligned}
 I_N(k,\ell,c)
 &=e_c\bigl(2a_0^2+a_0(k+\ell)\bigr)
 \int_{a_0}^\infty\!\int_{a_0}^\infty
 \psi\left(\frac{\pi(t-a_0)}X\right)
 \overline{\psi\left(\frac{\pi(u-a_0)}X\right)}
 \\
 &\qquad\times e_c(-2tu-kt-\ell u)
 \left(\int_{\mathbb R}g_{\Delta,T}(\Delta v)e_c(2\mathcal Q\cosh v-2b_c v)\,\dd v\right)
 \dd t\,\dd u .
\end{aligned}
\]
On the support of the two $\psi$ factors, $t\asymp u\asymp X$
and $\mathcal Q\asymp X^2$.
Fix $\varepsilon_0>0$ sufficiently small in terms of $\theta$, and let
\[
 \varrho(v)=\frac{4\pi}c(\mathcal Q\cosh v-b_c v)
\]
be the phase of the $v$-integral. The cutoff inserted
before Poisson summation restricts the integral to
$|v|\leq 2T^{\varepsilon_0}/\Delta$. On this support,
\[
 \varrho'(v)=\frac{4\pi}c(\mathcal Q\sinh v-b_c)
 =-2T+O\!\left(\frac{X^2T^{\varepsilon_0}}{C\Delta}\right).
\]

If $C\gg X^2T^{\varepsilon_0}/(T\Delta)$ with a sufficiently large
constant, then $|\varrho'(v)|\gg T$ on the support of the cutoff.
Repeated integration by parts in $v$ and the Schwarz bounds for $g_{\Delta,T}$ give
\[
 I_N(k,\ell,c)\ll_j \frac{X^2}\Delta
 \left(\frac\Delta T\right)^j\ll_D T^{-D}
\]
for $j$ sufficiently large in terms of $D$. Since only polynomially
many terms remain before Poisson summation by \S\,\ref{sec:setup},
we may restrict $C$ to \eqref{C large}.
By repeated integration by parts in $t$ and $u$, for each
$D>0$ there is a $B=B(D)>0$ such that
\begin{align*}
 \sum_{\max(|k|,|\ell|)>T^B}|I_N(k,\ell,c)|
 \ll_D & ~T^{-D}.
\end{align*}
Since $\mathcal Q\asymp X^2$ on the support and $c\asymp C$, we have
\[
 \varrho''(v)=\frac{4\pi \mathcal Q}c\cosh v\gg \frac{X^2}C.
\]
The second derivative test bounds the $v$-integral by
$O(\sqrt C/X)$, so integrating over $t,u\asymp X$ gives the uniform
bound $I_N(k,\ell,c)\ll X\sqrt C$.
The unique stationary point of $\varrho$ is
$v_0=\operatorname{arcsinh}(b_c/\mathcal Q)$. By \eqref{C large} we have $b_c/\mathcal Q\ll T^{\varepsilon_0}/\Delta=o(1)$,
and hence
\begin{equation}\label{eq:v-stationary-scale}
 \frac{\varrho''(v_0)}{\Delta^2}
 \asymp \frac{X^2}{C\Delta^2}
 \gg T^{1-\theta-\varepsilon_0}.
\end{equation}
After translating the range of $v$ to a positive dyadic interval, we apply
Lemma~\ref{lemma:exponentialintegralStatPhase} with
$Z=T^{\varepsilon_0}/\Delta$, $Y=X^2Z^2/C$, and inertness parameter
$T^{\varepsilon_0}$. By \eqref{eq:v-stationary-scale}, for any $D>0$ we obtain
\begin{align*}
 \int_{\mathbb R}g_{\Delta,T}(\Delta v)e^{\mathrm i\varrho(v)}\,\dd v
 = & ~\frac{\sqrt C}X e^{\mathrm i\varrho(v_0)}W(t,u,c)+O_D(T^{-D}),
\end{align*}
where $W$ is $T^{\varepsilon_0}$-inert in $t,u,c$ on the scales
$X,X,C$, respectively.

Since $\mathcal Q\cosh v_0=\sqrt{\mathcal Q^2+b_c^2}$, the resulting phase in $t,u$ is given by
\begin{equation}\label{q2repair:post-v-phase}
\varrho_1(t,u):=\frac{4\pi}c H(t,u)-\frac{2\pi}c(kt+\ell u)
 +\frac{4\pi a_0^2+2\pi a_0(k+\ell)}c,
\end{equation}
where on the support
\begin{equation}\label{eq:H-expansion}
\begin{aligned}
 H(t,u)&:=\sqrt{\mathcal Q^2+b_c^2}-b_c\operatorname{arcsinh}(b_c/\mathcal Q)-tu\\
 &=-\frac{b_c^2}{2tu}-\frac{a_0^2}2\left(\frac tu+\frac ut\right)
 +O\left(\frac{a_0^4}{X^2}+\frac{b_c^2a_0^2}{X^4}+\frac{b_c^4}{X^6}\right).
\end{aligned}
\end{equation}
The remainder in \eqref{eq:H-expansion} satisfies the same bound
after any fixed number of applications of $X\partial_t$ and
$X\partial_u$. Indeed, for $t/X,u/X\asymp1$ the Taylor expansion in $a_0/X$
and $b_c/X^2$ is uniform after these differentiations.
Differentiating $\varrho_1$ gives
\begin{equation}\label{eq:post-v-phase-derivatives}
 X\partial_t\varrho_1=\frac{2\pi X}c(2H_t-k),
 \qquad
 X\partial_u\varrho_1=\frac{2\pi X}c(2H_u-\ell).
\end{equation}
The expansion of $H$ gives
$H_t,H_u\ll b_c^2/X^3+d^2/X\ll K+1$.
If $|k|$ exceeds a sufficiently large multiple of $K+1$, we have
\[
 |X\partial_t\varrho_1|\gg \frac{|k|X}C,\qquad\text{and}\qquad
 (X\partial_t)^j\varrho_1\ll_j \frac{(K+1)X}C,\quad\text{for}\,\,j\geq2.
\]
Each integration by parts gains a factor
$\ll T^{\varepsilon_0}C/X\ll T^{-\theta+2\varepsilon_0}$. Applying the same
argument in $u$, we may restrict to $|k|,|\ell|\ll K+1$ up to a negligible error,
which proves (1) for $K<K_0$.

Suppose now that $K\ge K_0$.
In the coordinates $t/X,u/X$, the Hessian of $-b_c^2/(2tu)$ is
\[
 -\frac{b_c^2X^2}2
 \begin{pmatrix}
\frac2{t^3u} & \frac1{t^2u^2}\\[0.5em]
  \frac1{t^2u^2} & \frac2{tu^3}
 \end{pmatrix},
\]
which is negative definite with both eigenvalues of size $b_c^2/X^2$.
The remaining terms are smaller by
\[
 O\left(\frac{d^2X^2}{C^2T^2}+\frac{d^2}{X^2}+\frac{C^2T^2}{X^4}\right)
 =O\left(\frac{d^2}{KX}+\frac{d^2}{X^2}+\frac{P^2}{T^2}\right).
\]
By \eqref{C large} we have
\[
 K\ll X T^{2\varepsilon_0}/\Delta^2.
\]
Thus $K\ge K_0$ forces $X\gg\Delta^2T^{-2\varepsilon_0}$.
Since $d^2<X$, we may take $K_0$ sufficiently large and then $T$
sufficiently large in terms of $K_0$ to make the Hessian of the
remaining terms uniformly small compared with that of the leading term.
For the first derivatives we have
\begin{align*}
 \partial_t\left(-\frac{b_c^2}{2tu}\right)
  =\frac{b_c^2}{2t^2u},\qquad\text{and}\qquad
 \partial_u\left(-\frac{b_c^2}{2tu}\right)=\frac{b_c^2}{2tu^2}.
\end{align*}
Both derivatives are positive and of size $b_c^2/X^3$, while the first
derivatives of the remaining terms are smaller by the same factor
as above. It follows from \eqref{eq:post-v-phase-derivatives} that the
effective frequencies satisfy $k,\ell>0$ and $k\asymp\ell\asymp K$. Outside
these ranges,
\begin{align*}
 \max\{|X\partial_t\varrho_1|,|X\partial_u\varrho_1|\}
 \gg & ~\frac{KX}C=P\gg T^{1/2},
\end{align*}
so repeated integration by parts gives a negligible error.

Since $b_c^2/(t^2u)\asymp K(X/t)^2$ uniformly for $u\asymp X$ and
$k\asymp K$, we choose fixed $0<\eta_1<\eta_2$ so that
$[\eta_1,\eta_2]$ contains the support in $t/X$ and
\[
 \frac{b_c^2}{\eta_1^2X^2u}\geq 2k,\qquad\text{and}\qquad
 \frac{b_c^2}{\eta_2^2X^2u}\leq \frac k2.
\]
On this enlarged interval, $t,u\asymp X$ and $a_0/X=o(1)$, so the same
expansion of $H$ applies. Taking $K_0$ and then $T$ sufficiently large,
we have
\[
 \left|2H_t-\frac{b_c^2}{t^2u}\right|\leq \frac{b_c^2}{4t^2u},
\]
and the Hessian of $\varrho_1$ in the coordinates $t/X,u/X$ is negative definite with eigenvalues of size $P$. By \eqref{eq:post-v-phase-derivatives},
$\partial_t\varrho_1$ is positive at $t=\eta_1X$ and negative at
$t=\eta_2X$. Thus, for each such $u$, the equation
$\partial_t\varrho_1(t,u)=0$ has a unique solution $t_0(u)$ in this interval.
Since $\partial_t^2\varrho_1<0$, we apply
Lemma~\ref{lemma:exponentialintegralStatPhase} in $t/X$ to the
complex conjugate of the integral. Conjugating back, we obtain a
factor $P^{-1/2}$ and a reduced phase whose second derivative with respect to $u/X$ is
\begin{align*}
 X^2\left(\partial_u^2\varrho_1
 -\frac{(\partial_t\partial_u\varrho_1)^2}{\partial_t^2\varrho_1}\right)
 = & ~X^2\frac{\det D^2_{t,u}\varrho_1}{\partial_t^2\varrho_1},
\end{align*}
evaluated at $t=t_0(u)$. Since this derivative is negative and of
size $P$, the second derivative test in $u/X$ gives a further factor
$P^{-1/2}$ up to $T^{O(\varepsilon_0)}$.
Restoring the Jacobian $X^2$ and the amplitude from stationary phase
in $v$, we obtain
\begin{align*}
 I_N(k,\ell,c)
 \ll & ~T^{O(\varepsilon_0)}X^2\frac{\sqrt C}X\frac1P
 =T^{O(\varepsilon_0)}\frac{X\sqrt C}P.
\end{align*}
This proves~(2).

Next we suppose that $K<K_0$ and $P\geq T^{\delta_*}$.
For $k=\ell=0$, put
$\mathcal D_0=t\partial_t+u\partial_u$. Exact differentiation gives
\[
 \mathcal D_0 H=\sqrt{\mathcal Q^2+b_c^2}
 \left(\frac{t^2}{t^2-a_0^2}+\frac{u^2}{u^2-a_0^2}\right)-2tu
 \ge 2\bigl(\sqrt{\mathcal Q^2+b_c^2}-\mathcal Q\bigr)\gg b_c^2/X^2.
\]
Here the inequality follows from
$\mathcal Q\bigl(t^2/(t^2-a_0^2)+u^2/(u^2-a_0^2)\bigr)\ge 2tu$.
We have
\[
 \mathcal D_0\left(\frac tu+\frac ut\right)=0,\qquad
\text{and}\qquad
 \mathcal D_0^r\left(\frac1{tu}\right)=\frac{(-2)^r}{tu}.
\]
By the expansion in \eqref{eq:H-expansion}, for every fixed $r\geq1$,
\[
 \mathcal D_0^r H\ll_r(b_c^2+a_0^4)/X^2\ll_r b_c^2/X^2,
\]
since $a_0^4/b_c^2\ll X^2/(c^2T^2)\ll1$.
For $k=\ell=0$, \eqref{q2repair:post-v-phase} gives
$\mathcal D_0^r\varrho_1=(4\pi/c)\mathcal D_0^r H$ for $r\geq1$. Since $b_c^2/(cX^2)\asymp P$,
we have
\[
 \mathcal D_0\varrho_1\gg P,\qquad\text{and}\qquad
 \mathcal D_0^r\varrho_1\ll_r P,\quad\text{for}\,\,r\geq2.
\]
Absorbing the two $\psi$ factors into $W$, we integrate by parts to get
\begin{align*}
 \int_{a_0}^\infty\int_{a_0}^\infty W e^{\mathrm i\varrho_1}\,\dd t\,\dd u
 = & ~- \int_{a_0}^\infty\int_{a_0}^\infty e^{\mathrm i\varrho_1}
 (\mathcal D_0+2)\left(\frac W{\mathrm i\mathcal D_0\varrho_1}\right)\,\dd t\,\dd u .
\end{align*}
Since $\mathcal D_0^j W\ll_j T^{j\varepsilon_0}$ and
$\mathcal D_0^j[(\mathcal D_0\varrho_1)^{-1}]\ll_j P^{-1}$, repeating this step $M$ times
gives
\begin{align*}
 I_N(0,0,c)
 \ll_{M,D} & ~X\sqrt C\left(\frac{T^{\varepsilon_0}}P\right)^M+T^{-D}.
\end{align*}
As $P\geq T^{\delta_*}$, taking $\varepsilon_0<\delta_*/2$ and $M$ sufficiently
large gives $I_N(0,0,c)=O_D(T^{-D})$ for every $D>0$. This proves (3).
\end{proof}

By Lemma~\ref{q2repair:exact-phase-bounds}\,(2), for $K\ge K_0$
the effective frequencies satisfy
\begin{equation}\label{value of kl}
 k\asymp\ell\asymp K,\qquad k,\ell>0.
\end{equation}

\subsection{Direct estimates for the dyadic blocks}\label{sec:direct-blocks}
For each $C=2^{r/2}$, $r\in\Z_{\ge0}$, and bounded sequences
$a=(a_k)_{k\in\Z}$ and $b=(b_\ell)_{\ell\in\Z}$, define
the weighted sum associated with \eqref{eq:dyadic-c-block} by
\begin{align*}
 \mathcal S_{d,C}(a,b)
 := & ~\sum_{\substack{c\geq1\\16\mid c}}\frac{\Omega(c/C)}{c^3}
 \sum_{k,\ell\in\Z}
 a_k\overline{b_\ell}\,T_d(k,\ell;c)\,I_N(k,\ell,c).
\end{align*}
We omit $(a,b)$ when both sequences are identically one.
Thus $\mathcal S_d(N)=\sum_C\mathcal S_{d,C}$ by \eqref{eq:dyadic-c-block}.

\begin{lemma}\label{q2repair:direct-block}
Let $\varepsilon>0$. If $K\geq K_0$ and the complex sequences
$a=(a_k)$ and $b=(b_\ell)$ are supported on positive integers
$k\asymp K$ and $\ell\asymp K$, respectively, then
\begin{align*}
 \left|\mathcal S_{d,C}(a,b)\right|
 \ll_\varepsilon & ~T^\varepsilon C
 \lVert a\rVert_2\lVert b\rVert_2 .
\end{align*}
For $|a_k|,|b_\ell|\le1$, the
total contribution from $K<K_0$ and $(k,\ell)\ne(0,0)$ is
$O_\varepsilon(XT^\varepsilon)$.
\end{lemma}

\begin{proof}
By Theorem~\ref{character sums}, the sum $T_d(k,\ell;c)$ vanishes
unless $(k,c)=(\ell,c)$. In this case write $g=(k,c)=(\ell,c)=2^\alpha g_o$.
The odd sum in \eqref{eq:odd-character-sum} has at most $g_o$
terms, and the $2$-adic factor in \eqref{eq:dyadic-character-sum}
is $O(2^\alpha)$. Thus
\begin{align*}
 c^{-3/2}\left|T_d(k,\ell;c)\right| \ll & ~g .
\end{align*}

For $K\ge K_0$, we group by $g$ as in \cite[Lemma~3.10]{JJ}.
Counting the $O(C/g)$ moduli and applying Cauchy's inequality
on the multiples of $g$ in each frequency, we obtain by
Lemma~\ref{q2repair:exact-phase-bounds}\,(2)
\[
 |\mathcal S_{d,C}(a,b)|\ll T^{O(\varepsilon_0)}\frac X{CP}
 \sum_{g\ll K}\frac{CK}g\|a\|_2\|b\|_2
 \ll_\varepsilon T^\varepsilon C\|a\|_2\|b\|_2,
\]
since $XK/P=C$ and $\varepsilon_0$ is sufficiently small.

Now suppose that $K<K_0$. By Lemma~\ref{q2repair:exact-phase-bounds}\,(1),
only $O(1)$ pairs $(k,\ell)\ne(0,0)$ contribute significantly, and each
satisfies $|k|,|\ell|\ll 1$, so $g\ll 1$. Using the uniform bound in
Lemma~\ref{q2repair:exact-phase-bounds}, we get for each such pair
\begin{align*}
 \sum_{16\mid c}\frac{\Omega(c/C)}{c^3}
   \left|T_d(k,\ell;c)I_N(k,\ell,c)\right|
 \ll & ~T^{O(\varepsilon_0)}X\sqrt C\sum_{c\asymp C}c^{-3/2}
 \ll T^{O(\varepsilon_0)}X .
\end{align*}
Summing over the $O(\log T)$ effective dyadic values of $C$ gives
$O_\varepsilon(XT^\varepsilon)$.
\end{proof}

\begin{lemma}\label{q2direct:smallblocks}
The total contribution to $\mathcal S_d(N)$
in~\eqref{eq:full-character-expansion}
from $K<K_0$, including
the double zero frequency, is $O_{\varepsilon,L_\psi}(XT^\varepsilon
\|\psi\|_{W^{A,\infty}}^2)$.
\end{lemma}
\begin{proof}
By Lemma~\ref{q2repair:direct-block}, it remains to treat $(k,\ell)=(0,0)$.
For $\varepsilon_0$ sufficiently small in terms of $\varepsilon$,
the blocks with $P\geq T^{\varepsilon/3}$ are negligible by
Lemma~\ref{q2repair:exact-phase-bounds}\,(3). If $P<T^{\varepsilon/3}$,
then $C=PX^2/T^2\ll T^{\varepsilon/3}$. Using
$|T_d(0,0;c)|\leq c^2\varphi(c)\leq c^3$ and the uniform bound in
Lemma~\ref{q2repair:exact-phase-bounds}, we obtain
\begin{align*}
 \sum_{c\asymp C,\,16\mid c}c^{-3}|T_d(0,0;c)I_N(0,0,c)|
 \ll & ~X\sqrt C\sum_{c\asymp C}1
 \ll XC^{3/2}
 \ll XT^{\varepsilon/2}.
\end{align*}
Summing over the $O(\log T)$ effective dyadic blocks gives the stated bound.
\end{proof}

For the application in \S\,\ref{sec:poincare-application}, we also need
the preceding estimates when an extra factor $(x/y)^{\mathrm i\xi}$ is
inserted into \eqref{eq:Ikellc}. Denote the resulting integral by
$I_N^{(\xi)}$ and let $\mathcal S_{d,C}^{(\xi)}(a,b)$ be the block
obtained by replacing $I_N$ with $I_N^{(\xi)}$ in $\mathcal S_{d,C}(a,b)$.
We omit the superscript when $\xi=0$. As before, omitting $(a,b)$ means that both sequences are identically one. We say that $\xi\in\mathbb R$
is admissible for $X,d$ if
\[
 \frac{|\xi|\sqrt X}T\le T^{-1/5}
 \qquad\text{and}\qquad
 \frac{|\xi|d}X\le2.
\]

For admissible $\xi$, the estimates of
Lemmas~\ref{q2repair:exact-phase-bounds}--\ref{q2direct:smallblocks}
hold uniformly for $I_N^{(\xi)}$ and
$\mathcal S_{d,C}^{(\xi)}(a,b)$, under the same hypotheses on the coefficients
and with the same dependence on $\psi$.
Indeed, the factor $(x/y)^{\mathrm i\xi}$ leaves the $v$-integral
unchanged, so \eqref{C large} and the bound $X\sqrt C$ still hold.
The tails in $k,\ell$ remain negligible beyond a sufficiently large
power of $T$, since $|\xi|$ is polynomially bounded.
With $a_0=d/2$, $t=x+a_0$ and $u=y+a_0$, the phase
\eqref{q2repair:post-v-phase} becomes
\[
 \varrho_{1,\xi}(t,u)=\varrho_1(t,u)+\xi\log\frac{t-a_0}{u-a_0}.
\]
In the variables $t/X$ and $u/X$, the derivatives of
order $j\ge1$ of the second term are $O_j(|\xi|)$. By \eqref{eq:post-v-phase-derivatives},
the shifts in $k,\ell$ are $O(C|\xi|/X)$, where
\[
 \frac{C|\xi|}X
 =\sqrt K\,\frac{|\xi|\sqrt X}T
 \le \sqrt K\,T^{-1/5}.
\]

For $K<K_0$ these shifts are $o(1)$, so the argument in
Lemma~\ref{q2repair:exact-phase-bounds}\,(1) again reduces the analysis to
$O(1)$ pairs $(k,\ell)\ne(0,0)$.
For $k=\ell=0$, we use $\mathcal D_0$ as in the proof of
Lemma~\ref{q2repair:exact-phase-bounds}\,(3).
Since
\[
 \mathcal D_0\log\frac{t-a_0}{u-a_0}=\frac{a_0}{t-a_0}-\frac{a_0}{u-a_0},
\]
we have
\[
 \xi\mathcal D_0^j\log\frac{t-a_0}{u-a_0}\ll_j \frac{|\xi|d}X\ll1,
 \qquad\text{for}\quad j\ge1.
\]
Thus for $P\ge T^{\delta_*}$ we have
$\mathcal D_0\varrho_{1,\xi}=\mathcal D_0\varrho_1+O(1)\gg P$.
The same integrations by parts as in
Lemma~\ref{q2repair:exact-phase-bounds}\,(3) give
$I_N^{(\xi)}(0,0,c)\ll_D T^{-D}$ for every $D>0$.

For $K\ge K_0$ we have $|\xi|/P\le T^{-1/5}/\sqrt K$.
Hence the first and second derivatives of
$\xi\log((t-a_0)/(u-a_0))$ with respect to $t/X$ and $u/X$ are $o(P)$.
Thus the argument in the proof of
Lemma~\ref{q2repair:exact-phase-bounds}\,(2) applies without change and gives
\begin{align*}
 |I_N^{(\xi)}|\ll & ~T^{O(\varepsilon_0)}\frac{X\sqrt C}P,
\end{align*}
for $k,\ell>0$ with $k,\ell\asymp K$.
The counting argument of Lemma~\ref{q2repair:direct-block} and the trivial
estimate for the double zero frequency when $P<T^{\varepsilon/3}$ in
Lemma~\ref{q2direct:smallblocks} now apply unchanged.

\section{Reduction to Sali\'e sums and the large sieve}\label{q2tail:sec-block}

Choose $0<\varepsilon_0<\min(5\theta-1,1-\theta)/100$
sufficiently small in terms of $\varepsilon$.
Fix $1\le m<\sqrt N$ and $d\mid m$, and let $X$ be as in \eqref{eq:X-scale}.
For $c\asymp C$, put
\[
 V_0=\frac{CT}{X^2},\qquad K=XV_0^2,\qquad
 P=TV_0=\frac{KX}C.
\]
Throughout this section and \S\,\ref{q2tail:sec-local}
we assume \eqref{C large} and $K\ge K_0$. In the joint analysis below we consider only
$C\ge d^2$ or $C<d^2$ with $CK>X$. The remaining blocks are treated directly. For coefficients $|a_k|,|b_\ell|\le1$
supported on $k,\ell\asymp K$, Lemma~\ref{q2repair:direct-block}
gives the bound $T^\varepsilon CK$. To exploit cancellation in $c$,
we follow the approach outlined in \cite[\S\,1.3, (1.11)--(1.13)]{KY}
and apply Poisson summation in $c$ before evaluating \eqref{eq:Ikellc}.
This gives the same phase for both $C\ge d^2$ and $C<d^2$.

\begin{proposition}\label{q2tail:S4}
Suppose $C\ge d^2$. Let $(a_k)$ and $(b_\ell)$ be complex sequences
supported on $k\asymp K$ and $\ell\asymp K$, respectively. Then, for any $\varepsilon>0$,
\begin{equation}\label{q2tail:S4-bound}
 |\mathcal S_{d,C}(a,b)|
 \ll_{\theta,\varepsilon,L_\psi} T^\varepsilon\sqrt P\,
 \|a\|_2\|b\|_2\|\psi\|_{W^{A,\infty}}^2
\end{equation}
for some $A=A(\theta,\varepsilon)$.
The same bound holds for $\mathcal S_{d,C}^{(\xi)}(a,b)$
whenever $\xi$ is admissible and $|\xi|\le3\sqrt P$.
\end{proposition}

\begin{proposition}\label{prop:small-moduli}
Suppose $C<d^2$ and $CK>X$. Then we have
\begin{equation}\label{eq:small-moduli}
 |\mathcal S_{d,C}|\ll_{\theta,\varepsilon,L_\psi}T^\varepsilon
 \left(K\sqrt P+\frac{d^2X}T\right)\|\psi\|_{W^{A,\infty}}^2
\end{equation}
for some $A=A(\theta,\varepsilon)$.
\end{proposition}

In both propositions we have $V_0\ll T^{\varepsilon_0}/\Delta=o(1)$ and
$P=T\sqrt{K/X}\gg T^{1/2}$. The bound $d^2\le C\sqrt P$ follows
from $P\ge1$ when $C\ge d^2$, while in Proposition~\ref{prop:small-moduli}
the hypothesis $CK>X$ gives $d^4<X^2<CKX=C^2P$.

We set $\xi=0$ in Proposition~\ref{prop:small-moduli}.
In Proposition~\ref{q2tail:S4} we allow all the indicated twists.
We insert the factors $U^\dag(k/K)U^\dag(\ell/K)$ in the sum and
$V^\dag(v/V_0)$ in $I_N^{(\xi)}$, where $U^\dag,V^\dag\in C_c^\infty((0,\infty))$
are real-valued and extended by zero to the nonpositive half-line. We choose $U^\dag$ to equal $1$ on a fixed neighbourhood
of the effective ranges of $k/K$ and $\ell/K$ in
Lemma~\ref{q2repair:exact-phase-bounds}\,(2).
By \S\,\ref{sec:direct-blocks}, the twist $(x/y)^{\mathrm i\xi}$ shifts
these ratios by $O(C|\xi|/(KX))=O(|\xi|/P)=o(1)$, so the same cutoff suffices.

We localize $v$ to $v\asymp V_0$ as in \cite[Lemma~9.2]{KY}.
Denote the variables $x,y$ in \eqref{eq:Ikellc} by $x_0,y_0$, respectively.
With $s=v/V_0$ and $\mathcal Q=\sqrt{x_0y_0(x_0+d)(y_0+d)}\asymp X^2$,
the phase
\[
 \phi(s)=\frac{4\pi\mathcal Q}c\big(\cosh(V_0s)-1\big)-2Ps
\]
satisfies $\phi''(s)\asymp P$ on the support. Its unique stationary point
satisfies $\sinh(V_0s_0)=cT/(2\pi\mathcal Q)\asymp V_0=o(1)$.
Choose $V^\dag$ equal to $1$ on a fixed neighbourhood of all such
$s_0\asymp1$. Outside this neighbourhood $|\phi'|\gg P$ and
$\phi^{(j)}\ll_j P$ for $j\ge2$ on the truncated range. Thus each
integration by parts saves a factor $(1+\Delta V_0)/P\ll T^{-1/2+\varepsilon_0}$,
uniformly in $x_0,y_0,c$.

The absolute tail bound in the proof of Lemma~\ref{q2repair:exact-phase-bounds}
leaves only polynomially many terms. Using $|T_d(k,\ell;c)|\le c^3$
and $|a_k b_\ell|\le\|a\|_2\|b\|_2$, we obtain a total error from both cutoffs
of $O(T^{-10}\|a\|_2\|b\|_2)$ in \eqref{q2tail:S4-bound}
and $O(T^{-10})$ in \eqref{eq:small-moduli}.
Write $I_{N,\mathrm{loc}}^{(\xi)}$ for $I_N^{(\xi)}$ with the factor
$V^\dag(v/V_0)$ inserted. The two $U^\dag$ factors remain outside the integral.

\subsection{Reciprocity and M\"obius inversion}\label{sec6.1}
To prepare the sum over $c$ for Poisson summation, we use
the reciprocity identity \eqref{reciprocity} to separate the
periodic arithmetic factor from the smooth weight.
We use the notation of \eqref{go} and
\eqref{eq:row-valuations}--\eqref{eq:odd-row-quotients} and impose
the restrictions in \eqref{eq:full-character-expansion} for $k\ell\ne0$.

In the definition of $T_d$, write $r_1,r_2$ for the summation
variables $a,b$. The substitution $(r_1,r_2,t)\mapsto(r_2,r_1,\overline t)$ shows that $T_d(k,\ell;c)=T_d(\ell,k;c)$. When $\nu<\gamma$,
we interchange $k$ and $\ell$ as well as the two integration variables
in \eqref{eq:Ikellc}. This replaces $(a,b,\psi,\xi)$ by
$(\overline b,\overline a,\overline\psi,-\xi)$, so we may assume
that $\nu\ge\gamma$. Put
\[
 t=(k_o',\ell_o'),\qquad
 \mathfrak m=k_o'/t,\qquad \mathfrak n=\ell_o'/t.
\]
Define
\[
 G=\prod_{p\mid g_o}p^{v_p(c_o)},\qquad
 X_1=\prod_{p\mid g_o}p^{v_p(\mathfrak m)},\qquad
 X_2=\prod_{p\mid g_o}p^{v_p(\mathfrak n)}.
\]
Set $x=\mathfrak m/X_1$, $y=\mathfrak n/X_2$ and
$H=c_o/G$. Then
\begin{equation}\label{q2tail:row-labels}
 k=k(x)=2^\nu g_otX_1x,\qquad \ell=\ell(y)=2^\gamma g_otX_2y,\qquad c_o=GH
\end{equation}
and
\begin{align*}
 (X_1x,X_2y)=1,\qquad (xy,2g_o)=1,\qquad h_o=(G/g_o)H.
\end{align*}
Since $(k_o'\ell_o',h_o)=1$, we have
\[
 (G/g_o,tX_1X_2)=1,\qquad (H,2Gxyt)=1.
\]
The two row lengths are
\begin{equation}\label{q2tail:period-labels}
 N_1=\frac K{2^\nu g_otX_1},\qquad
 N_2=\frac K{2^\gamma g_otX_2},\qquad x\asymp N_1,\quad y\asymp N_2.
\end{equation}
Conversely, for fixed $k,\ell,j,g_o,G$ as above, letting $H$ run over
the positive integers with $(H,2Gxyt)=1$ gives precisely the allowed
odd moduli $c_o=GH$. Indeed, $H$ is coprime
to $G$ and to both reduced frequencies, and $(G/g_o,tX_1X_2)=1$
already gives the required coprimality at the primes of $G$.

For a unit $u$ modulo $M$ write $F_0(u)\equiv u+\overline u\pmod M$.
In an additive character the subscript gives $M$.
Identities involving inverses of residue classes are understood modulo
the indicated modulus.
For odd $u\bmod 2^j$,
$F_0(u)\bmod 2^{j+2}$ is independent of the lift by the proof of
Theorem~\ref{character sums}. Recall $\delta=j\bmod 2$. Each $u$ determines a unique
class $v\equiv u\pmod{2^{2+\delta}}$ in \eqref{eq:dyadic-character-sum}.
Thus for each $\eta$ we replace $\mathfrak g_\delta(v,GH)$ by
$\mathfrak g_\delta(u,GH)$ and sum over the odd $u\bmod 2^j$ satisfying
$k'-u\ell'\equiv\eta2^{j-\alpha}\pmod{2^{j+1-\alpha}}$.

In \eqref{eq:odd-character-sum} the congruence $w\ell'\equiv k'\pmod{h_o}$
splits into two congruences since $(G,H)=1$. We can cancel
$2^{\gamma-\alpha}t$ in both as $(2t,h_o)=1$. This gives
\[
 w\mathfrak n\equiv 2^{\nu-\gamma}\mathfrak m\pmod{G/g_o},\qquad
 w\equiv v_H:=2^{\nu-\gamma}\mathfrak m\overline{\mathfrak n}
  \pmod H .
\]
The Chinese remainder theorem now gives
\begin{equation}\label{q2tail:odd-crt}
\begin{aligned}
&\mathfrak S_{h_o}\left(k'\overline{\ell'},-\overline{2^{j+2}}d^2;GH\right)
\\
&=\left(\,\sideset{}{^*}\sum_{\substack{v\bmod G\\
 v\mathfrak n\equiv2^{\nu-\gamma}\mathfrak m\mods{G/g_o}}}
 \left(\frac vG\right)e_G\left(-d^2\overline{2^{j+2}H}F_0(v)\right)\right) \left(\frac{v_H}H\right)e_H\left(-d^2\overline{2^{j+2}G}F_0(v_H)\right).
\end{aligned}
\end{equation}
The sum modulo $G$ is one for $G=1$. Write
\[
L_0=2^{j+2+\nu-\gamma}G\mathfrak m\mathfrak n,\qquad
 A_{x,y}=d^2\bigl((2^{\nu-\gamma}\mathfrak m)^2+\mathfrak n^2\bigr).
\]
Since $(H,2Gxy)=1$, we also have $(H,L_0)=1$. By the definition of $v_H$,
\begin{align*}
\left(\frac{v_H}H\right)
 =\left(\frac{2^{\nu-\gamma}\mathfrak m\mathfrak n}H\right),\qquad
 2^{\nu-\gamma}d^2\mathfrak m\mathfrak n F_0(v_H)\equiv A_{x,y}\pmod H.
\end{align*}
In \eqref{q2tail:odd-crt}, the reciprocity relation \eqref{reciprocity}
moves the inverse from the variable modulus $H$ to the fixed modulus
$L_0$, giving
\begin{equation}\label{q2tail:reciprocity}
 e_H(-d^2\overline{2^{j+2}G}F_0(v_H))
=e_H(-A_{x,y}\overline{L_0})
  =e_{L_0}(A_{x,y}\overline H)e\left(-\frac{A_{x,y}}{L_0H}\right).
\end{equation}
Here $k/\ell=2^{\nu-\gamma}\mathfrak m/\mathfrak n$ and
$L_0H=4c\cdot 2^{\nu-\gamma}\mathfrak m\mathfrak n$. Combining the real
phase with $e_{2c}(-d^2)$ from \eqref{Tdklc} gives
\[
 -\frac{A_{x,y}}{L_0H}-\frac{d^2}{2c}
 =-\frac{d^2}{4c}\left(\frac k\ell+2+\frac\ell k\right)
 =-\frac{d^2(k+\ell)^2}{4ck\ell}.
\]

After cancellation of $t$ in the odd congruences, the resulting
expressions make sense for all $H$ with $(H,2Gxy)=1$.
In this extension the formula for the $2$-adic sum uses the
fixed data $k',\ell',g_o,\alpha$, even when $(H,t)>1$.
To recover the original sum we use M\"obius inversion in the form
\[
 \mathbf1_{(H,t)=1}=\sum_{\mathfrak e\mid(H,t)}\mu(\mathfrak e).
\]
For each divisor with $\mu(\mathfrak e)\ne0$ write
\begin{equation}\label{eq:mobius-modulus}
 H=\mathfrak e z,\quad \mathfrak e\mid\operatorname{rad}(t),\quad(\mathfrak e,2Gxy)=1,\quad
 B=2^jG\mathfrak e,\quad c=Bz,\quad H_0=C/B.
\end{equation}
Since $X_1X_2$ is supported on the primes of $G$, we have
\[
 L_0=xy\Lambda,\qquad \Lambda=2^{j+2+\nu-\gamma}GX_1X_2,
 \qquad (x,y)=(xy,\Lambda)=1 .
\]
By quadratic reciprocity,
\[
\left(\frac{v_H}H\right)
 =\left(\frac2H\right)^{\nu-\gamma}
 (-1)^{(H-1)(\mathfrak m\mathfrak n-1)/4}
 \left(\frac H{X_1X_2}\right)\left(\frac Hx\right)\left(\frac Hy\right).
\]
For $(H,2G)=1$ collect the factors supported at the primes of $2G$ in
\[
 \begin{aligned}
\mathcal V(H;x,y)=\;&\epsilon_{GH}
\left(\frac2H\right)^{\nu-\gamma}
 (-1)^{(H-1)(\mathfrak m\mathfrak n-1)/4}\,
 \mathcal B^{(2)}_{j,d}(k,\ell;GH)
 \left(\frac H{X_1X_2}\right)\\
 &\times\sideset{}{^*}\sum_{\substack{v\mods G\\
 v\mathfrak n\equiv 2^{\nu-\gamma}\mathfrak m\mods{G/g_o}}}
 \left(\frac vG\right)e_G\big(-d^2\overline{2^{j+2}H}F_0(v)\big).
 \end{aligned}
\]
In $\mathcal V$ we use the explicit dyadic sum with $k',\ell',g_o,\alpha$
held fixed for every $(H,2G)=1$, even when $H$ shares a factor with $xyt$.
The periods in $H$ divide $8$, $2^{j+2}$, $G$ or $X_1X_2$,
so $\mathcal V$ is defined on the units modulo $\Lambda$. For $(z,2Gxy)=1$ put
\begin{equation}\label{q2tail:arithmetic-z-factor}
 \mathcal A(z)=\mathcal V(\mathfrak e z;x,y)
 \left(\frac{\mathfrak e z}x\right)\left(\frac{\mathfrak e z}y\right)e_{L_0}(A_{x,y}\overline{\mathfrak e z}).
\end{equation}
We extend $\mathcal A(z)$ by zero when $(z,2Gxy)>1$, imposing no
restriction on $(\mathfrak e,z)$. The resulting function has period $L_0$
since $\operatorname{rad}(L_0)=\operatorname{rad}(2Gxy)$.
For real $c>0$ put
\[
 \begin{aligned}
 \mathcal I(c)
  =U^\dag(k/K)U^\dag(\ell/K)\frac{\Omega(c/C)}{c^{3/2}}
        I_{N,\mathrm{loc}}^{(\xi)}(k,\ell,c)e_c\left(-\frac{k\ell}4-\frac{d(k+\ell)}2
                     -\frac{d^2(k+\ell)^2}{4k\ell}\right).
 \end{aligned}
\]
For the fixed $k,\ell,j,g_o,G$, substituting \eqref{Tdklc},
\eqref{q2tail:odd-crt} and \eqref{q2tail:reciprocity} gives
\begin{equation}\label{eq:modulus-before-poisson}
 \begin{aligned}
 &U^\dag(k/K)U^\dag(\ell/K)
 \sum_{\substack{H\ge1\\(H,2Gxyt)=1}}
 \left.\frac{\Omega(c/C)}{c^3}T_d(k,\ell;c)I_{N,\mathrm{loc}}^{(\xi)}(k,\ell,c)
 \right|_{c=2^jGH}\\
 &\qquad=\sum_{\substack{\mathfrak e\mid\operatorname{rad}(t)\\(\mathfrak e,2Gxy)=1}}\mu(\mathfrak e)
 \sum_{z\ge1}\mathcal A(z)\mathcal I(Bz).
 \end{aligned}
\end{equation}

\subsection{Poisson summation and joint stationary phase}\label{sec6.2}
Let
\[
 \mathfrak b=(j,\nu,\gamma,g_o,G,t,X_1,X_2,\mathfrak e)
\]
range over the tuples arising from the decomposition in \S\,\ref{sec6.1}.
We may omit any tuple for which $2^jG\mathfrak e>2C$ or either row is empty.
Summing \eqref{eq:modulus-before-poisson} over $k,\ell$ with weights
$a_k\overline{b_\ell}$ and collecting the terms with fixed $\mathfrak b$, we obtain
\begin{equation}\label{eq:input-block}
 \mathcal S_{\mathfrak b}=
 \mu(\mathfrak e)
\sum_{\substack{x\asymp N_1,\,y\asymp N_2\\
 (X_1x,X_2y)=1\\(xy,2G\mathfrak e)=1}}
 a_{k(x)}\overline{b_{\ell(y)}}
 \sum_{z\ge1}\mathcal A_{x,y}(z)\mathcal I_{x,y}(Bz).
\end{equation}
We call the pairs $(x,y)$ in the outer sum admissible and recall
that $\mathcal A_{x,y}(z)$ vanishes unless $(z,2Gxy)=1$.
To recover the full block, we sum $\mathcal S_{\mathfrak b}$ over the
tuples with $\nu\ge\gamma$ and add the transposed terms for $\nu<\gamma$
as in \S\,\ref{sec6.1}. When working with a fixed pair, we suppress
the subscripts $x,y$.
The choice of a common scale for the dual sum follows from
\begin{align*}
 u_1=\frac x{N_1}=\frac kK,\qquad
  u_2=\frac y{N_2}=\frac\ell K
\end{align*}
and
\begin{equation}\label{q2tail:dual-scales}
 L_*=\Lambda N_1N_2,\qquad L_0=L_*u_1u_2,\qquad Q_*=\frac{PL_*}{H_0}.
\end{equation}
Only $L_0$ is used as an integer modulus here. Both $L_*$ and $Q_*$
are independent of $x,y$.
Splitting the sum over $z$ in \eqref{eq:input-block} into residue classes
modulo $L_0$ and applying Poisson summation to each class, we obtain
\begin{equation}\label{eq:poisson-joint-block}
 \mathcal S_{\mathfrak b}
 =\mu(\mathfrak e)
\sum_{\substack{x\asymp N_1,\,y\asymp N_2\\
 (X_1x,X_2y)=1\\(xy,2G\mathfrak e)=1}}
 \frac{a_{k(x)}\overline{b_{\ell(y)}}}{\sqrt{L_0}}
 \sum_{q\in\mathbb Z}\mathcal A^\sharp_{x,y}(q)\mathcal J_{x,y}(q),
\end{equation}
where $q\in\Z$ denotes the frequency dual to $z$,
\begin{align*}
 \mathcal A^\sharp_{x,y}(q)
 =L_0^{-1/2}\sideset{}{^*}\sum_{z\mods{L_0}}
   \mathcal A_{x,y}(z)e_{L_0}(qz)
   \end{align*}
 is $L_0$-periodic in $q$, and
\begin{align*}
 \mathcal J_{x,y}(q)
 =\int_0^\infty\mathcal I_{x,y}(Bz)e(-qz/L_0)\,\dd z.
\end{align*}
Since the cutoff $\Omega(z/H_0)$ restricts the smooth weight
$\mathcal I_{x,y}(Bz)$ to $z\asymp H_0$, repeated integration by parts
in $z$ shows that $\mathcal J_{x,y}(q)$ decays rapidly as $|q|\to\infty$
with the other parameters fixed.

To evaluate $\mathcal J_{x,y}(q)$, write $x_0,y_0$ for the
variables of integration in \eqref{eq:Ikellc} and set
$a_0=d/2$, $r=x_0+a_0$, $s=y_0+a_0$, $c=Bz$.
Then $R_d(x_0,y_0)=2\sqrt{(r^2-a_0^2)(s^2-a_0^2)}-2rs+2a_0^2$.
In the numerator of the phase in $c$, the terms independent of $r,s$ combine as
\[
 2a_0^2+a_0(k+\ell)-\frac{k\ell}4-\frac{d(k+\ell)}2
 -\frac{d^2(k+\ell)^2}{4k\ell}
 =-\frac{k\ell}4-a_0^2\left(\frac k\ell+\frac\ell k\right).
\]
Before inserting the power of $(r-a_0)/(s-a_0)$, the phase function is
\[
\begin{aligned}
 \Phi_d=\;&\frac{2\cosh v\sqrt{(r^2-a_0^2)(s^2-a_0^2)}-2rs-kr-\ell s-k\ell/4}c\\
 &-\frac{a_0^2}c\left(\frac k\ell+\frac\ell k\right)
 -\frac{Tv}\pi-\frac{qc}{BL_0}.
\end{aligned}
\]
We obtain $\Phi_0$ by setting $a_0=0$ in this formula while holding the
block parameters fixed. 

Put $w=q/Q_*$ and make the changes of variables
\begin{align*}
 r\mapsto Xu_2r,\qquad s\mapsto Xu_1s,\qquad
 c\mapsto Cu_1u_2c,\qquad v\mapsto V_0v.
\end{align*}
Each arrow replaces the old variable by the displayed
multiple of the new variable. We keep $\Phi_d,\Phi_0$ for the rescaled phases.
By \eqref{q2tail:dual-scales}, $qz/L_0=Pwc$.
Absorb $(\ell/k)^{\mathrm i\xi}$ into the coefficients by replacing
$a_k$ by $k^{-\mathrm i\xi}a_k$ and $b_\ell$ by $\ell^{-\mathrm i\xi}b_\ell$
on the positive frequencies. Their product $a_k\overline{b_\ell}$
then includes this factor. We keep the same letters for the new
coefficients, whose $\ell^2$-norms are unchanged. Put
\begin{align*}
 \mathcal J^\circ_{x,y}(q)=(k/\ell)^{\mathrm i\xi}\mathcal J_{x,y}(q),
 \end{align*}
 and
 \begin{align*}
 \Psi(r,s,c,v)=\Phi_d(r,s,c,v)+\frac\xi{2\pi}\log\frac rs.
\end{align*}
The weight is
\begin{align*}
 W(r,s,c,v;u_1,u_2)
 &=\frac{\Omega(u_1u_2c)}{(u_1u_2c)^{3/2}}
   U^\dag(u_1)U^\dag(u_2)V^\dag(v)g_{\Delta,T}(\Delta V_0v)\\
 &\quad\times\psi\bigl(\pi(u_2r-a_0/X)\bigr)
   \overline{\psi\bigl(\pi(u_1s-a_0/X)\bigr)}
   \left(\frac{1-a_0/(Xu_2r)}{1-a_0/(Xu_1s)}\right)^{\mathrm i\xi}.
\end{align*}
On the support, $r,s,c,v,u_1,u_2\asymp1$.
The last factor has bounded derivatives since $|\xi|d/X\le2$.
The Schwarz decay of $g_{\Delta,T}$ gives the same derivative bounds
for $g_{\Delta,T}(\Delta V_0v)$ even when $\Delta V_0>1$. Thus $W$ has uniformly bounded derivatives up to any prescribed finite order in all
six variables. Including the Jacobian and the factor $1/B$ from $c=Bz$,
we obtain
\begin{equation}\label{eq:localized-transform}
 \mathcal J^\circ_{x,y}(q)=\frac{H_0X^2V_0}{C^{3/2}}(u_1u_2)^2
 \int_{(0,\infty)^4} W(r,s,c,v;u_1,u_2)\,e(\Psi(r,s,c,v))\,\dd r\,\dd s\,\dd c\,\dd v.
\end{equation}

The identities $KX=CP$ and $K=XV_0^2$ give
\begin{equation}\label{eq:common-phase}
 \frac{\Phi_0}P
 =\frac{2rs\bigl(\cosh(V_0v)-1\bigr)}{cV_0^2}
 -\frac{r+s+V_0^2/4}c-\frac v\pi-wc.
\end{equation}
For fixed $w$, the limiting phase as $V_0\to0$ is
\begin{align*}
 f(r,s,c,v)=\frac{rsv^2-r-s}c-\frac v\pi-wc.
\end{align*}
The equations $\partial_r f=\partial_s f=0$
give $r=s=v^{-2}$. The equation $\partial_c f=0$ then requires
$w=1/(c^2v^2)>0$. For $w>0$ the successive reduced phases are
\begin{align*}
 -\frac1{cv^2}-\frac v\pi-wc,\qquad
 -\frac{2\sqrt w}v-\frac v\pi.
\end{align*}
There is no critical point for $w\le0$. For $w>0$, $f$ has a unique critical point given by
\begin{align*}
 v_*=\sqrt{2\pi}\,w^{1/4},\qquad
 c_*=(\sqrt w\,v_*)^{-1},\qquad r_*=s_*=v_*^{-2}.
\end{align*}
At this point the $(r,s)$ block of the Hessian has zero diagonal
and off-diagonal entries $v_*^2/c_*$. The successive reduced second
derivatives are $-2w/c_*$ and $-4\sqrt w/v_*^3$.
All three quantities have absolute value comparable to one for $w\asymp1$.

For $w>0$ put $\Phi_*(w)=\Phi_0(r_*,s_*,c_*,v_*)$, with $\Phi_0$ as in
\eqref{eq:common-phase} and $V_0=CT/X^2$. The first bound below follows
from \eqref{C large} (cf.~\cite[Eqs.\,(10.5), (10.7)]{KY}). We have
\[
 PV_0^4=TV_0^5\ll T^{1-5\theta+5\varepsilon_0}\ll1,\qquad
d^2\le C\sqrt P,\qquad |\xi|\le3\sqrt P.
\]
Thus $\Phi_0-Pf=O(PV_0^2)=O(\sqrt P)$. Using
$a_0^2/X^2=d^2V_0^2/(4CP)$, we expand the square root in $\Phi_d$ to obtain
\[
 \Phi_d-\Phi_0=-\frac{d^2}{4Cc}
 \left(\frac{1+(r/s)\cosh(V_0v)}{u_1^2}
       +\frac{1+(s/r)\cosh(V_0v)}{u_2^2}\right)
 +O\!\left(\frac{d^4V_0^2}{C^2P}\right).
\]
These estimates remain valid after any fixed number of differentiations
in $r,s,c,v,u_1,u_2,w$ on the enlarged compact sets with $w$ in a fixed compact subinterval of $(0,\infty)$. It follows that
$\Psi-Pf$ and all its derivatives are $O(\sqrt P)$. Since $r_*=s_*$, the logarithm vanishes at the critical
point of $f$. Put
\begin{align*}
 \mathcal F(w)=\frac1{2c_*}=\sqrt{\pi/2}\,w^{3/4}.
\end{align*}
Using $\cosh(V_0v_*)=1+O(V_0^2)$, we obtain
\begin{equation}\label{eq:separated-shift-phase}
 \Psi(r_*,s_*,c_*,v_*)=\Phi_*(w)
 -\frac{d^2}C\mathcal F(w)(u_1^{-2}+u_2^{-2})
 +O\!\left(\frac{d^2V_0^2}C+\frac{d^4V_0^2}{C^2P}\right).
\end{equation}
Since $d^2V_0^2/C\ll1$ and $d^4\le C^2P$, the remainder and its
derivatives in $u_1,u_2,w$ are bounded.
Here $\mathcal F'\asymp-\mathcal F''\asymp1$ on every fixed compact
subinterval of $(0,\infty)$.

We choose a smooth cutoff $V_*(w)$ supported on $w\asymp1$ and equal
to $1$ on a neighbourhood of all $w$ for which $f$ has a critical point
on the support of $W$. Outside this neighbourhood, $|\nabla f|$ is
bounded away from zero for bounded $w$, including $w\le0$, while for
large $|w|$ we have $\partial_c f=-w+O(1)$. Repeated integration by
parts thus bounds the complementary integral by
$O_M((P(1+|w|))^{-M})$. For $w$ in the support of $V_*$,
uniqueness and non-degeneracy of the critical point give
\begin{align*}
 |\nabla f|\gg |r-r_*|+|s-s_*|+|c-c_*|+|v-v_*|
\end{align*}
by Taylor's theorem and compactness. Define
\begin{align*}
 W_0(u_1,u_2,w)
 &=V_*(w)P^2\int_{(0,\infty)^4} W(r,s,c,v;u_1,u_2)\\
 &\quad\times e\bigl(\Psi(r,s,c,v)-\Psi(r_*,s_*,c_*,v_*)\bigr)
 \,\dd r\,\dd s\,\dd c\,\dd v.
\end{align*}
We use a smooth dyadic partition about $(r_*,s_*,c_*,v_*)$ and rescale
each annulus of radius $R/\sqrt P$ to unit size. Together with the
factor $P^2$ in $W_0$, the Jacobian gives $P^2(R/\sqrt P)^4=R^4$.
By Taylor's formula, the contributions of $Pf$ and $\Psi-Pf$ to the
rescaled phase difference are $O(R^2)$ and $O(R)$, respectively,
with the same bounds for all derivatives. On the original annulus we have
\begin{align*}
 \frac R{\sqrt P}|\nabla(Pf)|\gg R^2,\qquad
 \frac R{\sqrt P}|\nabla(\Psi-Pf)|\ll R.
\end{align*}
Hence the gradient of the rescaled phase has size $\gg R^2$ for
sufficiently large $R$. After a further smooth partition, we integrate
by parts repeatedly using Lemma~\ref{lemma:exponentialintegral} to
absorb the powers of $R$ arising from differentiation in $u_1,u_2,w$. Thus, for any
$i_1,i_2,i_3\ge0$ and $D>4$, we have
\begin{align*}
 \frac{\partial^{i_1+i_2+i_3}W_0(u_1,u_2,w)}
      {\partial u_1^{i_1}\partial u_2^{i_2}\partial w^{i_3}}
 \ll_{i_1,i_2,i_3,D}
 \sum_{\substack{R>0\\ R\ \mathrm{dyadic}}} R^4(1+R)^{-D}
 \ll_{i_1,i_2,i_3,D}1.
\end{align*}
For $i=1,2$ and $q,n>0$ define the two row phases by
\[
 \mathcal R_i(q,n)=
 \begin{cases}
 1,&C\ge d^2,\\
e\!\left(-\frac{d^2 N_i^2}{C n^2}\mathcal F(q/Q_*)\right),&C<d^2.
 \end{cases}
\]
Define
\[
 E=\Psi(r_*,s_*,c_*,v_*)-\Phi_*(w)
   +\mathbf1_{C<d^2}\,\frac{d^2}C\mathcal F(w)(u_1^{-2}+u_2^{-2}).
\]
By \eqref{eq:separated-shift-phase}, $E$ and the weight
$\mathcal W(u_1,u_2,w)=(u_1u_2)^{3/2}e(E)W_0(u_1,u_2,w)$
have bounded derivatives in both ranges. We extend $W_0$ and $\mathcal W$ by zero
in $w$ outside $\supp V_*$, including $w\le0$. Substituting
\eqref{eq:localized-transform} into \eqref{eq:poisson-joint-block} and using
\begin{align*}
 e\bigl(\Psi(r_*,s_*,c_*,v_*)\bigr)
 =e(\Phi_*(w))\mathcal R_1(q,x)\mathcal R_2(q,y)e(E),
 \end{align*}
 and
 \begin{align*}
 \frac{X^2V_0(u_1u_2)^2}{C^{3/2}P^2\sqrt{L_0}}
 =\frac{(u_1u_2)^{3/2}}{K\sqrt{PL_*}},
\end{align*}
we obtain, up to negligible errors,
\begin{equation}\label{q2tail:whole-poisson-block}
 \begin{aligned}
 \mathcal S_{\mathfrak b}
 &=\frac{\mu(\mathfrak e)H_0}{K\sqrt{P L_*}}
 \sum_{q\asymp Q_*} e(\Phi_*(q/Q_*))
\sum_{\substack{x\asymp N_1,\,y\asymp N_2\\
 (X_1x,X_2y)=1\\(xy,2G\mathfrak e)=1}}
 a_{k(x)}\overline{b_{\ell(y)}}\,\mathcal A^\sharp(q)\\
 &\quad\times\mathcal R_1(q,x)\mathcal R_2(q,y)
\mathcal W(x/N_1,y/N_2,q/Q_*).
 \end{aligned}
\end{equation}
Here $\mathcal A^\sharp(q)=\mathcal A^\sharp_{x,y}(q)$.
The sum modulo $G$ in \eqref{q2tail:odd-crt} has at most $g_o$ terms,
so \eqref{eq:dyadic-character-sum} and \eqref{q2tail:arithmetic-z-factor}
give $|\mathcal A^\sharp(q)|/\sqrt{L_0}\ll 2^\alpha g_o$.
Since $\sum_q(1+|q|/Q_*)^{-2}\ll1+Q_*$ and both the scales and the
number of tuples $\mathfrak b$ are polynomially bounded in $T$,
sufficiently many integrations by parts give a total error of
$O(T^{-10}\|a\|_2\|b\|_2)$ in \eqref{q2tail:S4-bound} and
$O(T^{-10}K)$ in \eqref{eq:small-moduli}. In the latter case there are
$O(K)$ effective indices per row, and the bounds obtained by integration
by parts in Lemma~\ref{q2repair:exact-phase-bounds} make the frequency
tails summable.

For fixed $w$ the smooth weight is supported in the interior of a fixed
rectangle $I_1\times I_2\subset(0,\infty)^2$, with
$\|\partial_1\partial_2 \mathcal W\|_\infty\ll1$.
We separate the variables on $I_1\times I_2$ by writing
\[
\mathcal W(u,v,w)=
 \int_{I_1\times I_2}\mathbf1_{u\le s}\mathbf1_{v\le t}
 \partial_1\partial_2 \mathcal W(s,t,w)\,\dd s\,\dd t .
\]
It therefore suffices to bound the sum with $x,y$ in arbitrary subintervals
of $N_1 I_1,N_2 I_2$ and a common coefficient of modulus at most one
depending on $q$. 

In \eqref{q2tail:whole-poisson-block} the phase $\Phi_*(q/Q_*)$
is common to all pairs $(x,y)$. For $C\ge d^2$ we have absorbed the
terms involving $u_1^{-2}$ and $u_2^{-2}$ in
\eqref{eq:separated-shift-phase} into the smooth weight. For $C<d^2$
each row retains a phase $\mathcal R_i(q,n)$ depending on both $q$
and $n$. We treat this oscillation in \S\,\ref{sec:oscillatory-row}.
In both ranges we must first separate $x$ and $y$ in
$\mathcal A^\sharp_{x,y}(q)$.

\subsection{Factorization into Sali\'e sums}\label{sec6.3}
By \eqref{q2tail:arithmetic-z-factor} we may split the normalized complete sum
$\mathcal A^\sharp(q)$ over the pairwise coprime moduli
$x,y,\Lambda$. The factor $\mathcal V(\mathfrak e z;x,y)$ belongs to the last component.
For odd $n\ge1$ and integers $q,\beta$ define the normalized Sali\'e sum
(with value $1$ for $n=1$)
\begin{equation}\label{q2tail:clean-kernels}
 \operatorname{Sl}_n(q;\beta)=\frac1{\sqrt n}\,\,\sideset{}{^*}\sum_{v\bmod n}
 \left(\frac vn\right)e_n(qv+\beta\overline v).
\end{equation}
Compare \cite[Eq.\,(12.40)]{IK} and \cite[Eq.\,(4.23)]{DZ} with the Jacobi symbol
as character and the normalizing factor $1/\sqrt n$. For related applications
of sums over square roots modulo an integer, see \cite[\S\,8]{DZ} and
\cite[\S\,6 and Appendix~C]{DKSZ}.

Write $n_1=x$, $n_2=y$. For $n=n_i$, put $z\equiv(L_0/n)v\pmod n$.
The component modulo $n$ of the additive character in $\mathcal A^\sharp(q)$ is
\[
 e_n\left(\overline{(L_0/n)}(qz+A_{x,y}\overline{\mathfrak e z})\right)
 =e_n(qv+\beta_{i,n}\overline v),\qquad
 \beta_{i,n}\equiv A_{x,y}\overline{\mathfrak e(L_0/n)^2}\pmod n.
\]
Using $A_{x,y}=d^2((2^{\nu-\gamma}X_1x)^2+(X_2y)^2)$ and cancelling
$(X_2y)^2$ modulo $x$ and $(2^{\nu-\gamma}X_1x)^2$ modulo $y$ gives
\[
 \beta_{1,n}\equiv d^2\overline{\mathfrak e(2^{j+2+\nu-\gamma}GX_1)^2}\pmod n,\qquad
 \beta_{2,n}\equiv d^2\overline{\mathfrak e(2^{j+2}GX_2)^2}\pmod n.
\]
These formulas are valid on the respective rows for every $n$ with $(n,2G\mathfrak e)=1$.
The changes in the Jacobi symbols contribute
\[
 \left(\frac{\mathfrak e\Lambda y}x\right)\left(\frac{\mathfrak e\Lambda x}y\right)
 =(-1)^{(x-1)(y-1)/4}
 \left(\frac{\mathfrak e\Lambda}x\right)\left(\frac{\mathfrak e\Lambda}y\right).
\]
The remaining factor, supported at primes dividing $2G$, is
\[
\mathfrak A(q;x,y)=\frac1{\sqrt\Lambda}\,\,
 \sideset{}{^*}\sum_{z\mods\Lambda}\mathcal V(\mathfrak e z;x,y)
 e_\Lambda\big(\overline{xy}(qz+A_{x,y}\overline{\mathfrak e z})\big).
\]
Since $\sqrt{L_0}=\sqrt x\sqrt y\sqrt\Lambda$, the Chinese remainder
theorem gives the exact identity
\begin{equation}\label{eq:complete-factor}
 \begin{aligned}
 \mathcal A^\sharp(q)=
 (-1)^{(x-1)(y-1)/4}
 \left(\frac{\mathfrak e\Lambda}x\right)\left(\frac{\mathfrak e\Lambda}y\right)\operatorname{Sl}_x(q;\beta_{1,x})\operatorname{Sl}_y(q;\beta_{2,y})
\mathfrak A(q;x,y).
 \end{aligned}
\end{equation}
Fix the residue classes of $x$ and $y$ modulo $128$, so that the
sign in \eqref{eq:complete-factor} is constant. To apply the large sieve
to each row, we separate $x$ and $y$ in the remaining factor
$\mathfrak A(q;x,y)$. For example,
\begin{align*}
 \mathbf1_{x\equiv uy\mods M}
 =\sum_{\iota\bmod M}
  \mathbf1_{x\equiv u\iota\mods M}\,
  \mathbf1_{y\equiv\iota\mods M}.
\end{align*}
If $(u,M)=1$, multiplication by $u$ permutes the residue classes
modulo $M$, so each class in either variable occurs exactly once.

For admissible pairs in the fixed classes, we seek a decomposition
of the form
\begin{equation}\label{eq:row-separation}
 \begin{aligned}
 \left(\frac{\mathfrak e\Lambda}x\right)\left(\frac{\mathfrak e\Lambda}y\right)
 \mathfrak A(q;x,y)=\sum_{\omega\in\mathcal E}m_q(\omega)
 \sum_\iota\epsilon_{\mathrm{loc}}(q,\omega,\iota)
 \prod_{i=1}^2\big(\mathbf1_{n_i\in\mathcal C_{i,\iota}(\omega_i)}
 \theta_i(n_i,\omega_i)\big).
 \end{aligned}
\end{equation}
For the fixed tuple $\mathfrak b$ and the two fixed residue classes,
we have $n_1=x$, $n_2=y$, and $\omega$ runs over a finite set $\mathcal E$
of local data, including signs, translations and square roots.
For each row $i$, the projection $\pi_i\colon\mathcal E\to\mathcal E_i$
retains the corresponding component $\omega_i=\pi_i\omega$.
As in the example above, $\iota$ runs over a common finite index set $\mathfrak P$
pairing the residue classes of $x$ and $y$. For fixed $\omega_i$, the sets
$\mathcal C_{i,\iota}(\omega_i)$ are pairwise disjoint and consist of
integers coprime to $2G\mathfrak e$ in the prescribed class modulo $128$.
The weights satisfy $m_q(\omega)\ge0$, $|\theta_i(n,\omega_i)|\le1$
and $|\epsilon_{\mathrm{loc}}(q,\omega,\iota)|\le1$, and only $m_q$
and $\epsilon_{\mathrm{loc}}$ on the right of \eqref{eq:row-separation}
depend on $q$.

The two rows may involve the same square root modulo different powers
of a prime. In \S\,\ref{sec6.4} we apply Cauchy's inequality before
projecting $\omega$. In the mean square for row $i$ we then sum
$m_q(\omega)$ over all $\omega$ with the same projection $\omega_i$.
This gives longer progressions in $q$ for the row that needs
the root only modulo the smaller power.

\subsection{The large sieve on arithmetic progressions}\label{sec6.4}
Throughout this subsection we assume that \eqref{eq:row-separation}
holds with the properties stated above.
For subintervals $\mathcal J_i\subset N_i I_i$ put
$a^{(1)}(x)=a_{k(x)}$, $a^{(2)}(y)=\overline{b_{\ell(y)}}$.
For $r\in\mathbb N$, $\iota\in\mathfrak P$ and $q\in\mathbb N$ define
\[
 Y_{i,r,\iota}(q,\omega_i)=
 \sum_{\substack{n\in\mathcal J_i\cap\mathcal C_{i,\iota}(\omega_i)\\r\mid n}}
 a^{(i)}(n)\theta_i(n,\omega_i) \operatorname{Sl}_n(q;\beta_{i,n})\mathcal R_i(q,n).
\]
We extend the right-hand side of \eqref{eq:row-separation} to all pairs
$(x,y)$ and insert the factor $\mathbf1_{(x,y)=1}=\sum_{r\mid(x,y)}\mu(r)$.
Since this factor vanishes for noncoprime pairs, we need
\eqref{eq:complete-factor} only for coprime pairs. After removing the constant sign, the inner sum of
\eqref{q2tail:whole-poisson-block} restricted to $\mathcal J_1\times\mathcal J_2$, with
$\mathcal W$ removed as above, is now
\[
 \sum_{\omega\in\mathcal E}m_q(\omega)
 \sum_{r,\iota}\mu(r)\epsilon_{\mathrm{loc}}(q,\omega,\iota)
 Y_{1,r,\iota}(q,\pi_1\omega)Y_{2,r,\iota}(q,\pi_2\omega).
\]
Writing $\delta_\omega$ for the unit point mass at $\omega$, we set
$\mu_q=\sum_{\omega\in\mathcal E}m_q(\omega)\delta_\omega$.
Its pushforward under $\pi_i$ assigns mass
\[
 ((\pi_i)_*\mu_q)(\{\omega_i\})=
 \sum_{\substack{\omega\in\mathcal E\\\pi_i\omega=\omega_i}}m_q(\omega)
\]
to each $\omega_i\in\mathcal E_i$. We allow the majorants for the
two projected measures to have different periods in $q$.

\begin{lemma}\label{q2tail:marginal}
For $i=1,2$ let $R_i$ be a positive integer and let $\nu_{i,\rho}$
be finite positive measures on $\mathcal E_i$, one for each residue
$\rho\bmod R_i$. Suppose $(\pi_i)_*\mu_q\le\nu_{i,\rho}$ for
$q\equiv\rho\pmod{R_i}$, and define their mean mass by
\[
 \mathfrak M_i^{\rm row}=R_i^{-1}\sum_{\rho\mods{R_i}}\nu_{i,\rho}(\mathcal E_i).
\]
For an interval $ I\subset (0,\infty)$ of length $Q$ and fixed row intervals $\mathcal J_i$, suppose that, uniformly in $\rho,\omega_i$,
\[
 \sum_{\substack{q\in I\cap\Z\\q\equiv\rho\mods{R_i}}}
 \sum_{r,\iota}|Y_{i,r,\iota}(q,\omega_i)|^2\le H_i.
\]
If $|\epsilon(q,\omega,r,\iota)|\le1$, then
\begin{equation}\label{q2tail:two-row-sieve}
 \left|\sum_{q\in I\cap\Z}\int_{\mathcal E}\sum_{r,\iota}\epsilon(q,\omega,r,\iota)
 \prod_{i=1}^2 Y_{i,r,\iota}(q,\pi_i\omega)\,\dd\mu_q(\omega)\right|
 \le\prod_{i=1}^2(R_i\mathfrak M_i^{\rm row} H_i)^{1/2}.
\end{equation}
If the phase factor $\mathcal R_i(q,n)$ is identically one
and $(n,R_i)=1$ on row $i$, we may take
$H_i\ll(Q/R_i+N_i^2)\sum_n\tau(n)|a^{(i)}(n)|^2$.
\end{lemma}

\begin{proof}
We apply Cauchy's inequality in $q,\omega,r,\iota$ before projecting.
For row $i$ the resulting squared norm is
\[
 \sum_{q\in I\cap\Z}\int_{\mathcal E_i}\sum_{r,\iota}
 |Y_{i,r,\iota}(q,\omega_i)|^2\,\dd((\pi_i)_*\mu_q)(\omega_i).
\]
Splitting into progressions and using the majorants gives the bound
\[
 \sum_{\rho\mods{R_i}}\int_{\mathcal E_i}
 \sum_{\substack{q\in I\cap\Z\\q\equiv\rho\mods{R_i}}}
 \sum_{r,\iota}|Y_{i,r,\iota}(q,\omega_i)|^2\,\dd\nu_{i,\rho}(\omega_i)
 \le R_i\mathfrak M_i^{\rm row} H_i .
\]
For the last assertion, write $q=\rho+R_i h$ in \eqref{q2tail:clean-kernels}.
For fixed $\rho,\omega_i,r,\iota$, the frequencies $R_i v/n$ are reduced
and distinct modulo one, hence $\gg N_i^{-2}$ apart. For each $n$ the
squared moduli of their coefficients sum to at most
$|a^{(i)}(n)|^2\varphi(n)/n$. The dual large sieve
\cite[Theorem~7.7, Eq.\,(7.27)]{IK} now gives the stated $H_i$, since
each $n$ occurs for at most one $\iota$ and $\tau(n)$ divisors $r$.
\end{proof}

To apply Lemma~\ref{q2tail:marginal}, we need to establish
\eqref{eq:row-separation} and obtain suitable bounds for the periods
$R_i$ and the mean masses $\mathfrak M_i^{\rm row}$. This will be
done in the next section.

\section{Local analysis and proof of the propositions}\label{q2tail:sec-local}

\subsection{Local estimates}\label{sec:local-estimates}

Fix $d,C$ and $\mathfrak b$ as in \eqref{eq:input-block} and suppose
that $\nu\ge\gamma$. Put
\begin{equation}\label{q2tail:full-row-periods}
 U_1=2^{j+2+\nu-\gamma}GX_1,\qquad U_2=2^{j+2}GX_2,\qquad
 R_i=U_iB_i\quad (i=1,2),
\end{equation}
where $B_1,B_2$ will be specified below. Recall that
$\beta_{i,n}\equiv d^2\overline{\mathfrak e U_i^2}\pmod n$. By
\eqref{q2tail:period-labels}, \eqref{eq:mobius-modulus} and
\eqref{q2tail:dual-scales}, we have
\begin{align*}
 U_1N_1^2=\frac{L_*}{2^{\nu-\gamma}X_1},\qquad
 U_2N_2^2=\frac{L_*}{X_2},\qquad
 \frac{L_*}{Q_*}=\frac{H_0}P=\frac{X^2}{2^jG\mathfrak e T^2}\ll1,
\end{align*}
since $X=dN/m\le N\ll T$. Thus $Q_*+R_iN_i^2\ll Q_*B_i$. For $C\ge d^2$,
replacing $U_i$ by $R_i$ in the large sieve in Lemma~\ref{q2tail:marginal}
costs at most a factor $\sqrt{B_1B_2}$.
We shall prove the following lemma.

\begin{lemma}\label{lem:local-estimates}
For the fixed tuple $\mathfrak b$ there exist
positive integers $B_1\mid X_2$ and $B_2\mid 2^{\nu-\gamma}X_1$
such that, for each choice of the classes of $x,y$ modulo $128$,
all admissible pairs $(x,y)$ in those classes satisfy
\eqref{eq:row-separation} with the following properties.

For $i=1,2$, the measure $(\pi_i)_*\mu_q$ admits a majorant as in
Lemma~\ref{q2tail:marginal} of period $R_i$ in $q$. Moreover,
\begin{equation}\label{eq:local-mass-bound}
 \mathfrak M_i^{\rm row}\le\mathfrak M,\qquad
 \mathfrak M\sqrt{B_1B_2}
 \ll C_0^{\omega(g_o)}\frac{g_o}{\sqrt G}\,2^{\alpha-j/2}
\end{equation}
for some absolute constant $C_0$. We take $\mathfrak M$ uniformly over these classes.

For fixed $\omega_i$, the sets $\mathcal C_{i,\iota}(\omega_i)$
consist of integers coprime to $2\mathfrak e R_i$. As functions of $n\in\Z$,
$\mathbf1_{\mathcal C_{i,\iota}(\omega_i)}(n)$ and
$\theta_i(n,\omega_i)$ have a common period dividing $128\mathfrak e R_i$, where we extend
$\theta_i(n,\omega_i)$ by zero outside the union of these sets.
\end{lemma}

We evaluate the factor $\mathfrak A(q;x,y)$ in \eqref{eq:complete-factor}
at each prime $p\mid 2G$. We denote by $\mathfrak M_p$ a common upper
bound for the mean masses of the two local majorants.

For an $M$-periodic function $F$ on $\Z$, $M\ge1$, use the finite Fourier convention
\begin{equation}\label{eq:finite-fourier}
 \widehat F(h)=\frac1M\sum_{a\mods M}F(a)e_M(-ha),\qquad
 F(a)=\sum_{h\mods M}\widehat F(h)e_M(ha).
\end{equation}
In particular, with $M=L_0$ this convention gives
$\mathcal A^\sharp_{x,y}(q)=\sqrt{L_0}\,\widehat{\mathcal A_{x,y}}(-q)$.
For $q,Z\in\Z$ put
\begin{equation}\label{q2tail:root-fourier-definitions}
 \mathfrak R_M(q;Z)=\sum_{\substack{r\mods M\\r^2\equiv q\mods M}}e_M(2Zr).
\end{equation}
We denote its Fourier coefficients in $q$ by $\widehat{\mathfrak R}_M(h;Z)$.
We shall repeatedly use the identity
\[
 \frac1M\sum_{q\mods M}\mathfrak R_M(q;0)=1,
\]
which follows on interchanging the summations over $q$ and $r$.

\subsection{Odd prime powers}\label{sec:odd-prime-powers}

Fix a prime $p\mid g_o$ and use the local exponents $p^a\Vert g_o$, $p^n\Vert G$ and
$p^u\Vert X_1X_2$. Put
\[
 s=n-a,\qquad \ell_p=v_p(\Lambda)=n+u,\qquad
 \lambda_p=2v_p(d),\qquad d_p=d/p^{v_p(d)}.
\]
Note that $su=0$ since $(G/g_o,X_1X_2)=1$.

We first give two identities for the sum $\operatorname{Sl}_M$ in
\eqref{q2tail:clean-kernels}. For $M=p^b$, $b\ge1$, put
\begin{equation}\label{q2tail:primitive-projection}
 (\Pi_{p,b} F)(q)=F(q)-\frac1p\sum_{i\mods p}F(q+ip^{b-1}).
\end{equation}
Then
\begin{equation}\label{q2tail:projection}
 \operatorname{Sl}_M(q;Z^2)=\epsilon_M\Pi_{p,b} \mathfrak R_M(q;Z).
\end{equation}
For $p\nmid Z$ this reduces to the classical evaluation
\cite[Appendix~A.2]{LS04}. For odd $b$ compare also
\cite[proof of Lemma~9.1(d), Case~1]{JLLRW}.
Indeed, $\Pi_{p,b}$ retains precisely the frequencies $p\nmid h$,
for which completing the square gives
\[
 \widehat{\mathfrak R}_M(h;Z)
 =\frac{\epsilon_M}{\sqrt M}
 \left(\frac{-h}M\right)e_M(Z^2\overline h).
\]
Fourier inversion gives \eqref{q2tail:projection}, with mean mass at most
two by \eqref{q2tail:primitive-projection}.
If $p\nmid Z$, the shift $r\mapsto r+p^{b-1}$ gives the
factor $e_p(2Z)\ne1$ for $p\mid h$, so the projection may be omitted.
For $b\ge2$ the same shift preserves $r^2\pmod M$ when $p\mid r$,
so the nonunit roots cancel as well.

For any integer $\kappa_p$ with $0\le 2\kappa_p<b$, we also have
\begin{equation}\label{q2tail:lower}
 \operatorname{Sl}_{p^b}(q;p^{2\kappa_p}Z^2)
 =p^{\kappa_p}\mathbf1_{p^{2\kappa_p}\mid q}
 \operatorname{Sl}_{p^{b-2\kappa_p}}(q/p^{2\kappa_p};Z^2).
\end{equation}
This follows by splitting the sum over $v$ into residue classes
modulo $p^{b-2\kappa_p}$ and using orthogonality, since
$(\frac v{p^b})=(\frac v{p^{b-2\kappa_p}})$.

We now evaluate the factor of $\mathfrak A(q;x,y)$ at $p$.
Write $\chi(v)=(\frac vp)$ and put
\[
 D=2^{j+2}G/p^n,\qquad f=\frac{L_0}{p^{\ell_p}xy},\qquad
 q_p\equiv\overline{\mathfrak e} q\pmod{p^{\ell_p}}.
\]
Making the change of variables $z\equiv fxy\overline{\mathfrak e} h\pmod{p^{\ell_p}}$,
we have $H=\mathfrak e z\equiv fxyh\pmod{p^{\ell_p}}$. By \eqref{q2tail:odd-crt}
and \eqref{q2tail:arithmetic-z-factor}, the local factor is
\[
 \frac1{p^{\ell_p/2}}\sideset{}{^*}\sum_{h\mods{p^{\ell_p}}}
 \chi(fxyh)^u I_p(fxyh)
 e_{p^{\ell_p}}\big(q_p h+A_{x,y}\overline{fxy}^{\,2}\overline h\big),
\]
where $A_0=A_0(H)\equiv-d_p^2\overline{DH}\pmod{p^n}$ and
\[
 I_p(H)=\sideset{}{^*}\sum_{\substack{v\mods{p^n}\\
 v\mathfrak n\equiv2^{\nu-\gamma}\mathfrak m\mods{p^s}}}
 \chi(v)^n e_{p^n}\big(p^{\lambda_p}A_0(v+\overline v)\big).
\]
For $\sigma=\pm1$, put
\begin{equation}\label{q2tail:reduced-critical-root}
 Z_\sigma\equiv d_p\overline f
 \big(2^{\nu-\gamma}X_1\overline y-\sigma X_2\overline x\big)
 \pmod{p^{\ell_p}}.
\end{equation}

Suppose first that $b_I:=n-\lambda_p>2s$. Reducing the modulus
in $I_p(H)$ to $p^{b_I}$, detecting the congruence by additive
characters and changing variables $v\mapsto A_0v$, we obtain
\begin{align*}
 I_p(H)
 &=p^{\lambda_p+b_I/2-s}\chi(A_0)^n
 \sum_{i\mods{p^s}}e_{p^s}(-2^{\nu-\gamma}\mathfrak m i)
 \operatorname{Sl}_{p^{b_I}}\big(A_0^2+p^{b_I-s}A_0\mathfrak n i;1\big),
\end{align*}
where we used that $\lambda_p$ is even. Since $2(b_I-s)>b_I$,
the two square roots of the first argument modulo $p^{b_I}$ are
\[
 \pm\big(A_0+p^{b_I-s}\overline2\,\mathfrak n i\big).
\]
Applying \eqref{q2tail:projection} and summing over $i$, we get
\[
 I_p(H)=p^{(n+\lambda_p)/2}\epsilon_{p^{b_I}}\chi(A_0)^n
 \sum_{\substack{\sigma=\pm1\\
 2^{\nu-\gamma}\mathfrak m\equiv\sigma\mathfrak n\mods{p^s}}}
 e_{p^{b_I}}(2\sigma A_0).
\]
Recall that $p^ufxy=D2^{\nu-\gamma}\mathfrak m\mathfrak n$.
For $H\equiv fxyh\pmod{p^{\ell_p}}$, we have
\begin{align*}
 A_{x,y}\overline{fxy}^{\,2}\overline h+2\sigma p^{u+\lambda_p}A_0
 &\equiv d^2(2^{\nu-\gamma}\mathfrak m-\sigma\mathfrak n)^2
          \overline{fxy}^{\,2}\overline h\\
 &\equiv p^{\lambda_p} Z_\sigma^2\overline h\pmod{p^{\ell_p}}.
\end{align*}
Also, $\chi(fxyh)^u\chi(A_0)^n=\chi(-D)^n\chi(fxy)^{\ell_p}\chi(h)^{\ell_p}$.
Hence the contribution of each such $\sigma$ is
\[
 p^{(n+\lambda_p)/2}\epsilon_{p^{b_I}}\chi(-D)^n\chi(fxy)^{\ell_p}
 \operatorname{Sl}_{p^{\ell_p}}(q_p;p^{\lambda_p}Z_\sigma^2).
\]

\emph{Case 1: $u=0$.} In this case $\ell_p=n$ and we take $p^n$ as
a period in $q$ for the majorants of both projected measures. If $n-\lambda_p>2s$, then
$2^{\nu-\gamma}\mathfrak m\equiv\sigma\mathfrak n\pmod{p^s}$
implies $p^s\mid Z_\sigma$. By \eqref{q2tail:lower},
\begin{align*}
 \operatorname{Sl}_{p^n}(q_p;p^{\lambda_p}Z_\sigma^2)
 &=p^{\lambda_p/2+s}\mathbf1_{p^{\lambda_p+2s}\mid q}
 \operatorname{Sl}_{p^{a-s-\lambda_p}}\left(\frac{q_p}{p^{\lambda_p+2s}};
           \left(\frac{Z_\sigma}{p^s}\right)^2\right).
\end{align*}
For each root $r\mods{p^{a-s-\lambda_p}}$ occurring in
\eqref{q2tail:projection}, including the translates in
\eqref{q2tail:primitive-projection}, choose a lift
$\widetilde r\mods{p^{a-\lambda_p}}$. By \eqref{q2tail:reduced-critical-root},
\begin{align*}
 e_{p^{a-s-\lambda_p}}(2rZ_\sigma/p^s)
 &=e_{p^{a-\lambda_p}}(-2\sigma\widetilde r d_p\overline f X_2\overline x)\\
 &\quad\times e_{p^{a-\lambda_p}}(2\widetilde r d_p\overline f\,
                   2^{\nu-\gamma}X_1\overline y).
\end{align*}
The product is independent of the lift since $p^s\mid Z_\sigma$.
We retain the congruence modulo $p^s$ in both rows. The mean mass
for each sign is at most
\[
 2p^{(n+\lambda_p)/2}p^{\lambda_p/2+s}p^{-\lambda_p-2s}
 =2p^{(a-s)/2}.
\]

Suppose next that $n-\lambda_p\le2s$ and $s>0$. Put
$\varrho\equiv2^{\nu-\gamma}\mathfrak m\overline{\mathfrak n}\pmod{p^n}$.
Writing $v=\varrho+p^sw$, we have (see~\cite[Appendix~A.2, (A.5)]{LS04})
\[
 p^{\lambda_p} F_0(v)\equiv p^{\lambda_p} F_0(\varrho)
 +p^{\lambda_p+s}(1-\overline\varrho^{\,2})w\pmod{p^n}.
\]
Since $2^{\nu-\gamma}d^2\mathfrak m\mathfrak n F_0(\varrho)
\equiv A_{x,y}\pmod{p^n}$, the constant term cancels the inverse phase in
the sum over $h$. Summing first over $w\mods{p^a}$ and then over
$h\mods{p^n}$, we obtain
\[
 \chi(\varrho)^n\mathbf1_{\varrho^2\equiv1\mods{p^{(a-\lambda_p)_+}}}
 p^{a-n/2}c_{p^n}(q_p),\qquad
 c_M(i)=\sideset{}{^*}\sum_{h\mods M}e_M(ih).
\]
For $\lambda_p<a$ the congruence is equivalent to
$\varrho\equiv\pm1\pmod{p^{a-\lambda_p}}$, and for $\lambda_p\ge a$
it is vacuous. If $s=0$ and $\lambda_p\ge n=a$, the local factor is
$\mathbf1_{2\mid a}\varphi(p^a)p^{-a/2}c_{p^a}(q_p)$.
Since the mean of $|c_{p^n}(q_p)|$ is $2(1-p^{-1})$, in all cases
we have $\mathfrak M_p\ll p^{a-n/2}=p^{(a-s)/2}$.

\emph{Case 2: $u>0$.} We have $s=0$, $n=a$ and $\ell_p=a+u$.
Suppose that $p^u\Vert X_1$, the case $p^u\Vert X_2$ being similar
with the two rows interchanged. In particular, $p\nmid Z_\sigma$.
Put
\[
 \beta_p=\begin{cases}
 0,&\lambda_p<a,\\
 \lambda_p-a,&a\le\lambda_p<\ell_p,\\
 u,&\lambda_p\ge \ell_p,\ 2\mid u,\\
 u-1,&\lambda_p\ge \ell_p,\ 2\nmid u.
 \end{cases}
\]
We shall take $p^{\ell_p}$ and $p^{a+\beta_p}$ as periods in $q$ for the majorants of
the projections onto the $x$- and $y$-rows, respectively, and show that
\begin{equation}\label{q2tail:oddmass}
 \mathfrak M_p\ll p^{(a-\beta_p)/2}.
\end{equation}

For $\lambda_p<\ell_p$ put $b_T=\ell_p-\lambda_p$. Summing over the lifts
of $h\mods{p^{b_T}}$, we see that the local factor vanishes unless
$p^{\lambda_p}\mid q$, in which case we write $q_0=q_p/p^{\lambda_p}$.

If $\lambda_p<a$, by \eqref{q2tail:lower} and
\eqref{q2tail:projection} the contribution of each sign is, apart
from a constant of modulus one and the factor $\chi(xy)^{\ell_p}$,
\[
 p^{a/2+\lambda_p}\mathbf1_{p^{\lambda_p}\mid q}
 \sideset{}{^*}\sum_{\substack{r\mods{p^{b_T}}\\
 r^2\equiv q_0\mods{p^{b_T}}}} e_{p^{b_T}}(2rZ_\sigma).
\]
Here $b_T=a-\lambda_p+u\ge2$, so the nonunit roots cancel.
By \eqref{q2tail:reduced-critical-root}, the phase involving
$\overline y$ depends only on $r\mods{p^{a-\lambda_p}}$, since
$p^u\Vert X_1$. Each unit root modulo $p^{a-\lambda_p}$ lifts
uniquely to a root modulo $p^{b_T}$. Thus
\begin{equation}\label{q2tail:oddpush}
 \sideset{}{^*}\sum_{\substack{r\mods{p^{b_T}}\\
 r^2\equiv q_0\mods{p^{b_T}}}}
 \delta_{r\mods{p^{a-\lambda_p}}}
 =\sideset{}{^*}\sum_{\substack{r_0\mods{p^{a-\lambda_p}}\\
 r_0^2\equiv q_0\mods{p^{a-\lambda_p}}}}\delta_{r_0}.
\end{equation}
In particular, the projected measure for the sum over $y$ depends
only on $q\mods{p^a}$, and
$\mathfrak M_p\ll p^{a/2+\lambda_p}p^{-\lambda_p}=p^{a/2}$.

If $a\le\lambda_p<\ell_p$, then $I_p(H)=\mathbf1_{2\mid a}\varphi(p^a)$.
We may suppose that $a$ is even, so that $\chi(h)^u=\chi(h)^{\ell_p}$.
Since $p^{\ell_p}\mid d^2\mathfrak m\mathfrak n$, we may take $\sigma=1$
in completing the square. With $b_T$ and $q_0$ as above, the local
factor is
\[
 \chi(fxy)^u\varphi(p^a)p^{\lambda_p/2}
 \mathbf1_{p^{\lambda_p}\mid q}\,\operatorname{Sl}_{p^{b_T}}(q_0;Z_1^2).
\]
Now $b_T\le u$, so the phase involving $\overline y$ is trivial.
At most two roots contribute in \eqref{q2tail:projection}, since
the nonunit roots cancel for $b_T\ge2$ and only the case $b_T=1$
can contribute the root $0$. The exact count may depend on
$q\mods{p^{\ell_p}}$. Bounding it by two in the projection onto the $y$-row gives the majorant
\[
 2\varphi(p^a)p^{\lambda_p/2}\mathbf1_{p^{\lambda_p}\mid q}.
\]
This has period $p^{\lambda_p}$, and the mean mass in either row
is $O(p^{a-\lambda_p/2})$.

Finally, if $\lambda_p\ge \ell_p$, both inverse phases are trivial.
The absolute value of the local factor is bounded by $p^a$ times
\[
 p^{-\ell_p/2}\left|\sideset{}{^*}\sum_{h\mods{p^{\ell_p}}}
 \chi(h)^u e_{p^{\ell_p}}(q_p h)\right|
 =\begin{cases}
 p^{-\ell_p/2}|c_{p^{\ell_p}}(q_p)|,&2\mid u,\\
 p^{(\ell_p-1)/2}\mathbf1_{v_p(q)=\ell_p-1},&2\nmid u.
 \end{cases}
\]
For $2\mid u$ we obtain $\mathfrak M_p\ll p^{a-\ell_p/2}$. For $2\nmid u$
we absorb the phase of the Gauss sum into $\epsilon_{\mathrm{loc}}$
outside both rows and replace $\mathbf1_{v_p(q)=\ell_p-1}$ by
$\mathbf1_{p^{\ell_p-1}\mid q}$ in the majorant. This gives
$\mathfrak M_p\ll p^{a-(\ell_p-1)/2}$ and proves
\eqref{q2tail:oddmass}.

Let $B_{i,\mathrm o}$ denote the odd part of $B_i$. Our choices give
\begin{align*}
 B_{1,\mathrm o}=\prod_{p\mid X_2}p^{\beta_p},\qquad
 B_{2,\mathrm o}=\prod_{p\mid X_1}p^{\beta_p}.
\end{align*}
The odd parts of $R_1$ and $R_2$ are $GX_1B_{1,\mathrm o}$ and
$GX_2B_{2,\mathrm o}$, respectively. Multiplying the above estimates over
$p\mid G$, we have
\begin{equation}\label{q2tail:oddglobal}
 \mathfrak M_o:=\prod_{p\mid G}\mathfrak M_p
 \ll C_0^{\omega(g_o)}\frac{g_o}{\sqrt{GB_{1,\mathrm o}B_{2,\mathrm o}}}.
\end{equation}

\subsection{The prime \texorpdfstring{$2$}{2}}\label{sec:prime-two}

Write $\ell_2=v_2(\Lambda)=j+2+\nu-\gamma$ and $d=2^{\delta_d}d_0$ with $d_0$ odd.
Recall that the residue classes of $x,y$ modulo $128$ are fixed.
In the sum modulo $2^{\ell_2}$ we make the change of variables
\[
 z\equiv G\mathfrak m\mathfrak n\overline{\mathfrak e} h,\qquad
 H\equiv G\mathfrak m\mathfrak n h,\qquad
 q_2\equiv\overline{\mathfrak e} q\pmod{2^{\ell_2}}.
\]
For $\sigma=\pm1$, put
\[
 Z_{2,\sigma}\equiv d\overline G
 \big(2^{\nu-\gamma}\overline{\mathfrak n}
       -\sigma\overline{\mathfrak m}\big)\pmod{2^{\ell_2}}.
\]
Then the product of the two inverse phases in
\eqref{q2tail:arithmetic-z-factor} is
\begin{align*}
 &e_{2^{\ell_2}}\big(A_{x,y}\overline{G\mathfrak m\mathfrak n}^{\,2}\overline h\big)
 e_{2^{j+2}}\big(-d^2\overline{GH}F_0(u)\big)\\
 &\qquad=e_{2^{\ell_2}}(Z_{2,\sigma}^2\overline h)
 e_{2^{j+2}}\big(-d^2\overline{GH}(F_0(u)-2\sigma)\big).
\end{align*}
For fixed $\eta$, the remaining characters and the Gauss factor
depend only on $u,h\pmod8$.

We first consider the sum over $h$. For $b\ge3$ and $h$ odd,
we complete the square and apply Lemma~\ref{Character} to obtain
\[
 \widehat{\mathfrak R}_{2^b}(h;Z)=2^{-b/2}C_b(h)e_{2^b}(Z^2\overline h),
 \qquad C_b(h)=
 \begin{cases}
 1+\mathrm i^{-h},&2\mid b,\\
 \sqrt2\,e_8(-h),&2\nmid b.
 \end{cases}
\]
Let $W$ have period $2^{c_2}$, where $c_2=3$ or $7$. Suppose that
$2^{\kappa_2}\mid Z_{2,\sigma}$ and $b=\ell_2-2\kappa_2\ge c_2$.
Write $Z_0=Z_{2,\sigma}/2^{\kappa_2}$. Define $W_b(h)=W(h)/C_b(h)$
for odd $h$ and $W_b(h)=0$ for even $h$. Let $\widehat W_b(i)$ denote
its Fourier coefficients modulo $2^{c_2}$. Splitting the sum over $h$ into
residue classes modulo $2^b$ and applying \eqref{eq:finite-fourier},
we obtain
\begin{align*}
 &2^{-\ell_2/2}\sideset{}{^*}\sum_{h\mods{2^{\ell_2}}}
 W(h)e_{2^{\ell_2}}(q_2h+Z_{2,\sigma}^2\overline h)\\
 &\qquad=2^{\kappa_2}\mathbf1_{2^{2\kappa_2}\mid q}
 \sum_{i\mods{2^{c_2}}}\widehat W_b(i)
 \mathfrak R_{2^b}\left(\frac{q_2}{2^{2\kappa_2}}+i2^{b-c_2};Z_0\right).
\end{align*}
Indeed, the extension by zero removes the even $h$ in the Fourier
inversion of $\mathfrak R_{2^b}$. As $q$ runs over the multiples of
$2^{2\kappa_2}$ modulo $2^{\ell_2}$, $q_2/2^{2\kappa_2}$ runs over all
residue classes modulo $2^b$. Hence the mean mass is at most
\[
 2^{-\kappa_2}\sum_{i\mods{2^{c_2}}}|\widehat W_b(i)|
 \ll 2^{-\kappa_2}\|W\|_\infty.
\]
If the whole weight $V(h)=W(h)e_{2^{\ell_2}}(Z_{2,\sigma}^2\overline h)$
on odd $h$ has period $2^{h_*}$, where $h_*=\min(\ell_2,7)$, we use
instead
\[
 \left|2^{-\ell_2/2}\sideset{}{^*}\sum_{h\mods{2^{\ell_2}}}V(h)e_{2^{\ell_2}}(q_2h)\right|
 \le 2^{\ell_2/2}\|V\|_\infty\mathbf1_{2^{\ell_2-h_*}\mid q}.
\]
The mean of the right-hand side is $\ll 2^{-\ell_2/2}\|V\|_\infty$.

We next consider the sum over $u$ in \eqref{eq:dyadic-character-sum}.
Put
\[
 s=j-\alpha+1,\qquad b_*=j+2-2\delta_d,\qquad
 b_1=\lfloor b_*/2\rfloor,\qquad b_2=\lceil b_*/2\rceil.
\]
Since $F_0(u)\pmod{2^{j+2}}$ depends only on $u\pmod{2^j}$, we
may sum over $u\mods{2^{j+2}}$ and divide by four.
Suppose that $b_*\ge8$ and $b_*>2s$. We apply stationary phase modulo
$2^{b_*}$ (cf.~\cite[Theorem~1.8(a) and Example~1.15]{DF}).
Writing $u=u_0+2^{b_2}w$, we have
\[
 F_0(u)\equiv F_0(u_0)+2^{b_2}w(1-\overline{u_0}^{\,2})
 \pmod{2^{b_*}}.
\]
The congruence modulo $2^s$ and the Gauss factor are independent
of $w$. The sum over $w$ therefore vanishes unless
$u_0^2\equiv1\pmod{2^{b_1}}$. There are at most eight such classes
$u_0\mods{2^{b_2}}$, each with coefficient $O(2^{j-b_2})$.
Choose $\sigma=\pm1$ so that $u_0\equiv\sigma\pmod{2^{b_1-1}}$.
Then
\[
 F_0(u_0)-2\sigma\mathrel{\equiv}(u_0-\sigma)^2\overline{u_0}
 \equiv0\pmod{2^{b_*-3}}.
\]
Thus, on taking out $e_{2^{\ell_2}}(Z_{2,\sigma}^2\overline h)$, the
remaining weight has period $8$ in $h$.

\emph{Case 1: $\alpha<j$.} We have $\nu=\gamma=\alpha$ and
$\ell_2=j+2$. Put
\[
 \varrho\equiv\mathfrak m\overline{\mathfrak n}\pmod{2^{\ell_2}},\qquad
 c_\eta=\eta2^{s-1},\qquad \varrho_0=\varrho+c_\eta.
\]
Since $\ell'$ is odd, the congruence in $\mathcal U_{\eta,j}(v)$
reduces to $u\equiv\varrho_0\pmod{2^s}$. The two inverse phases
have product
\[
 e_{2^{\ell_2}}\big(d^2\overline{GH}(F_0(\varrho)-F_0(u))\big).
\]
We take $2^{\ell_2}$ as a period for both majorants in $q$ and prove that
\begin{equation}\label{q2tail:unsatmass}
 \mathfrak M_2\ll 2^{\alpha-(j+2)/2}.
\end{equation}

If $b_*\le7$ or $b_*\le s$, the whole weight has period $2^{h_*}$
in $h$. In fact, for $b_*\le s$ the phase is trivial, since
\[
 F_0(u)-F_0(\varrho)
 \mathrel{\equiv}(u-\varrho)(1-\overline u\,\overline\varrho)
 \equiv0\pmod{2^s}.
\]
Each class $u\mods{2^{h_*}}$ compatible with
$u\equiv\varrho_0\pmod{2^s}$ has $2^{\ell_2-\max(s,h_*)}$ lifts
modulo $2^{\ell_2}$. Compatibility depends only on
$\varrho_0\pmod{2^{\min(s,h_*)}}$, which is fixed. Hence
$\|V\|_\infty\ll2^\alpha$, giving \eqref{q2tail:unsatmass}.

Suppose that $b_*\ge8$ and $s<b_*\le2s$. Then $s\ge4$.
Writing $u=\varrho_0+2^sw$ and expanding $F_0(u)$ modulo $2^{b_*}$,
we see that the sum over $w$ vanishes unless
$\varrho_0^2\equiv1\pmod{2^{b_*-s}}$. In this case
\[
 F_0(\varrho)-F_0(\varrho_0)
 \mathrel{\equiv}-c_\eta(1-\overline\varrho\,\overline{\varrho_0})
 \equiv0\pmod{2^{b_*-2}},
\]
since $s-1+\min(b_*-s,s-1)\ge b_*-2$.
Put $m_0=b_*-s$. By the last identity,
$\varrho\pmod{2^{m_0+2}}$ determines the difference modulo
$2^{b_*}$. There are at most four choices for
$\varrho_0\mods{2^{m_0}}$, each with four lifts modulo $2^{m_0+2}$.
For each resulting $\varrho$ we impose
\[
 x\equiv\varrho X_2\overline{X_1}y\pmod{2^{m_0+2}},
 \qquad m_0+2\le s+2\le j+2.
\]
The remaining weight has period $8$ in $h$. The lifts of $u$
contribute $2^{\ell_2-s-2}=2^{\alpha-1}$ after division by four.
Thus \eqref{q2tail:unsatmass} follows as before.

Finally, suppose that $b_*\ge8$ and $b_*>2s$. For each of the
classes $u_0$ found above, the congruence on $u$ gives
\[
 \varrho\equiv u_0-c_\eta\pmod{2^s},\qquad
 x\equiv(u_0-c_\eta)X_2\overline{X_1}y\pmod{2^s}.
\]
Since $b_1\ge s$, we have $\varrho\equiv\sigma\pmod{2^{s-1}}$ and
hence $2^{\kappa_2}\mid Z_{2,\sigma}$ for $\kappa_2=\delta_d+s-1$.
Now $b=\ell_2-2\kappa_2=b_*-2s+2\ge3$. We apply the Fourier expansion
above with $c_2=3$. As in the case of odd primes, for each root
$r\mods{2^b}$ we choose a lift $\widetilde r\mods{2^{\ell_2-\kappa_2}}$
and write
\begin{align*}
 e_{2^b}(2rZ_0)
 &=e_{2^{\ell_2-\kappa_2}}(-2\sigma\widetilde r d\overline G\,
                          \overline{\mathfrak m})\\
 &\quad\times e_{2^{\ell_2-\kappa_2}}(2\widetilde r d\overline G\,
                          \overline{\mathfrak n}).
\end{align*}
The product is independent of the lift. Keeping the congruence
modulo $2^s$ in both rows and using $\|W\|_\infty\ll2^{j-b_2}$,
we obtain
\[
 \mathfrak M_2\ll2^{j-b_2-\kappa_2}\le2^{\alpha-(j+2)/2}.
\]
This proves \eqref{q2tail:unsatmass}.

\emph{Case 2: $\alpha=j$.} In this case $\eta$ is determined by
$\nu,\gamma$ and $u$ runs over all odd residue classes. Put
\[
 v_0=\min(2\delta_d,\ell_2),\qquad b=\ell_2-v_0,\qquad
 \beta_2=(v_0-j-2)_+\le\nu-\gamma.
\]
When $b_*\ge8$, the preceding calculation with $s=1$ gives, for
each sign $\sigma=\pm1$, a weight $W$ of period $8$ satisfying
$\|W\|_\infty\ll2^{j-b_2}$. When $b_*<8$, we take $\sigma=1$, in
which case the coefficient $W(h)$ of $e_{2^{\ell_2}}(Z_{2,1}^2\overline h)$
has period $128$ and satisfies $\|W\|_\infty\ll2^j$. In either case
\[
 \|W\|_\infty\ll\min(2^j,2^{(j+v_0)/2}).
\]
For $b\ge8$ we use the Fourier expansion with $\kappa_2=\delta_d$ and with $c_2=3$ if $b_*\ge8$, $c_2=7$ otherwise,
whereas for $b<8$ the whole weight has period $2^{h_*}$ in $h$ and
depends on $x,y$ only through their residue classes modulo $128$. It follows
in both cases that
\begin{equation}\label{q2tail:satmass}
 \mathfrak M_2\ll\min(2^j,2^{(j+v_0)/2})2^{-v_0/2}
 \ll2^{(j-\beta_2)/2}.
\end{equation}

It remains to determine a period in $q$ for the majorant on the $y$-row,
since we may always take $2^{\ell_2}$ for the majorant on the $x$-row.
Suppose that $\nu>\gamma$ and $b\ge8$. For $2^{v_0}\mid q$, write
$q_0=q_2/2^{v_0}$. We have
\[
 Z_0\equiv d_0\overline G
 \big(2^{\nu-\gamma}\overline{\mathfrak n}
                   -\sigma\overline{\mathfrak m}\big)\pmod{2^b},
\]
which is odd. For each translate of $q_0$, the even roots cancel
in \eqref{q2tail:root-fourier-definitions}. Indeed, for $2\mid r$,
the change of variables $r\mapsto r+2^{b-2}$ preserves
$r^2\pmod{2^b}$ and changes the sign of $e_{2^b}(2Z_0r)$.

We claim that for $0\le\kappa\le b-1$ the measure
\begin{equation}\label{q2tail:dyadpush}
 \sideset{}{^*}\sum_{\substack{r\mods{2^b}\\
 r^2\equiv q_0\mods{2^b}}}
 \delta_{(r\mods4,\,r\mods{2^\kappa})}
\end{equation}
depends only on $q_0\pmod{2^{\max(3,\kappa+1)}}$. In fact, there
are no odd roots unless $q_0\equiv1\pmod8$, in which case there
are two in each odd residue class modulo $4$. If $r,r'$ belong
to the same odd class modulo $4$, then $v_2(r+r')=1$. Hence
\[
 r^2\equiv r'^2\pmod{2^{\kappa+1}}
 \quad\Longrightarrow\quad r\equiv r'\pmod{2^\kappa}.
\]
This proves the claim, including the multiplicities of the roots.

For each $i\mods{2^{c_2}}$, we apply \eqref{q2tail:dyadpush}
with $q_0$ replaced by $q_0+i2^{b-c_2}$. The coefficient of $r$
in the phase involving $\overline{\mathfrak n}$ is
$2^{\nu-\gamma+1}d_0\overline{G\mathfrak n}$. Thus in the sum
over $y$ we need only retain
\[
 (r\mods4,\,r\mods{2^\kappa}),\qquad
 \kappa=(b-\nu+\gamma-1)_+,
\]
whereas in the sum over $x$ we retain $r\mods{2^b}$.
Since $v_0+b=\ell_2$, the period in $q$ of the projected measure for
the sum over $y$ divides
\[
 2^{v_0+\max(3,\kappa+1)}=2^{\max(v_0+3,j+2)}.
\]
For $\nu=\gamma$ we have $\ell_2=j+2$, and for $b<8$ we have
$\ell_2=v_0+b\le j+9+\beta_2$. We may therefore keep the full period
$2^{\ell_2}$ in these two cases. Setting $\beta_2=0$ when $\alpha<j$,
we may take in all cases
\begin{equation}\label{q2tail:Dsafe}
 v_2(R_1)=\ell_2,\qquad v_2(R_2)=\min\{\ell_2,j+9+\beta_2\}.
\end{equation}

\begin{proof}[Proof of Lemma~\ref{lem:local-estimates}]
Combining \eqref{q2tail:Dsafe} with the odd parts of $R_1,R_2$
obtained in \S\,\ref{sec:odd-prime-powers}, we get
\eqref{q2tail:full-row-periods} with
\[
 B_1=B_{1,\mathrm o},\qquad B_2=2^{\min(\nu-\gamma,7+\beta_2)}B_{2,\mathrm o}.
\]
In particular, $B_1\mid X_2$ and $B_2\mid2^{\nu-\gamma}X_1$.

We now combine the local factors to obtain \eqref{eq:row-separation}.
Let $\omega$ record the signs, translations and square roots
occurring in the local sums, together with the data at $2$, namely
$\eta$ and, when needed, the class of $u_0$ or $\varrho$. Whenever a root needs to
be lifted, we choose its least nonnegative representative,
independently of $x$ and $y$. Each congruence relating $x$ and $y$ is of the form
$x\equiv \upsilon y\pmod M$ with $(\upsilon,M)=1$. By the Chinese remainder
theorem we may combine them into a single such congruence. We then
write $y\equiv\iota\pmod M$ and $x\equiv \upsilon\iota\pmod M$, as in
\S\,\ref{sec6.3}. Intersecting these classes with the fixed classes
modulo $128$ and imposing $(xy,2G\mathfrak e)=1$, we obtain the required
disjoint classes in either row. We allow empty classes.

Both $\pi_1\omega$ and $\pi_2\omega$ retain the data determining
this congruence. Indeed, at an odd prime the moduli of a root in
the two rows can differ only when $u>0$ in the notation of
\S\,\ref{sec:odd-prime-powers}, in which case $s=0$. At $2$ this
occurs only when $\nu>\gamma$, in which case $\alpha=j$.
In either case there is no congruence at that prime relating
$x$ and $y$. Thus for fixed $\omega_i$ the classes
$\mathcal C_{i,\iota}(\omega_i)$ and the separate characters and
phases $\theta_i(n,\omega_i)$ are independent of $q$.

For each $\omega$ we take $m_q(\omega)$ to be the product of the
bounds for the absolute values of the local coefficients, with
the root and divisibility conditions retained. These bounds are
uniform in $\iota$.
We absorb the remaining factors of modulus at most one into
$\epsilon_{\mathrm{loc}}(q,\omega,\iota)$. This proves
\eqref{eq:row-separation}. Since $(\mathfrak e,2G)=1$, multiplication by
$\overline{\mathfrak e}$ permutes the residue classes of $q$ at each prime
dividing $2G$. The same holds for $q/p^i$ when $p^i\mid q$.
By \eqref{q2tail:oddpush}, \eqref{q2tail:dyadpush} and the estimates
in the remaining cases, the product of the local majorants over
$p\mid 2G$ satisfies
\[
 (\pi_i)_*\mu_q\le\nu_{i,\rho}\quad(q\equiv\rho\pmod{R_i}),\qquad
 \mathfrak M_i^{\rm row}\le\mathfrak M_o\mathfrak M_2=:\mathfrak M,
\]
where the mean factors by the Chinese remainder theorem.
For $\alpha<j$ we have $\nu=\gamma$ and use
\eqref{q2tail:unsatmass}. For $\alpha=j$, by \eqref{q2tail:satmass},
\[
 2^{\min(\nu-\gamma,7+\beta_2)/2}\mathfrak M_2
 \ll 2^{(7+\beta_2)/2}2^{(j-\beta_2)/2}
 \ll 2^{\alpha-j/2}.
\]
Together with \eqref{q2tail:oddglobal} this gives
\eqref{eq:local-mass-bound}.

Finally, all prime factors of $R_i$ divide $2G$, so that
$(n_i,2\mathfrak e R_i)=1$. By quadratic reciprocity $(\frac{\mathfrak e\Lambda}{n_i})$
has period dividing $8G\mathfrak e$. At the odd primes the congruences and
inverse phases have periods dividing $GX_1$ in $x$ and $GX_2$
in $y$. Indeed, if $p\nmid X_1X_2$ the modulus divides $p^{v_p(G)}$.
If $p^u\Vert X_1$ with $u>0$, the factor $X_1$ multiplying
$\overline y$ in \eqref{q2tail:reduced-critical-root} reduces the
modulus in $y$ from $p^{a+u}$ to $p^a$. The case $p\mid X_2$
is similar. At $2$ the modulus of the inverse phase in $x$ divides
$2^{\ell_2}$, and that in $y$ divides $2^{j+2}$ by the factor
$2^{\nu-\gamma}$ multiplying $\overline{\mathfrak n}$. Including
the fixed classes modulo $128$, we see that the periods in the
two rows divide $128\mathfrak e R_i$, as desired.
\end{proof}

\subsection{Proof of Proposition~\ref{q2tail:S4}}\label{sec:large-moduli-proof}
Let $a_{\mathfrak b}$ denote the restriction of $a$ to integers of the form $k = k(x)$ in \eqref{q2tail:row-labels} with $x \asymp N_1$ and $(x, 2G\mathfrak e) = 1$, and let $b_{\mathfrak b}$ denote the restriction of $b$ to integers $\ell = \ell(y)$ with $y \asymp N_2$ and $(y, 2G\mathfrak e) = 1$.
Taking $a^{(i)}(n)=0$ off the respective row, we have
\begin{align*}
 \|a^{(1)}\|_2\le\|a_{\mathfrak b}\|_2,\qquad\text{and}\qquad
 \|a^{(2)}\|_2\le\|b_{\mathfrak b}\|_2.
\end{align*}
In \eqref{q2tail:whole-poisson-block}, we first separate the
variables in $\mathcal W$ as in \S\,\ref{sec6.2}, reducing to
subintervals $\mathcal J_i \subset N_i I_i$. We split $x$ and $y$
into the $O(1)$ residue classes modulo $128$ and use \eqref{eq:complete-factor}
and \eqref{eq:row-separation} with the local data from
Lemma~\ref{lem:local-estimates}. We now apply Lemma~\ref{q2tail:marginal}
for $q \asymp Q_*$. In \eqref{q2tail:two-row-sieve} we absorb the
factors $\mu(\mathfrak e)$, $e(\Phi_*(q/Q_*))$, $\mu(r)$, the fixed sign in \eqref{eq:complete-factor},
$\epsilon_{\mathrm{loc}}(q,\omega,\iota)$ and the normalized weight
from $\partial_1\partial_2\mathcal W$ into $\epsilon(q,\omega,r,\iota)$.
Since $\mathfrak M_i^{\rm row} \le \mathfrak M$, we obtain, up to
the negligible errors from \S\,\ref{sec6.2},
\begin{equation}\label{eq:common-block-bound}
 |\mathcal S_{\mathfrak b}|
 \ll \frac{H_0\mathfrak M}{K\sqrt{P L_*}}\,
 (R_1 H_1 R_2 H_2)^{1/2}
\end{equation}
for any bounds $H_1, H_2$ as in Lemma~\ref{q2tail:marginal} that
hold uniformly in $\mathcal J_1, \mathcal J_2$ and in the residue
classes of $x$ and $y$ modulo $128$.

Let $J=2^{\gamma-\alpha}=2^{(\gamma-j)_+}$. From \eqref{q2tail:period-labels} and \eqref{q2tail:dual-scales} we have
$H_0Q_*=PL_*$ and
$\sqrt{P L_*}/K=2^{1+j/2-\gamma}\sqrt{PG}/(g_ot)$.
Combining this with \eqref{eq:local-mass-bound} gives
\begin{equation}\label{eq:row-mass-scale}
 \frac{H_0Q_*}{K\sqrt{P L_*}}\,\mathfrak M\sqrt{B_1B_2}
 \ll C_0^{\omega(g_o)}\frac{\sqrt P}{Jt}.
\end{equation}

For $C\ge d^2$, we have $\mathcal R_i=1$ and $(n, R_i) = 1$ on row $i$ by Lemma~\ref{lem:local-estimates}. The final assertion of Lemma~\ref{q2tail:marginal} together with $\tau(n) \ll T^\varepsilon$ and $Q_* + R_i N_i^2 \ll Q_* B_i$ from \S\,\ref{sec:local-estimates} yields
\[
 R_i H_i \ll T^\varepsilon (Q_* + R_i N_i^2)\|a^{(i)}\|_2^2 \ll T^\varepsilon Q_* B_i \|a^{(i)}\|_2^2
\]
uniformly in $\mathcal J_i$. 
Substituting this into \eqref{eq:common-block-bound} and using
\eqref{eq:row-mass-scale}, we obtain
\begin{equation}\label{q2tail:budget}
 \begin{aligned}
 |\mathcal S_{\mathfrak b}|
 &\ll T^{\varepsilon+O(\varepsilon_0)}
 \frac{H_0Q_*}{K\sqrt{P L_*}}\,
 \mathfrak M\sqrt{B_1B_2}\,
 \|a_{\mathfrak b}\|_2\|b_{\mathfrak b}\|_2\\
 &\ll T^{\varepsilon+O(\varepsilon_0)}
 C_0^{\omega(g_o)}\frac{\sqrt P}{Jt}
 \|a_{\mathfrak b}\|_2\|b_{\mathfrak b}\|_2 .
 \end{aligned}
\end{equation}

To sum \eqref{q2tail:budget} over $\mathfrak b$, we fix $k$. Then $g_ot\mid k_o$, and
$g_o,t$ determine $X_1$. All prime factors of $G/g_o$ and $X_2$
divide $g_o$. For fixed $D_{\mathrm{ht}},\delta_0>0$ we have
\[
 \#\{n\le T^{D_{\mathrm{ht}}}:\operatorname{rad}(n)\mid g_o\}
 \le T^{D_{\mathrm{ht}}\delta_0}\prod_{p\mid g_o}(1-p^{-\delta_0})^{-1}
 \ll_{\delta_0,\varepsilon}T^{D_{\mathrm{ht}}\delta_0}g_o^\varepsilon .
\]
Taking $\delta_0$ sufficiently small and counting the divisors
$\mathfrak e \mid \operatorname{rad}(t)$, we see that each fixed pair
$(g_o, t)$ gives rise to $O(T^\varepsilon)$ tuples $\mathfrak b$. For fixed $k$, the condition $g_o t \mid k_o$ allows at most $\tau(k_o)^2 \ll T^\varepsilon$ pairs $(g_o, t)$, so $k$ appears in $O(T^\varepsilon)$ tuples $\mathfrak b$, and similarly for $\ell$. Hence, by Cauchy's inequality, 
\[
 \sum_{\mathfrak b}\|a_{\mathfrak b}\|_2\|b_{\mathfrak b}\|_2
 \le\left(\sum_{\mathfrak b}\|a_{\mathfrak b}\|_2^2\right)^{1/2}
     \left(\sum_{\mathfrak b}\|b_{\mathfrak b}\|_2^2\right)^{1/2}
 \ll T^\varepsilon\|a\|_2\|b\|_2 .
\]
We now sum \eqref{q2tail:budget} over the tuples $\mathfrak b$
with $\nu \ge \gamma$, using $C_0^{\omega(g_o)} \ll T^\varepsilon$
and $Jt \ge 1$. We add the transposed contribution from the range
$\nu < \gamma$ in \S\,\ref{sec6.1} and the negligible errors from
\S\,\ref{q2tail:sec-block}. Restoring the factor
$\|\psi\|_{W^{A,\infty}}^2$ by homogeneity as in
\S\,\ref{q2repair:complete-phase} and adjusting $\varepsilon$ gives
\eqref{q2tail:S4-bound}. For admissible $\xi$ with $|\xi| \le 3\sqrt P$,
we can absorb $(\ell/k)^{\mathrm i\xi}$ into $a_k\overline{b_\ell}$
in \S\,\ref{sec6.2} without changing $\|a\|_2$ or $\|b\|_2$.
Exchanging $k$ and $\ell$ for $\nu < \gamma$ merely replaces $\xi$
by $-\xi$, so \eqref{q2tail:S4-bound} holds equally for
$\mathcal S_{d,C}^{(\xi)}(a,b)$.\qed

\subsection{An oscillatory row estimate}\label{sec:oscillatory-row}
We now turn to the proof of Proposition~\ref{prop:small-moduli}. In this range we have $C < d^2$, and
the factor $\mathcal R_i(q,n)$ in \eqref{q2tail:whole-poisson-block}
depends on $q$. To bound $H_i$ in \eqref{eq:common-block-bound},
we open the square and apply Poisson summation along the progression
in $q$. For large dual frequencies we apply stationary phase and
then a second derivative estimate in one of the two row variables.
The estimate must be uniform in the endpoints of the intervals
introduced in \S\,\ref{sec6.2}.

We formulate this estimate for a single row with $n\asymp M$.
For positive integers $U,B',\mathfrak e$ with $4\mid U$ and $2\nmid \mathfrak e$, let
\[
 A'=U\mathfrak e,\qquad R=UB',\qquad Q=\frac{M^2U^2\mathfrak e T^2}{4X^2},\qquad
 W=\frac{RM^2}Q=\frac{4B'}{A'}\left(\frac XT\right)^2.
\]
Let $\{\mathcal C_\iota\}$ be pairwise disjoint subsets of $\Z$ consisting of integers coprime to $2A'B'$, and let $\Theta : \Z \to \mathbb C$ satisfy $|\Theta(n)| \le 1$. Suppose that $\Theta$ and each indicator $\mathbf 1_{\mathcal C_\iota}$ have period $128A'B'$.  Only positive integers $n$ occur in the sums below. For $n\ge1$ with
$(n,2A'B')=1$ let
$\beta(n)\equiv d^2\overline{U^2 \mathfrak e}\pmod n$. For positive integers $q,r$ and an arbitrary interval $\mathcal J$ contained in a fixed dyadic range $n \asymp M$, define
\[
 Y_{r,\iota}(q)=\sum_{\substack{n\in\mathcal J\cap\mathcal C_\iota\\r\mid n}}
 \Theta(n)\operatorname{Sl}_n(q;\beta(n))e\left(-\frac{d^2M^2}{Cn^2}\mathcal F(q/Q)\right).
\]

\begin{lemma}\label{lem:oscillatory-row}
Let $P=CT^2/X^2$ and let $\mathcal F$ be as
in \eqref{eq:separated-shift-phase}. Suppose that $C<d^2\le C\sqrt P$, $1\ll M\ll K\ll P$ and
$P\gg T^{1/2}$, and that all parameters are polynomially bounded in $T$.
Then for every $\rho\mods R$,
\begin{equation}\label{eq:oscillatory-row}
 \sum_{\substack{q\asymp Q\\q\equiv\rho\mods R}}\sum_{r\ge 1}\sum_\iota
 |Y_{r,\iota}(q)|^2\ll T^\varepsilon\frac{QM}R
 \left(1+W+W^{3/2}\sqrt{A'B'}\,\frac{d^2\sqrt P}{CM}\right).
\end{equation}
\end{lemma}

\begin{proof}
Fix a nonnegative $\Upsilon\in C_c^\infty((0,\infty))$ equal to one
on the fixed range of $q/Q$ in \eqref{eq:oscillatory-row}.
By positivity, the left-hand side of \eqref{eq:oscillatory-row} is bounded by
\[
 \mathcal S_\Upsilon=\sum_{\substack{q\ge 1\\q\equiv\rho\mods R}}
 \Upsilon(q/Q)\sum_{r\ge 1}\sum_\iota |Y_{r,\iota}(q)|^2.
\]
When we open the square, the sum over $r$ evaluates to $\tau((n,n'))$, while the sum over $\iota$ restricts $n$ and $n'$ to the same set $\mathcal C_\iota\cap\mathcal J$.

For fixed $n, n'$ and units $v \mods n$, $v' \mods{n'}$ arising from \eqref{q2tail:clean-kernels}, Poisson summation along the progression $q \equiv \rho \mods R$ yields
\[
 \begin{aligned}
 &\sum_{\substack{q\ge1\\q\equiv\rho\mods R}}\Upsilon(q/Q)
 e\left(q\left(\frac vn-\frac{v'}{n'}\right)
 -\frac{d^2}C\mathcal F(q/Q)\left(\frac{M^2}{n^2}-\frac{M^2}{n'^2}\right)\right)\\
  &\qquad=\frac QR\sum_{\ell_0\in\Z}e_R(\rho\ell_0)\Xi_\varpi(n,n'),
 \end{aligned}
\]
where we group the dual terms according to the integer
\[
 \varpi=R(vn'-v'n)-\ell_0nn',
\]
and
\[
 \Xi_\varpi(n,n')=\int_0^\infty\Upsilon(y)e\left(\frac{Q\varpi}{Rnn'}y-\frac{d^2}C\mathcal F(y)
 \left(\frac{M^2}{n^2}-\frac{M^2}{n'^2}\right)\right)\,\dd y.
\]

For $\varpi\in\mathbb Z$ define
\[
 \begin{aligned}
 \mathcal Z_\varpi
 &=\sum_\iota\sum_{n,n'\in\mathcal J\cap\mathcal C_\iota}
 \frac{\tau((n,n'))\Theta(n)\overline{\Theta(n')}}{\sqrt{nn'}} \Xi_\varpi(n,n')\\
 &\quad\times
 \sideset{}{^*}\sum_{\substack{v\mods n,\,v'\mods{n'}\\
 R(vn'-v'n)\equiv \varpi\mods{nn'}}}
 \left(\frac vn\right)\left(\frac{v'}{n'}\right)
 e_n(\beta(n)\overline v)e_{n'}(-\beta(n')\overline{v'})
 e_R\left(\rho\,\frac{R(vn'-v'n)-\varpi}{nn'}\right).
 \end{aligned}
\]
The fraction in the last exponential is the unique integer $\ell_0$
for these representatives. Thus 
\[
\mathcal S_\Upsilon=(Q/R)\sum_\varpi\mathcal Z_\varpi.
\]
The rapid decay in $\ell_0$ for each of the finitely many tuples
$(n,n',v,v')$ justifies this rearrangement of the sums.

If $\varpi = 0$, the reduced fractions $Rv/n$ and $Rv'/n'$ agree modulo $1$, which forces $n = n'$ and $v \equiv v' \mods n$. All characters and phases cancel. Since $\Xi_0(n,n) \ll 1$, we obtain
\[
 |\mathcal Z_0|\ll\sum_{n\asymp M}\frac{\tau(n)\varphi(n)}n\ll MT^\varepsilon.
\]

Suppose now that $\varpi\ne 0$. Within this proof let $g=(n,n')$ and write $n = ga$, $n' = gb$. The congruence $R(vgb - v'ga) \equiv \varpi \mods{g^2 ab}$ implies $g \mid \varpi$, so  $\varpi = g\varpi_0$. As $v,v'$ are units, we have
\begin{equation}\label{eq:row-congruence}
 R(bv-av')\equiv \varpi_0\mods{gab},\qquad (a,b)=(\varpi_0,ab)=1.
\end{equation}
Indeed, reducing \eqref{eq:row-congruence} modulo $a$ gives $\varpi_0 \equiv Rbv \mods a$, while reducing modulo $b$ gives $\varpi_0 \equiv -Rav' \mods b$. Since $(gab, R) = 1$ and $v, v'$ are units, $(\varpi_0, ab) = 1$ holds automatically.

We observe that each pair of units $u, u' \mods g$ satisfying $R(bu - au') \equiv \varpi_0 \mods g$ lifts uniquely to a solution $v \mods{ga}$, $v' \mods{gb}$ of \eqref{eq:row-congruence} with $(v, ga) = (v', gb) = 1$. Writing $v = u + g\mathfrak r$ and $v' = u' + g\mathfrak r'$, the congruence \eqref{eq:row-congruence} becomes
\[
 b\mathfrak r-a\mathfrak r'\equiv\frac{\varpi_0\overline R-bu+au'}g\mods{ab},
\]
where $\overline R$ is taken modulo $gab$. Reduction modulo $a$ and $b$
determines $\mathfrak r\mods a$ and $\mathfrak r'\mods b$, respectively. The condition $(\varpi_0, ab) = 1$ guarantees that the lifts $v$ and $v'$ are units.

Since $(a,b)=1$, the map $(u, u') \mapsto bu - au'$ from $(\Z/g\Z)^2$ to $\Z/g\Z$ is surjective, so each residue class has $g$ preimages and in particular at most $g$ unit pairs $(u, u')$ occur.
Using $\Xi_\varpi\ll 1$, together with $(nn')^{-1/2}\asymp M^{-1}$ and $\tau(g)\ll T^\varepsilon$,
we find
\[
 |\mathcal Z_\varpi|\ll T^\varepsilon\sum_{\substack{g\mid |\varpi|\\g\ll M}}
 \left(\frac Mg\right)^2\frac gM\ll MT^\varepsilon\log(2+M).
\]
Summing over $0<|\varpi|\le W$, we obtain
\[
 \sum_{0<|\varpi|\le W}|\mathcal Z_\varpi|
 \ll MWT^\varepsilon\log(2+M).
\]

For $|\varpi|>W$, we seek to exploit cancellation in the sum over $a$.
Denote by $\mathcal Z_{\varpi,g}$ the part of $\mathcal Z_\varpi$ with $(n,n')=g$.
Fix $g,b$ and $\varpi$. For each admissible $a$ and each eligible
pair $u,u'\mods g$, the unique lifts $v\mods{ga}$ and $v'\mods{gb}$
depend on $a,u,u'$. We suppress this dependence in $v,v'$ and in
$z,z',w_1,w_2$ below. Choose integers $z,z'$ satisfying
\[
 z \equiv \overline{U^2 \mathfrak e v} \mods{ga}, \qquad z' \equiv \overline{U^2 \mathfrak e v'} \mods{gb}.
\]
Since $A'R = U^2 \mathfrak e B'$, \eqref{eq:row-congruence} gives $A'\varpi_0 z \equiv B'b \mods a$ and $A'\varpi_0 z' \equiv -B'a \mods b$.
Hence there exist integers $w_1, w_2$ such that
\begin{equation}\label{eq:row-inverses}
 A'\varpi_0 z=B'b+aw_1,\qquad A'\varpi_0 z'=-B'a+bw_2.
\end{equation}
The two inverse phases therefore split as
\begin{equation}\label{eq:row-reciprocity}
 e_{ga}(d^2z)e_{gb}(-d^2z')=e\left(\frac{d^2B'}{A'\varpi}
 \left(\frac ba+\frac ab\right)\right)e\left(\frac{d^2(w_1-w_2)}{A'\varpi}\right).
\end{equation}

We claim that the last factor $e(d^2(w_1 - w_2)/(A' \varpi))$ depends only on $a \mods{A'|\varpi|}$ among admissible integers $a$. Indeed, multiplying \eqref{eq:row-congruence} by $A'z$ modulo $ga$ and by $A'z'$ modulo $gb$ and comparing with \eqref{eq:row-inverses}, we obtain
\[
 a w_1 \equiv -a B' v' \overline v \mods{ga}, \qquad b w_2 \equiv b B' v \overline{v'} \mods{gb},
\]
and dividing by $a$ and $b$, respectively, yields $w_1 \equiv -B' u' \overline u \mods g$ and $w_2 \equiv B' u \overline{u'} \mods g$.

Now let $\widetilde a \equiv a \mods{g A' |\varpi_0|}$ be another admissible integer with $u, u'$ fixed. Write $\widetilde z, \widetilde z', \widetilde w_1, \widetilde w_2$ for the corresponding integers. Since $u, u'$ are unchanged, each agrees with its original value modulo $g$. Subtracting the two instances of \eqref{eq:row-inverses} gives
\[
 A' \varpi_0(\widetilde z - z) = a(\widetilde w_1 - w_1) + (\widetilde a - a)\widetilde w_1, \qquad A' \varpi_0(\widetilde z' - z') = -B'(\widetilde a - a) + b(\widetilde w_2 - w_2).
\]
Because $g$ divides $\widetilde z - z$ and $\widetilde z' - z'$, while $g A' |\varpi_0|$ divides $\widetilde a - a$, both equations reduce modulo $g A' |\varpi_0|$ to
\[
 a(\widetilde w_1-w_1)\equiv b(\widetilde w_2-w_2)\equiv0
 \pmod{gA'|\varpi_0|}.
\]

Since $g\mid \widetilde w_i-w_i$, we may divide both congruences
by $g$. As $(ab,A'\varpi_0)=1$, we can then cancel $a$ and $b$
modulo $A'|\varpi_0|$. Thus both $\widetilde w_1 - w_1$ and
$\widetilde w_2 - w_2$ are divisible by $gA'|\varpi_0|=A'|\varpi|$,
even when $g$ shares prime factors with $ab$ or $\varpi_0$. Hence the claim follows.

Next, reducing \eqref{eq:row-congruence} modulo $a$ and $b$ gives $v \equiv \overline{Rb} \varpi_0 \mods a$ and $v' \equiv -\overline{Ra} \varpi_0 \mods b$, so quadratic reciprocity yields
\[
 \left(\frac v{ga}\right)\left(\frac{v'}{gb}\right)
 =\left(\frac ug\right)\left(\frac{u'}g\right)
 \left(\frac{R\varpi_0}a\right)\left(\frac{-R\varpi_0}b\right)(-1)^{(a-1)(b-1)/4}.
\]
For all positive $a$ with $(a,b)=1$, without the interval restriction on $ga$, we collect the arithmetic factors in $\mathcal P_b(a)$, suppressing the fixed $g,\varpi$.
If $(\varpi_0, ab) = 1$ and $ga, gb$ belong to a common class
$\mathcal C_\iota$, we set
\[
 \mathcal P_b(a)=\Theta(ga)\overline{\Theta(gb)}\,e_R(\rho\ell_0)
 \sum_{u,u'}\left(\frac v{ga}\right)\left(\frac{v'}{gb}\right)
 e\left(\frac{d^2(w_1-w_2)}{A'\varpi}\right).
\]

Here the sum runs over pairs of units $u, u' \mods g$ satisfying
$R(bu - au') \equiv \varpi_0 \mods g$, with $v, v'$ denoting
their unique lifts. The factor $e_R(\rho\ell_0)$ is independent of
the pair, since $\ell_0\equiv -\varpi\overline{nn'}
\equiv -\varpi_0\overline{gab}\mods R$.
For all other $a$ with $(a,b)=1$, we set $\mathcal P_b(a) = 0$. Since the sets $\mathcal C_\iota$ are pairwise disjoint and at most $g$ unit pairs occur, we have $|\mathcal P_b(a)| \le g$.

For fixed $g,b,\varpi$ set $\mathcal L=128A'B'|\varpi|$. The conditions
on $u,u'$ have period $g$ in $a$, the phase $e_R(\rho\ell_0)$ has
period $R$, and the last exponential in $\mathcal P_b(a)$ has period
$A'|\varpi|$ on the admissible set. By quadratic reciprocity the factor
$(\frac{R\varpi_0}a)$ has period dividing $4R|\varpi_0|$ on odd $a$.
All these periods, as well as $|\varpi_0|$ and $128A'B'$, divide
$\mathcal L$. Thus any two integers coprime to $b$ and congruent
modulo $\mathcal L$ have the same value of $\mathcal P_b$.
We extend $\mathcal P_b$ periodically by assigning zero
to classes containing no integer coprime to $b$. With $M_0=M/g$ we have
\[
 \mathcal Z_{\varpi,g}=\tau(g)\sum_{gb\in\mathcal J}
 \sum_{\substack{ga\in\mathcal J\\(a,b)=1}}\mathcal P_b(a)
 \frac1{g\sqrt{ab}}\,e\left(\frac{d^2B'}{A'\varpi}
 \left(\frac ba+\frac ab\right)\right)\Xi_\varpi(ga,gb).
\]

Let $L=|\varpi|/W>1$ and
$\sigma=CL/d^2$. The phase of $\Xi_\varpi(ga,gb)$ takes the form
\[
 L\mathcal X_\varpi(y-z_\varpi\mathcal F(y)),\qquad
 \mathcal X_\varpi(a,b)=\operatorname{sgn}(\varpi)\frac{M_0^2}{ab},\qquad
 z_\varpi(a,b)=\operatorname{sgn}(\varpi)\frac{b^2-a^2}{\sigma ab}.
\]
By \eqref{eq:separated-shift-phase} and the derivative bounds following it,
$\mathcal F'(y) \asymp -\mathcal F''(y) \asymp 1$ on a fixed compact interval $I_{\rm ext}$ in $(0,\infty)$
 containing the support of $\Upsilon$ in its interior.
Unless $z_\varpi$ lies in the image of this interval under $1/\mathcal F'$,
the first derivative of the phase on $\supp(\Upsilon)$ has absolute value
$\gg L(1 + |z_\varpi|)$, while its $j$-th derivative for $j \ge 2$
is $O_j(L|z_\varpi|)$.

Repeated integration by parts via Lemma~\ref{lemma:exponentialintegral} then gives $\Xi_\varpi(ga, gb) \ll_j L^{-j}$ for every $j \ge 1$. With $j=2$, the same argument as for $|\mathcal Z_\varpi|$ shows that
the total contribution of these nonstationary pairs to $\sum_\varpi\mathcal Z_\varpi$ is
\[
 \ll MT^\varepsilon\log(2+M)\sum_{|\varpi|>W}(W/|\varpi|)^2
 \ll MWT^\varepsilon\log(2+M),
\]
where the final bound holds for all $W > 0$, since
$\sum_{|\varpi|>W}(W/|\varpi|)^2\ll \min(W, W^2) \le W$.

For the remaining pairs we have $z_\varpi\asymp 1$, so
$|a-b|\asymp\sigma M_0$, which in turn implies $\sigma\ll 1$ and
$|\varpi|\ll Wd^2/C$. Let $\mathcal Z_{\varpi,g}^{\,*}$ denote
the corresponding part of $\mathcal Z_{\varpi,g}$. For each fixed
$b$, the monotonicity of $z_\varpi$ in $a$ shows that this
restriction cuts out an interval in $a$. The unique critical point satisfies
$z_\varpi\mathcal F'(y_\varpi)=1$. Since
$\mathcal F(y)=\sqrt{\pi/2}\,y^{3/4}$, we have
\[
 y_\varpi(a,b)=\left(\frac34\sqrt{\pi/2}\,z_\varpi\right)^4,\qquad
 z_\varpi\mathcal F(y_\varpi)=\frac43 y_\varpi.
\]
The value of the phase there is therefore
\[
 J_\varpi(a,b)=
 -\frac L3\,{\operatorname{sgn}(\varpi)\frac{M_0^2}{ab}}
 y_\varpi.
\]

Write
\[
 \Xi_\varpi(ga,gb)=L^{-1/2}e(J_\varpi(a,b))\mathcal G_\varpi(a,b),
 \qquad
 \mathcal G_\varpi(a,b):=\sqrt L\,e(-J_\varpi(a,b))\Xi_\varpi(ga,gb).
\]
Here $M_0^2/(ab)\asymp z_\varpi\asymp 1$, and the second derivative
of the phase in $y$ has absolute value $\asymp L$ throughout the
enlarged interval. The one-dimensional stationary phase argument of
\S\,\ref{sec6.2}, with large parameter $L$ and no perturbation of
the phase, shows that $\mathcal G_\varpi$ has bounded derivatives
in $M_0^2/(ab)$ and $z_\varpi$. The same holds for $J_\varpi/L$
by the explicit formula above. For $j\ge 1$ we have
\[
 \left|\partial_a^j\left(\frac{M_0^2}{ab}\right)\right|\ll_j M_0^{-j},
 \qquad
 |\partial_a^j z_\varpi|\ll_j \sigma^{-1}M_0^{-j}.
\]
Thus, for $j\ge 0$,
\[
 |\partial_a^j\mathcal G_\varpi|\ll_j(\sigma M_0)^{-j},
 \qquad
 |\partial_a^j J_\varpi|\ll_j L(\sigma M_0)^{-j}.
\]

To combine $J_\varpi$ with the first phase in \eqref{eq:row-reciprocity}, recall that
$P/C=T^2/X^2$. In particular,
\[
 \frac{d^2B'}{A'|\varpi|}=\frac P{4\sigma},\qquad
 \partial_a^2\left(\frac ba+\frac ab\right)=\frac{2b}{a^3},\qquad
 |\partial_a^2J_\varpi|\ll\frac{d^2}{C\sigma M_0^2}.
\]
Since $d^2/(CP)\le P^{-1/2}$, the contribution of $J_\varpi$ to the second
derivative is of lower order. Thus
\begin{equation}\label{eq:row-curvature}
 \Psi_\varpi(a,b)=\frac{d^2B'}{A'\varpi}\left(\frac ba+\frac ab\right)+J_\varpi(a,b),
 \qquad |\partial_a^2\Psi_\varpi(a,b)|\asymp\frac P{\sigma M_0^2}.
\end{equation}

Applying the Fourier convention with period $\mathcal L$ and $F=\mathcal P_b$ in
\eqref{eq:finite-fourier}, we obtain by Cauchy's inequality and Parseval's identity
\[
 \sum_{\mathfrak t\mods{\mathcal L}}|\widehat{\mathcal P}_b(\mathfrak t)|
 \le\left(\sum_{a\mods{\mathcal L}}|\mathcal P_b(a)|^2\right)^{1/2}
 \le g\sqrt{\mathcal L}.
\]
We expand $\mathcal P_b$ in its Fourier series and remove $(a,b)=1$ by
inserting $\sum_{f\mid b,\,f\mid a}\mu(f)$. On setting $a=f\mathfrak s$, the $\mathfrak t$th
Fourier term adds only the linear phase $\mathfrak t f\mathfrak s/\mathcal L$.
For fixed $gb\in\mathcal J$ we restrict $\mathfrak s$ by both
$gf\mathfrak s\in\mathcal J$ and
$z_\varpi(f\mathfrak s,b)\in(1/\mathcal F')(I_{\rm ext})$.
Since $|f\mathfrak s-b|\asymp\sigma M_0$ there, the resulting interval
has length $O(\sigma M_0/f)$, and
$|\partial_{\mathfrak s}^2\Psi_\varpi(f\mathfrak s,b)|\asymp f^2P/(\sigma M_0^2)$ by \eqref{eq:row-curvature}.
By van der Corput's second derivative estimate \cite[Corollary~8.13]{IK}, uniformly for every
subinterval $I$ of this range and every $\vartheta\in\R$, we have
\[
 \left|\sum_{\mathfrak s\in I}e\big(\Psi_\varpi(f\mathfrak s,b)+\vartheta \mathfrak s\big)\right|
 \ll\sqrt{P\sigma}+\frac{M_0\sqrt\sigma}{f\sqrt P}+1\ll\sqrt{P\sigma},
\]
since $M_0\ll P$ and $P\sigma=CPL/d^2\ge L\sqrt P$. Here the term $1$ accounts for
intervals of length less than one. The smooth weight
$V_\varpi(a)=\mathcal G_\varpi(a,b)/(g\sqrt{ab})$ satisfies
\[
 \|V_\varpi\|_\infty\ll M^{-1},\qquad\quad
 |V_\varpi'(a)|\ll(M\sigma M_0)^{-1}.
\]
It follows that the total variation of $V_\varpi(f\mathfrak s)$
over the interval of length $O(\sigma M_0/f)$ is $O(M^{-1})$.
We can therefore restore the weight by partial summation, uniformly
in the endpoints of $\mathcal J$.
Summing over $f\mid b$ and
$b\asymp M_0$ with $\tau(g)\tau(b)\ll T^\varepsilon$, we find
\[
 |\mathcal Z_{\varpi,g}^{\,*}|\ll T^\varepsilon
 \frac{M_0}M\,g\sqrt{\mathcal L}\,\frac{\sqrt{P\sigma}}{\sqrt L}
 \ll T^\varepsilon\frac{\sqrt{A'B'|\varpi|CP}}d.
\]
Since $\tau(|\varpi|)\ll T^\varepsilon$ for $0<|\varpi|\ll Wd^2/C$, we obtain
\[
\begin{split}
 \sum_{W<|\varpi|\ll Wd^2/C}\ \sum_{g\mid |\varpi|}|\mathcal Z_{\varpi,g}^{\,*}|
 &\ll T^{2\varepsilon}\frac{\sqrt{A'B'CP}}d
      \sum_{0<|\varpi|\ll Wd^2/C}|\varpi|^{1/2}\\
 &\ll T^{2\varepsilon}\frac{W^{3/2}}C\sqrt{A'B'}\,d^2\sqrt P.
\end{split}
\]
We combine this estimate with the contributions of $\varpi=0$,
the range $0<|\varpi|\le W$ and the nonstationary pairs.
Restoring the factor $Q/R$ and adjusting $\varepsilon$ gives
\eqref{eq:oscillatory-row}.
\end{proof}

\subsection{Proof of Proposition~\ref{prop:small-moduli}}\label{sec:small-moduli-proof}
We now assume that $C<d^2$ and $CK>X$, with $a_k=b_\ell=1$ on the
effective ranges.
We apply Lemma~\ref{lem:oscillatory-row} to the two rows in
\eqref{eq:common-block-bound}, with
\begin{align*}
 M=N_i,\qquad U=U_i,\qquad B'=B_i,\qquad A'=A_i:=U_i \mathfrak e.
\end{align*}
Thus $R=R_i$ and $\beta(n)\equiv\beta_{i,n}\pmod n$ on row $i$.
By \eqref{q2tail:period-labels} and \eqref{q2tail:full-row-periods} we have
\begin{align*}
 N_iU_i=\frac{2^{j+2-\gamma}GK}{g_ot}.
\end{align*}
Hence \eqref{q2tail:dual-scales} gives
\begin{align*}
 Q=\frac{N_i^2U_i^2\mathfrak e T^2}{4X^2}=Q_*
\end{align*}
and
\begin{align*}
 \frac K{N_i A_i}=\frac{2^{\gamma-j-2}g_ot}{G\mathfrak e}\le Jt.
\end{align*}
Here $J=2^{\gamma-\alpha}$ as in \S\,\ref{sec:large-moduli-proof}. For nonempty rows we have $1\ll N_i\ll K$ and $K/P=(X/T)V_0=o(1)$.
As noted before \S\,\ref{sec6.1}, we also have $P\gg T^{1/2}$ and
$d^2\le C\sqrt P$.

 Fix $\omega_i=\pi_i\omega$. By Lemma~\ref{lem:local-estimates},
the sets $\mathcal C_{i,\iota}(\omega_i)$ are pairwise disjoint, consist of
integers coprime to $2\mathfrak e R_i=2A_iB_i$, and have indicators of period
$128\mathfrak e R_i=128A_iB_i$. The function $\theta_i(n,\omega_i)$ has
the same period when extended by zero outside the union of these sets. We may therefore take this extension
as $\Theta(n)$ in Lemma~\ref{lem:oscillatory-row}.

Put
\begin{align*}
 W_i=\frac{4B_i}{A_i}\left(\frac XT\right)^2
\end{align*}
and
\begin{align*}
 L_i=1+W_i+W_i^{3/2}\sqrt{A_iB_i}\,\frac{d^2\sqrt P}{CN_i}.
\end{align*}
By \eqref{eq:oscillatory-row}, uniformly in $\omega_i$, the residue
class of $q$ and the interval $\mathcal J_i$, we may take
$H_i\ll T^\varepsilon Q_*N_iL_i/R_i$.
Writing $\mathcal H=(X/T)^3d^2\sqrt P/(CK)$, we have
\begin{align*}
 W_i^{3/2}\sqrt{A_iB_i}\,\frac{d^2\sqrt P}{CN_i}
 = & ~8B_i^2\frac K{N_iA_i}\mathcal H
 \le 8B_i^2Jt\mathcal H.
\end{align*}
Thus $L_i\ll B_i^2(1+Jt\mathcal H)$. By \eqref{eq:common-block-bound}
and \eqref{eq:row-mass-scale},
\begin{align*}
 |\mathcal S_{\mathfrak b}|
 \ll & ~T^\varepsilon\frac{H_0 Q_*}{K\sqrt{P L_*}}\,
 \mathfrak M\sqrt{N_1N_2}\,B_1B_2(1+Jt\mathcal H)\\
 \ll & ~T^\varepsilon C_0^{\omega(g_o)}
 \sqrt P\,\sqrt{N_1N_2B_1B_2}
 \left(\frac1{Jt}+\mathcal H\right).
\end{align*}
 By Lemma~\ref{lem:local-estimates}, $B_1B_2\le 2^{\nu-\gamma}X_1X_2$
and hence $\sqrt{N_1N_2B_1B_2}\le K/(2^\gamma g_ot)$.

For fixed $g_o,t$ the counting argument following \eqref{q2tail:budget}
gives $O(T^\varepsilon)$ choices for the remaining parameters.
Summing over $\mathfrak b$ for $\nu\ge\gamma$, adding the transposed
terms for $\nu<\gamma$ and the negligible errors from \S\,\ref{sec6.2}, and using
$\sum_{g_ot\ll K}(g_ot)^{-1}\ll(\log T)^2$, we obtain,
after adjusting $\varepsilon$,
\begin{align*}
 |\mathcal S_{d,C}|\ll & ~T^\varepsilon K\sqrt P(1+\mathcal H).
\end{align*}
Since $K\sqrt P\,\mathcal H=(X/T)^3d^2P/C=d^2X/T$, this proves
\eqref{eq:small-moduli} on restoring the norm of $\psi$.

\section{Proofs of the main results}\label{q2tail:sec-completion}

\subsection{Nonzero shifts}\label{sec:nonzero-shifts}
As in \S\,\ref{sec:setup}, assume $\theta>1/5$. We first take $m>0$
and keep the normalization $\|\psi\|_{W^{A,\infty}}\le1$ until
\eqref{q2tail:all-blocks}. Recall that $X=Nd/m$ and
$\Delta=T^\theta$. 
By Lemma~\ref{q2direct:smallblocks}, the total contribution to
$\mathcal S_d(N)$ from $K<K_0$ is
$O(XT^\varepsilon)$.
For $K\ge K_0$, Lemma~\ref{q2repair:exact-phase-bounds}\,(2) allows us
to restrict the summation in \eqref{eq:dyadic-c-block} to
$k,\ell\asymp K$ at the cost of a negligible error.
We take $a_k=1$ and $b_\ell=1$ on the respective ranges and zero
otherwise, so that $\|a\|_2\|b\|_2\ll K$.
With these indicators, $\mathcal S_{d,C}=\mathcal S_{d,C}(a,b)+O_D(T^{-D})$
for any prescribed $D>0$.
By \eqref{C large}, we have
\begin{equation}\label{q2tail:scalar-scale}
 K\sqrt P=\frac{C^{5/2}T^3}{X^4}
 \ll X\frac{\sqrt T}{\Delta^{5/2}}T^{O(\varepsilon_0)}\ll X,
\end{equation}
where the last inequality follows since $\theta>1/5$ and
$\varepsilon_0$ is sufficiently small.
For $C\ge d^2$, Proposition~\ref{q2tail:S4} gives
\[
 |\mathcal S_{d,C}|
 \ll T^{\varepsilon}\sqrt P\,\|a\|_2\|b\|_2
 \ll T^{\varepsilon}K\sqrt P.
\]
For $C<d^2$ and $CK\le X$, Lemma~\ref{q2repair:direct-block} gives
$\mathcal S_{d,C}\ll T^\varepsilon CK\le T^\varepsilon X$.
If $C<d^2$ and $CK>X$, we use Proposition~\ref{prop:small-moduli}
and $d^2X/T\le X^2/T\ll X$.
Combining these three cases and using \eqref{q2tail:scalar-scale},
we obtain $|\mathcal S_{d,C}|\ll XT^\varepsilon$ uniformly for
$K\ge K_0$.

Summing over dyadic $C$ and using
$\sum_{d\mid m}X=N\sum_{d\mid m}d^{-1}\ll NT^\varepsilon$,
we restore the factor $\|\psi\|_{W^{A,\infty}}^2$ by homogeneity
and obtain
\begin{equation}\label{q2tail:all-blocks}
 \sum_{d\mid m}|\mathcal S_d(N)|
 \ll_{\theta,\varepsilon,L_\psi}
 NT^\varepsilon
 \lVert\psi\rVert_{W^{A,\infty}}^2,
\end{equation}
where $A=A(\theta,\varepsilon)$ is the largest order of differentiation
required in the preceding estimates.
Using \eqref{eq:ND-plus-reduction}
and \eqref{q2tail:all-blocks}, we have
\[
 |\mathcal{ND}^+|
 \ll_{\theta,\varepsilon,L_\psi}
 N\Delta T^{1+\varepsilon}
 \lVert\psi\rVert_{W^{A,\infty}}^2.
\]
The contribution $\mathcal{ND}^-$ of $H_-$ satisfies the same estimate.
Indeed, since the Kloosterman sum is real and symmetric, interchanging
$r_1$ and $r_2$ gives $\mathcal{ND}^-=\overline{\mathcal{ND}^+}$ even
when $\psi$ is complex-valued. Thus,
\begin{equation}\label{q2tail:harmonic-moment}
 \sum_{|t_j-T|\le\Delta}\alpha_j
 \left|\sum_{n\ge1}\lambda_j(n+m)\lambda_j(n)
 \psi\left(\frac{\pi n}{N}\right)\right|^2
 \ll_{\theta,\varepsilon,L_\psi}
 N\Delta T^{1+\varepsilon}
 \lVert\psi\rVert_{W^{A,\infty}}^2.
\end{equation}
Since $\widetilde\rho_j(n+m)\overline{\widetilde\rho_j(n)}
=\alpha_j\lambda_j(n+m)\lambda_j(n)$ for $n,n+m>0$ and
$\alpha_j^2\ll T^\varepsilon\alpha_j$ by \eqref{rho cosh},
\eqref{q2tail:harmonic-moment} proves Theorem~\ref{thm} for $m>0$.

For $m=-M<0$, set $n=r+M$. Since the product of the Fourier coefficients is real,
this gives the positive shift $M$ with weight $\psi_M(y)=\psi(y+\pi M/N)$.
Since $\pi M/N\ll N^{-1/2}$, for large $N$ this weight is supported in
$(1/(2L_\psi),L_\psi)$ with no increase in the Sobolev norm.
For bounded $N$ the local Weyl bound suffices, as only
finitely many Hecke indices occur.

\subsection{The zero shift and the zero frequency}
\label{subsec:zero-shift}\label{sec:poincare-zero}
We treat $m=0$ in Theorem~\ref{thm} and Corollary~\ref{cor:poincare} together.
Write $E_{j,N}(\psi)$ for the expression inside the absolute value in \eqref{eq1.2}
at $m=0$.
The Rankin--Selberg formula
(see \cite[Eq.\,(2.5)]{BHS}) gives
\begin{equation}\label{eq:rho-exact-normalization}
 \alpha_j=\frac{|\rho_j(1)|^2}{\cosh(\pi t_j)}=\frac{2}{L(1,\sym^2 u_j)}.
\end{equation}
Mellin inversion and a shift to $\Re(s)=1/2$, as in \cite[\S\,4.1]{JJ}
and \cite[pp.~218--219, Eq.\,(29)]{LS95}, give
\begin{equation}\label{eq:zero-shift-mellin}
 E_{j,N}(\psi)
 =\frac{\alpha_j}{2\pi\mathrm i}\int_{(1/2)}
 \frac{\zeta(s)L(s,\sym^2 u_j)}{\zeta(2s)}
 (N/\pi)^s(\mathcal M\psi)(s)\,\dd s
\end{equation}
and
\begin{equation}\label{eq:zero-frequency-mellin}
 D_j(P_{0,h})
 =\frac{\alpha_j}{2\pi\mathrm i}\int_{(1/2)}
 \frac{\zeta(s)L(s,\sym^2 u_j)}{\zeta(2s)}
 G_j(s)(\mathcal M h)(-s)\,\dd s,
\end{equation}
where
\[
 G_j(s)=\frac{\cosh(\pi t_j)}{4\pi^s}
 \frac{\Gamma(s/2)^2\Gamma(s/2+\mathrm i t_j)\Gamma(s/2-\mathrm i t_j)}
      {\Gamma(s)}.
\]
By \eqref{eq:rho-exact-normalization}, the residues at $s=1$ give precisely
the two subtracted terms, since $2N/(\pi\zeta(2))=12N/\pi^3$ and
$2G_j(1)/\zeta(2)=3/\pi$.

Let $\Delta=T^\theta$, $1/5<\theta<1$, and
$0<\varepsilon_1<\min(\theta-1/5,\varepsilon/4)$. Put $s_v=1/2+\mathrm i v$.
By \cite[Theorem~1.3]{KY} and conjugation,
\begin{equation}\label{eq:KY-short-second-moment}
 \sum_{|t_j-T|<\Delta}|L(s_v,\sym^2 u_j)|^2
 \ll_{\theta,\varepsilon_1}\Delta T^{1+\varepsilon_1}
 \qquad \text{for}\quad|v|\le T^{\varepsilon_1}.
\end{equation}
For $|t_j-T|<\Delta$, Stirling's formula gives $G_j(s_v)\ll T^{-1/2}$
in this range.
By \eqref{rho cosh} and \cite[Eq.~(3.11.10)]{Titchmarsh},
we have $\alpha_j\ll T^{\varepsilon_1}$ and
$1/\zeta(1+2\mathrm i v)\ll\log(2+|v|)$.
For $\psi$ and $h$ of unit $W^{B,\infty}$ norm, both Mellin transforms
are $O_{B,L_\psi,L}((1+|v|)^{-B})$. Thus, for $B$ sufficiently large,
polynomial growth and Weyl's law allow us to discard $|v|>T^{\varepsilon_1}$
with an error of $O(T^{-10})$ in each $\ell^2$ norm.
Applying Minkowski's inequality and \eqref{eq:KY-short-second-moment}
to \eqref{eq:zero-shift-mellin} and \eqref{eq:zero-frequency-mellin}, we obtain
\[
 \sum_{|t_j-T|<\Delta}
 \left(\frac{|E_{j,N}(\psi)|^2}{N}+T|D_j(P_{0,h})|^2\right)
 \ll_{\theta,\varepsilon,L_\psi,L}
 \Delta T^{1+3\varepsilon_1}
 \left(\|\psi\|_{W^{B,\infty}}^2+\|h\|_{W^{B,\infty}}^2\right).
\]
Taking $h=0$ proves \eqref{eq1.2} for $m=0$, with the endpoint following
as in \S\,\ref{sec:setup}. We take $A$ to be the larger of $B$ and the
order in \eqref{q2tail:all-blocks}. Taking $\psi=0$ and
$\theta=1/5+\kappa_0$ with $\kappa_0=\min(\varepsilon/8,1/20)$
gives \eqref{eq:poincare-variance} for $m=0$ by positivity, since
$\kappa_0+3\varepsilon_1<\varepsilon$.

\subsection{An oscillatory weight}\label{sec:oscillatory-weight}\label{sec:poincare-application}
\begin{proposition}
\label{q5red:mellin-uniform}
Let $1/5<\theta<3/10$, $\Delta=T^\theta$ and
$\phi\in C_c^\infty((c_1,c_2))$, where $0<c_1<c_2$ are fixed.
Suppose that $T^{7/10}\le N\ll T$ and $1\le m\le T^{1/100}$.
Put $\eta=1/100$. For each $\varepsilon>0$ there exists
$A=A(\theta,\varepsilon)\in\mathbb N$ such that
\begin{equation}\label{q5red:uniform-moment}
 \sum_{|t_j-T|<\Delta}
 \left|\sum_{n\ge1}\widetilde\rho_j(n+m)
 \overline{\widetilde\rho_j(n)}
 \phi(n/N)(n/N)^{\mathrm i\xi}\right|^2
 \ll_{\theta,\varepsilon,c_1,c_2}
 N\Delta T^{1+\varepsilon}\|\phi\|_{W^{A,\infty}}^2
\end{equation}
uniformly for $|\xi|\le(1+mT/N)T^\eta$.
The same estimate holds for the negative range $n<-m$ with
$|n|/N$ in the weight. In both ranges it also holds for the harmonic
moment of \eqref{q2tail:harmonic-moment}. More precisely, for $r\ge1$
use the product $\lambda_j(r+m)\lambda_j(r)$ and the weight
$\phi(z)z^{\mathrm i\xi}$ with $z=r/N$ on the positive range and
$z=(r+m)/N$ on the negative range, and weight the outer sum by $\alpha_j$.
\end{proposition}
\begin{proof}
We choose $\varepsilon_0$ as in \S\,\ref{q2tail:sec-block} and set
$\psi(y)=\phi(y/\pi)$, so that
$\|\psi\|_{W^{A,\infty}}\le\|\phi\|_{W^{A,\infty}}$.
In the Hecke decomposition preceding \eqref{bound shifted sums},
we have $n=mr/d$ and $X=Nd/m$, so the weight becomes
$\psi(\pi r/X)(r/X)^{\mathrm i\xi}$. This introduces the additional
factor $(x/y)^{\mathrm i\xi}$ into \eqref{eq:Ikellc}.

For $d\mid m$, we have
\[
 d^2<X=\frac{Nd}{m}\le N,\qquad C=\frac{\sqrt K X^{3/2}}{T},\qquad
 P=\frac{\sqrt K T}{\sqrt X}.
\]
Since $X\le N$,
\begin{align*}
 \frac{|\xi|\sqrt X}{T}
 \le T^{\eta}
       \left(\frac{\sqrt N}{T}+\frac{m}{\sqrt N}\right)
 \ll T^{-34/100+\eta}
\end{align*}
and
\begin{align}
 \frac{|\xi|d}{X}=\frac{|\xi|m}{N}
 \ll T^{\eta}
       \left(\frac mN+\frac{m^2T}{N^2}\right)
 \ll T^{-38/100+\eta}.
 \label{q5red:modulation-linear}
\end{align}
Thus $\xi$ is admissible for $X,d$.
By the twisted version of Lemma~\ref{q2direct:smallblocks}
proved at the end of \S\,\ref{sec:direct-blocks}, we have
\begin{align*}
 \left|\sum_{\substack{C\\K<K_0}}\mathcal S_{d,C}^{(\xi)}\right|
 \ll XT^\varepsilon\|\phi\|_{W^{A,\infty}}^2.
\end{align*}

For $K\ge K_0$,
\[
 \frac{C}{d^2}=\frac{\sqrt K\,N^{3/2}}{Tm^{3/2}d^{1/2}}
  \gg\frac{N^{3/2}}{Tm^2}\ge T^{3/100},\qquad
 P\gg T/\sqrt N.
\]
Moreover,
\begin{align*}
 \frac{\xi^2}{P}
 \ll T^{2\eta}
       \left(\frac{\sqrt N}{T}+\frac{m^2T}{N^{3/2}}\right)
 \ll T^{-3/100+2\eta}.
\end{align*}
Thus $C\ge d^2$ and
$|\xi|\le3\sqrt P$ for sufficiently large $T$.
The twisted version of
Lemma~\ref{q2repair:exact-phase-bounds}\,(2) allows us to restrict
$k,\ell$ to the ranges in \eqref{value of kl} up to a negligible error.
Thus $\mathcal S_{d,C}^{(\xi)}=\mathcal S_{d,C}^{(\xi)}(a,b)+O_D(T^{-D})$
under the normalization of \S\,\ref{q2repair:complete-phase},
with the same indicators as in \S\,\ref{sec:nonzero-shifts}.
Proposition~\ref{q2tail:S4} and \eqref{q2tail:scalar-scale} give,
for $C$ satisfying \eqref{C large},
\begin{align*}
 |\mathcal S_{d,C}^{(\xi)}|
 &\ll T^\varepsilon K\sqrt P\,\|\phi\|_{W^{A,\infty}}^2
  \ll XT^\varepsilon\|\phi\|_{W^{A,\infty}}^2.
\end{align*}
Summing over $C$ and $d\mid m$ as in \S\,\ref{sec:nonzero-shifts}
gives the harmonic bound and hence \eqref{q5red:uniform-moment}
by \eqref{rho cosh}.

For $n=-r-m$ with $r\ge1$, parity and the reality of the Hecke
eigenvalues give the same product of Fourier coefficients as for $n=r$.
With $z=r/N$ the weight is
\[
 z^{\mathrm i\xi}\phi(z+m/N)(1+m/(Nz))^{\mathrm i\xi},
\]
and
\[
 (z\partial_z)^j\bigl(\xi\log(1+m/(Nz))\bigr)\ll_j|\xi|m/N,
 \quad\,\text{for}\quad z\asymp1.
\]
Since $m/N=o(1)$, the product of the last two factors is
supported in $(c_1/2,c_2)$ for sufficiently large $T$.
By \eqref{q5red:modulation-linear} and the derivative estimate above,
the norm of this product in $W^{A,\infty}$ is
$\ll\|\phi\|_{W^{A,\infty}}$ uniformly in $\xi$.
The estimate for positive indices therefore applies.
\end{proof}

\subsection{The nonzero frequencies}\label{sec:poincare-nonzero}
\begin{proof}[Proof of
Corollary~\ref{cor:poincare} for $m\ne0$]
Unfolding shows that $\int_{\mathbb X}P_{m,h}(z)\,\dd V=0$, and the
symmetry $P_{-m,h}=\overline{P_{m,\overline h}}$ allows us to assume
that $m>0$. Set
\[
 \kappa=\min(1/100,\varepsilon/20),\qquad
 \Delta=T^{1/5+\kappa},\qquad A_h=1+\lceil1/\kappa\rceil.
\]
We assume that $1\le m\le T^\kappa$ and normalize $h$ so that
$\|h\|_{W^{A_h,\infty}}\le1$. For $|t_j-T|<\Delta$, write
\[
 b_j(n)=\widetilde\rho_j(n+m)\overline{\widetilde\rho_j(n)},
 \qquad\text{for}\quad n\ne0,-m.
\]
By parity and the reality of the Hecke eigenvalues, the coefficients
$b_j(n)$ are real and satisfy
$b_j(r)=b_j(-r-m)=\alpha_j\lambda_j(r+m)\lambda_j(r)$ for all $r\ge1$.
By \eqref{rho cosh}, \cite[\S\,2.6]{HM} and Cauchy's inequality,
\begin{equation}\label{eq:mode-coefficient-bound}
 \sum_{\substack{0<|n|\le Y\\ n\ne-m}}|b_j(n)|
 \le\sum_{0<|n|\le 2Y}|\widetilde\rho_j(n)|^2
 \ll YT^\kappa,\qquad\text{for}\quad m\le Y\ll_L T.
\end{equation}

By Jung's formula \cite[Theorem~5.1]{JJ} with parameters $A_h-1$
and $\kappa$, we have
\[
 |D_j(P_{m,h})|\ll
 \frac1{t_j}\left|\sum_{n\ne0,-m}b_j(n)k_{m,h}(|n|/t_j)\right|
 + T^{-1/2+4\kappa},
\]
since $\kappa(A_h-1)\ge1$. Substituting $xy=\sin v$ in his kernel gives
\[
 k_{m,h}(x)=\int_0^{\pi/2} h\left(\frac{\sin v}{2\pi x}\right)
 \cos\left(\frac{m\cos v}{x}\right)\frac{\dd v}{\sin v}.
\]
On the support $v\asymp\sin v\asymp_L x$, so the integral of $\dd v/\sin v$
there is $O_L(1)$. Consequently $k_{m,h}(x)=0$ for $x\ge L/(2\pi)$ and
$|(x\partial_x)^r k_{m,h}(x)|\ll_{r,L}(1+m/x)^r$ for $0\le r\le A_h$.

Choose $\eta_0\in C_c^\infty((1/2,2))$ with
$\sum_{N=2^\nu,\,\nu\in\mathbb Z}\eta_0(x/N)=1$ for $x>0$. Put
\[
 a=N/T,\qquad f_a(z)=\eta_0(z)k_{m,h}(az),\qquad
 B_{j,N}=\sum_{n\ne0,-m} b_j(n)f_a\left(\frac{|n|T}{Nt_j}\right).
\]
As in the proof of \cite[Corollary~1.9]{JJ}, we first separate the terms
with $N<T^{1/2+3\kappa}$ in $\sum_{N\ll_L T}B_{j,N}$. By \eqref{eq:mode-coefficient-bound},
$t_j^{-1}\sum_{N<T^{1/2+3\kappa}}|B_{j,N}|\ll_L T^{-1/2+4\kappa}$.
This includes all terms with $-m<n<0$.

For $N\ge T^{1/2+3\kappa}$ put $U=1+mT/N$, and
for any spectral width $D>0$ write
$\|v\|_{\ell^2_j(D)}=(\sum_{|t_j-T|<D}|v_j|^2)^{1/2}$.

\emph{Case 1: $T^{1/2+3\kappa}\le N<T^{7/10}$.} For fixed coefficients
$|w_n|\le1$ supported on $N/4\le |n|\le4N$,
 the Hecke relation gives
\begin{align*}
\sum_{n\in\Z\setminus\{0,-m\}} b_j(n)w_n=&~\alpha_j\sum_{g\mid m}\sum_{\substack{r\ge1\\g\mid r}}
 (w_r+w_{-r-m})\lambda_j\left(\frac{r(r+m)}{g^2}\right).
\end{align*}
Here $r$ is the original positive Fourier index and $g$ is the common
divisor in the Hecke relation. The corresponding pair $(d,r)$ in \S\,\ref{sec:setup}
is $(m/g,r/g)$ in the present notation. For each $g\mid m$, the indices
$r(r+m)/g^2$ with nonzero weight are distinct and
of size $N^2/g^2$, while the sum of $|w_r+w_{-r-m}|^2$ over these indices is $O(N/g)$.
Applying the spectral large sieve \cite[Theorem~2.6]{Lam}, we obtain
\begin{equation}\label{eq:intermediate-sieve}
\begin{aligned}
 \sum_{|t_j-T|<\Delta}\left|\sum_{n\in\Z\setminus\{0,-m\}} b_j(n)w_n\right|^2
 &\ll_{\kappa,L} T^{\kappa/2}\tau(m)\sum_{g\mid m}
       \left(T\Delta+\frac{N^2}{g^2}\right)\frac N{g}\\
 &\ll_{\kappa,L} T^\kappa N(T\Delta+N^2),
\end{aligned}
\end{equation}
where we used \eqref{rho cosh} and Cauchy's inequality in $g$.

For $|t-T|\le\Delta$, the weights $w_n(t)=f_a(|n|T/(Nt))$ have this support,
with $w_n(t)\ll_L1$ and $w_n'(t)\ll_L U/T$ by the kernel bound.
Applying Minkowski's inequality and \eqref{eq:intermediate-sieve} to
$$w_n(t_j)=w_n(T)+\int_T^{t_j}w_n'(t)\,\dd t$$ gives
\begin{align*}
 \|B_{j,N}\|_{\ell^2_j(\Delta)}
 \ll_{\kappa,L} & ~\left(1+\frac{\Delta U}{T}\right)
       \big(T^\kappa N(T\Delta+N^2)\big)^{1/2}
 \ll T\sqrt\Delta .
\end{align*}
Here $\Delta U/T=o(1)$, $T^\kappa N\le T$ and
$T^\kappa N^3\le T^{21/10+\kappa}\le T^2\Delta$.

\emph{Case 2: $T^{7/10}\le N\ll_L T$.} Put
\begin{align*}
 \mathcal M_a(u)=(\mathcal M f_a)(-\mathrm i u)= & ~\int_0^\infty f_a(z)z^{-\mathrm i u}\,\frac{\dd z}{z}.
\end{align*}
The kernel bound gives $\|(z\partial_z)^r f_a\|_{L^2(\dd z/z)}
\ll_{r,L} U^r$ for $r=0,A_h$. Plancherel in $\log z$ therefore gives
$\int_{\mathbb R}(1+|u/U|^{2A_h})|\mathcal M_a(u)|^2\,\dd u\ll_{A_h,L}1$.
By Cauchy's inequality, for $H\ge0$,
\begin{equation}\label{eq:kernel-mellin-tail}
 \int_{|u|>UH}|\mathcal M_a(u)|\,\dd u
 \ll_{A_h,L}\left(U\int_H^\infty\frac{\dd v}{1+v^{2A_h}}\right)^{1/2}
 \ll_{A_h,L}\sqrt U(1+H)^{1/2-A_h}.
\end{equation}
Fix $\phi\in C_c^\infty((1/8,8))$ equal to one on $[1/4,4]$.
Since $1/2<t_j/T<2$, the summand in $B_{j,N}$ vanishes unless
$|n|/N\in[1/4,4]$. Inserting $\phi(|n|/N)$ before Mellin inversion gives
\[
 S_{j,N}(u)=\sum_{n\ne0,-m}b_j(n)\phi(|n|/N)(|n|/N)^{\mathrm i u}
\]
and
\[
 B_{j,N}=\frac1{2\pi}\int_{\mathbb R}\mathcal M_a(u)
  \left(\frac T{t_j}\right)^{\mathrm i u}S_{j,N}(u)\,\dd u .
\]
On the support of $\phi(|n|/N)$ we have $|n|\ge N/8>m$.
Since $\kappa\le1/100$, for $|u|\le UT^\kappa$ we may
apply Proposition~\ref{q5red:mellin-uniform} to both signs with
$\xi=u$, $\theta=1/5+\kappa$ and exponent loss $\kappa$.
Otherwise we use \eqref{eq:mode-coefficient-bound} and Weyl's law.
Thus
\[
 \|S_{j,N}(u)\|_{\ell^2_j(\Delta)}\ll
 \begin{cases}
 (N\Delta T^{1+\kappa})^{1/2}, & |u|\le UT^\kappa,\\
 NT^\kappa(T\Delta)^{1/2}, & |u|>UT^\kappa .
 \end{cases}
\]
Minkowski's inequality and \eqref{eq:kernel-mellin-tail} with $H=0,T^\kappa$ give
\begin{equation}\label{eq:nonzero-dyadic-moment}
 \begin{aligned}
 \|B_{j,N}\|_{\ell^2_j(\Delta)}
 &\ll (UN\Delta T^{1+\kappa})^{1/2}
       \left(1+\sqrt N\,T^{-\kappa(A_h-1)}\right)\\
 &\ll_L T^{1+\kappa}\sqrt\Delta ,
 \end{aligned}
\end{equation}
as $UN=N+mT\ll_L T^{1+\kappa}$ and $\kappa(A_h-1)\ge1$.
Summing the bound in Case~1 and \eqref{eq:nonzero-dyadic-moment}
over $O_L(\log T)$ blocks and applying Weyl's law to the short sum
and Jung's error term, we obtain
\[
 \|D_j(P_{m,h})\|_{\ell^2_j(\Delta)}
 \ll_{\kappa,L}\sqrt\Delta\,\big(T^{4\kappa}+T^\kappa\log T\big)
 \ll_{\varepsilon,L} T^{1/10+\varepsilon/2}.
\]
We restrict the sum to $|t_j-T|<T^{1/5}$, square the bound, and
restore the factor $\|h\|_{W^{A_h,\infty}}^2$ to obtain
\eqref{eq:poincare-variance} for $1\le |m|\le T^\kappa$.
Taking $A$ to be the maximum of $A_h$ and the order needed for $m=0$
completes the proof.
\end{proof}

\subsection{Compactly supported observables}
\label{sec:compact-observables}
\begin{proof}[Proof of Corollary~\ref{cor:compact-observables}]
We use the uniformly convergent expansion $F=\sum_m P_{m,h_m}$
of \cite[\S\,4, Eqs.\,(38)--(42)]{LS95} and \cite[Lemma~2.4]{NT}.
We fix a nonnegative $\phi\in C_c^\infty((1/L,L))$ with
$P_{0,\phi}\ge1$ on a neighbourhood of $\mathcal K$, with $L$ sufficiently large.
To track the derivatives we take
\[
 h_m(y)=\int_0^1\frac{\phi(y)F(x+\mathrm i y)}{P_{0,\phi}(x+\mathrm i y)}
 e(-mx)\,\dd x,
\]
extending the quotient smoothly by zero where the denominator vanishes.
By Fourier inversion in $x$ and the $\Gamma$-invariance
of $F$ and $P_{0,\phi}$, we have
\begin{align*}
 \sum_{m\in\Z} P_{m,h_m}(z)
 = \sum_{\gamma\in\Gamma_\infty\backslash\Gamma}
 \frac{\phi(\Im(\gamma z))F(\gamma z)}
      {P_{0,\phi}(\gamma z)}
 = F(z).
\end{align*}
By \cite[Lemma~2.3]{NT}, $\|P_{m,h_m}\|_\infty\ll_{\mathcal K}\|h_m\|_\infty$.
Differentiation in $y$ and
integration by parts in $x$ give
\[
 \|h_m\|_{W^{A,\infty}}\ll_{A,B,\mathcal K}(1+|m|)^{-B}\|F\|_{C^{A+B}}.
\]
Let $\kappa$ and $A$ be as in Corollary~\ref{cor:poincare}, and
taking $B=2+\lceil1/(2\kappa)\rceil$. For $|m|\le T^\kappa$
and the bound $O(T^{3/5}\|h_m\|_\infty)$ from Weyl's law for larger $|m|$, we conclude
\[
 \|D_j(P_{m,h_m})\|_{\ell^2_j(T^{1/5})}
 \ll_{\varepsilon,\mathcal K}T^{1/10+\varepsilon/2}
 (1+|m|)^{-2}\|F\|_{C^{A+B}}.
\]
Minkowski's inequality and summation over $m$ give the assertion
with $s=A+B$.
\end{proof}

\medskip
\noindent\textbf{Acknowledgements.}
This project began when the authors were Ph.D. students at
Shandong University. The authors are grateful to Shandong
University for providing a peaceful and stimulating environment for their studies and research.
The authors sincerely thank Professors Farrell Brumley and
Bingrong Huang for their valuable suggestions, patient guidance,
generous help and encouragement.

\medskip
\noindent\textbf{AI assistance.}
The authors used ChatGPT (OpenAI, GPT-6) to help verify references, check
calculations, and revise the exposition. The authors take full
responsibility for the mathematical arguments, results, and their
presentation.

\end{document}